%% file: chc.tex
\documentclass[reqno,tbtags,a4paper,12pt]{amsart}

\usepackage[in]{fullpage}
\usepackage[matrix,arrow,curve]{xy}
\usepackage{tikz,tikz-cd}
\usetikzlibrary{decorations.pathreplacing}
\usetikzlibrary{decorations.markings}

\usepackage{amsmath,amssymb,amsthm,amsfonts,amscd}
\usepackage{graphics,graphicx}

\usepackage{mathrsfs}
\usepackage{dsfont}
\renewcommand{\mathscr}{\mathcal}

\newcommand{\I}{\mathcal{I}}

\newcommand{\Z}{\mathbb{Z}}
\newcommand{\Q}{\mathbb{Q}}

\newcommand{\R}{\mathbb{R}}

\newcommand{\CA}{\mathcal{A}}
\newcommand{\CB}{\mathcal{B}}

\newcommand{\CC}{\mathcal{C}}

\newcommand{\CK}{\mathcal{K}}
\newcommand{\CL}{\mathcal{L}}
\newcommand{\CM}{\mathcal{M}}
\newcommand{\CN}{\mathcal{N}}
\newcommand{\hCN}{\widehat{\CN}}
\newcommand{\tCN}{\widetilde{\CN}}

\newcommand{\CR}{\mathcal{R}}
\newcommand{\CP}{\mathcal{P}}
\newcommand{\CQ}{\mathcal{Q}}
\newcommand{\CS}{\mathcal{S}}
\newcommand{\CT}{\mathcal{T}}
\newcommand{\CX}{\mathcal{X}}
\newcommand{\CY}{\mathcal{Y}}
\newcommand{\CZ}{\mathcal{Z}}
\newcommand{\balpha}{\boldsymbol{\alpha}}
\newcommand{\bgamma}{\boldsymbol{\gamma}}

\newcommand{\Lk}{\mathop{\mathrm{Lk}}\nolimits}
\newcommand{\supp}{\mathop{\mathrm{supp}}\nolimits}
\newcommand{\omax}{\mathop{\mathrm{omax}}\nolimits}
\newcommand{\out}{\mathop{\mathrm{out}}\nolimits}
\newcommand{\rel}{\mathrm{rel}}
\newcommand{\rout}{\mathop{\mathrm{r\text{-}out}}\nolimits}
\newcommand{\rbal}{\mathop{\mathrm{r\text{-}bal}}\nolimits}
\newcommand{\robal}{\mathop{\mathrm{r\text{-}obal}}\nolimits}

\newcommand{\fS}{\mathfrak{S}}
\newcommand{\bbone}{\mathds{1}}
\newcommand{\spl}{\mathrm{split}}

\newcommand{\bal}{\mathrm{bal}}
\newcommand{\obal}{\mathrm{obal}}

\newcommand{\fA}{\mathfrak{A}}

\newcommand{\D}{\mathcal{D}}
\newcommand{\fI}{\mathfrak{I}}

\newcommand{\setminusarrow}{%
  \mathbin{\tikz[baseline=-0.5ex] \draw[->, line width=0.45pt] (-.075,0.23) -- (.075,-0.19);}%
}

\newtheorem{theorem}{Theorem}[section]
\newtheorem{propos}[theorem] {Proposition}
\newtheorem{cor}[theorem] {Corollary}
\newtheorem{lem}[theorem]{Lemma}
\theoremstyle{definition}

\newtheorem{ex}[theorem]{Example}
\newtheorem{defin}[theorem]{Definition}
\newtheorem{remark}[theorem]{Remark}

\numberwithin{equation}{section}

\author{Alexander A. Gaifullin}

\thanks{This work was supported by the Russian Science Foundation under grant no.~26-11-00052,\\ \texttt{https:/\!/rscf.ru/en/project/26-11-00052/}.}


\title{On a theorem by Minahan}
\date{}

\address{Steklov Mathematical Institute of Russian Academy of Sciences, Moscow, Russia}
\address{Lomonosov Moscow State University, Russia}
\email{agaif@mi-ras.ru}

\begin{document}

\begin{abstract}
 Minahan has recently proved that the complex of homologous curves of a closed orientable surface of genus~$g$ is $(g-3)$-acyclic. This result has turned out to be extremely useful in the study of the homology of the Torelli groups~$\I_g$. First, Minahan and  Putman used it to prove that the rational homology group~$H_2(\I_g;\Q)$ is finite-dimensional for $g\ge 5$, and then the author used it to obtain the following general result: the group $H_k(\I_g;\Z)$ is finitely generated whenever $k\le g-2$. The present paper is devoted to presenting Minahan's result for ``geometrically minded topologists.'' In this presentation, the proof does not use spectral sequences at all and relies exclusively on Morse theory for simplicial complexes in the spirit of Bestvina and Brady. Moreover, reworking Minahan's proof in this geometric language allows us to obtain a stronger result: the complex of homologous curves is not only $(g-3)$-acyclic, but also $(g-3)$-connected.
\end{abstract}

\maketitle

\section{Introduction}

Let $S=S_g$ be an oriented closed surface of genus~$g$. Let $\CC(S)$ denote the complex of curves of~$S$ (see~\cite[Section~4.1]{FaMa12}). Recall that $\CC(S)$ is a simplicial complex whose vertices are isotopy classes of simple closed curves on~$S$, and whose simplices are spanned by finite sets of vertices such  that the corresponding isotopy classes admit pairwise disjoint representatives. Let $x\in H_1(S;\Z)$ be a primitive homology class, and let $\CC_x(S)\subseteq\CC(S)$ be the subcomplex spanned by the isotopy classes of all simple closed curves in the homology class~$x$.

Minahan~\cite{Min23a} proved that the complex~$\CC_x(S)$ is $(g-3)$-acyclic. This result has turned out to be extremely useful in the study of the homology of the Torelli groups~$\I_g$. First, Minahan~\cite{Min23b} used it to prove that the rational homology group~$H_2(\I_g;\Q)$ is finite-dimensional for $g\ge 51$, and then Minahan and  Putman~\cite{MiPu25} extended this result to all $g\ge 5$. Further, the author~\cite{Gai26} used the $(g-3)$-acyclicity of~$\CC_x(S)$ to obtain the following general result: the group $H_k(\I_g;\Z)$ is finitely generated whenever $k\le g-2$.

Nevertheless, the first three versions of the preprint~\cite{Min23a} contained  mistakes (see Example~\ref{example_mistake} for the most important of them). These mistakes seem to be corrected in the next version~\cite{Min_new} of this preprint. Daniel Minahan has sent me its draft personally, but unfortunately, its final version still hasn't appeared. Moreover, in this new version the proof became quite technical, using Quillen's spectral sequence and Quillen's Theorem~A. The present paper is mostly expository, devoted to presenting Minahan's result (with the mistakes corrected) for ``geometrically minded topologists.'' In this presentation, the proof does not use spectral sequences at all and relies exclusively on Morse theory for simplicial complexes in the spirit of Bestvina and Brady~\cite{BeBr97}. In view of the importance of Minahan's result, such a self-contained exposition of it seems to be useful, especially because the final version of~\cite{Min_new} still has not appeared. Moreover, reworking Minahan's proof in this geometric language allows us to obtain a stronger result: the complex~$\CC_x(S)$ is not only $(g-3)$-acyclic, but also $(g-3)$-connected\footnote{Andrew Putman has independently proved that $\CC_x(S)$ is simply-connected for $g\ge4$, see~\cite{Put_new}. Note that the simply-connectedness is enough for the application in~\cite{MiPu25}, but not for the application in~\cite{Gai26}.}.

\begin{theorem}\label{thm_main}
 Let $g\ge 3$ and let $x\in H_1(S_g;\Z)$ be a primitive homology class. Then the complex $\CC_x(S_g)$ is $(g-3)$-connected.
\end{theorem}

This theorem is a natural analogue of a theorem by Looijenga~\cite{Loo11} who proved that the complex of separating curves on a closed surface of genus~$g$ is $(g-3)$-connected.

A CW complex is said to be \textit{$k$-spherical} if it is homotopy equivalent to a wedge of $k$-dimensional spheres. It is  convenient to say that a complex is \textit{$(-1)$-spherical} if and only if it is empty.

Any maximal simplex of the complex~$\CC_x(S_g)$ contains $g-1$ vertices. Therefore $\dim(\CC_x(S_g))=g-2$. Thus Theorem~\ref{thm_main} implies the following corollary.

\begin{cor}
 If $g\ge 3$, then the complex $\CC_x(S_g)$ is $(g-2)$-spherical.
\end{cor}

The author would like to emphasize that, in his opinion, the content of the present paper does not provide a new proof of Minahan's theorem, but rather the same proof in spirit, presented in a somewhat different language and with the mistakes corrected. In fact, our exposition follows the same scheme as Minahan's exposition, but in the third version of his preprint~\cite{Min23a} rather than in the latest version~\cite{Min_new} (which is still to appear). The most important substantive difference is that we use more refined Morse functions. In fact, our approach consists precisely in transferring all the complexity of the proof to the construction of more complicated but more convenient Morse functions, which makes it possible to simplify the remaining steps. Another difference is that we prove the key Proposition~\ref{propos_D_conn} on the connectivity of the complex of draining cycles of a cobordism (see Lemma~6.1 in version 3 of~\cite{Min23a}) only in the case of a balanced cobordism. This complicates the induction step (since we have to add boundary components to both parts of the boundary of the cobordism simultaneously), but allows us to avoid a number of problems related to the non-sharpness of certain Morse functions.

\subsection*{Notation and conventions}

A \textit{multicurve} is a union of finitely many pairwise disjoint and pairwise non-isotopic homotopically non-trivial simple closed curves on a surface. A multicurve is said to be \textit{oriented} if all its components are endowed with orientations. An \textit{arc} on a surface with boundary~$\Sigma$ is a simple curve~$\alpha$ with endpoints on the boundary of~$\Sigma$ and the interior contained in the interior of~$\Sigma$. A \textit{multiarc} is the  union of finitely many pairwise non-isotopic arcs with pairwise disjoint interiors. For arcs and multiarcs all isotopies are assumed to fix the boundary pointwise.
We do not distinguish between a simple closed curve  (multicurve, arc, or multiarc) and its isotopy class.

If $M$ is a multicurve or a multiarc on a surface~$S$, then we denote by~$S\setminusarrow M$ the compact surface obtained by removing from~$S$ an open regular neighborhood of~$M$.

By a \textit{cobordism} we always mean an oriented connected compact surface~$\Sigma$ with a partition of its boundary components into  two non-empty parts~$B_+(\Sigma)$ and~$B_-(\Sigma)$. All boundary components in~$B_+(\Sigma)$ are always oriented so that $\Sigma$ lies to their left, and all boundary components in~$B_-(\Sigma)$ are oriented so that $\Sigma$ lies to their right. (Usually, in the definition of a cobordism, the parts~$B_+(\Sigma)$ and~$B_-(\Sigma)$ are allowed to be empty. We would like to emphasize that throughout this paper we use a more restrictive definition and require these parts to be non-empty.)  When $\Sigma$ is clear from the context, we will usually write~$B_{\pm}$ instead of~$B_{\pm}(\Sigma)$.

Recall that a CW complex~$X$ is said to be \textit{$k$-connected} (with $k\ge 0$) if $X$ is connected and $\pi_i(X)=0$ for $1\le i\le k$; $X$ is said to be \textit{$(-1)$-connected} if it is nonempty; all CW complexes are said to be \textit{$(-2)$-connected}, as well as \textit{$k$-connected} for every $k\le -2$.

We denote by $X*Y$ the join of~$X$ and~$Y$. We agree that $X*\varnothing=X$.

The following proposition is standard.

\begin{propos}\label{propos_join_conn}
 Let $X_1,\ldots,X_k$ be CW complexes such that $X_i$ is $q_i$-connected. Then the join
 $
 X_1*\cdots *X_k
 $
 is $q$-connected with
 $$
 q=-2+\sum_{i=1}^k(q_i+2).
 $$
\end{propos}

If $S$ is a compact surface, then we set
$$
e(S)=-\chi(S),
$$
where $\chi(S)$ is the Euler characteristic of~$S$. For a connected compact oriented surface~$S$ of genus~$g$ with $b$ boundary components, we have
$$
e(S)=2g-2+b.
$$

Throughout the paper we use the symbol~$\cong$ for isomorphisms of posets or simplicial complexes, the symbol~$\approx$ for homeomorphisms, and the symbol~$\simeq$ for homotopy equivalencies.

\subsection*{Outline of the paper} This paper is organized as follows. Section~\ref{section_poset} contains preliminaries on posets, their order complexes, and PL Morse functions in the sense of Bestvina and Brady. In Section~\ref{section_split}, we study the complex of splitting curves for a cobordism; our main result (Proposition~\ref{propos_splitting}) is a stronger analogue of Proposition~4.1 in~\cite{Min23a}: we prove connectivity rather than acyclicity. Section~\ref{section_BBM} contains preliminaries on the Bestvina--Bux--Margalit complex of minimizing cycles. In Section~\ref{section_drain}, we recall the construction of the complex of draining cycles~$\D(\Sigma)$ for a cobordism~$\Sigma$ (more precisely, our complex of draining cycles is the barycentric subdivision of the complex of draining cycles used in~\cite{Min23a}), and formulate the main technical result on its connectivity (Proposition~\ref{propos_D_conn}). After that we define several simplicial complexes related to~$\D(\Sigma)$, which then will be used in the inductive proof of Proposition~\ref{propos_D_conn}. All these simplicial complexes are order complexes of certain posets. The original definitions of these posets are not always convenient to work with. Therefore in Section~\ref{section_cone}, we give alternative characterizations of the same posets in terms of the cones of linear relations among the homology classes of the components of multicurves. In Section~\ref{section_cut}, we prove auxiliary results on the complements of multicurves corresponding to certain cells of the complex of minimizing cycles, as well as the complements of certain multicurves on cobordisms corresponding to elements of posets defined in Section~\ref{section_drain}. Sections~\ref{section_F}--\ref{section_Psi} are central in the present paper. In them we construct three PL Morse functions~$F$, $\Phi$, and~$\Psi$, respectively, and study their properties. The function~$F$ is a Morse function on the complex of minimizing cycles; in the end of Section~\ref{section_F} we use it to derive Theorem~\ref{thm_main} from Proposition~\ref{propos_D_conn}. The functions~$\Phi$ and~$\Psi$ are defined on certain posets defined Section~\ref{section_drain}. They are used in the inductive proof of Proposition~\ref{propos_D_conn}. We study these two functions in Sections~\ref{section_Phi} and~\ref{section_Psi}, respectively. Finally, in Section~\ref{section_proof_main_prop}, we complete the proof of Proposition~\ref{propos_D_conn}.

\subsection*{Acknowledgements} The author is grateful to Igor Patsankov, Vasilii Rozhdestvenskii, and Andrei Vladimirov for fruitful discussions, and to Daniel Minahan and Andrew Putman for sending to the author drafts of their preprints~\cite{Min_new} and~\cite{Put_new}, respectively, before they become publicly available.
\smallskip

No AI tools were used in obtaining the results of this paper. AI was used solely for grammar checking and proofreading.

\section{Posets and Morse functions}\label{section_poset}

Let $(\CP,\preceq)$ be a poset, and let $\prec$ denote the corresponding strict partial order. Recall that the \textit{order complex}~$\Delta(\CP)$ is the simplicial complex with vertex set~$\CP$ whose simplices are spanned by all finite chains $x_0\prec\cdots\prec x_k$ in~$\CP$.

With an element $x\in \CP$, we associate the following two subposets of~$\CP$:
\begin{align}
\CK_x&=\{y\in \CP:y\prec x\},\\
\CL_x&=\{y\in \CP:y\succ x\}.
\end{align}
Then there is a natural isomorphism of simplicial complexes
\begin{equation}\label{eq_Lk}
 \Lk(x,\Delta(\CP))\cong \Delta(\CK_x)*\Delta(\CL_x).
\end{equation}
In what follows we will always identify these two complexes via this isomorphism.

Bestvina and Brady~\cite{BeBr97} developed Morse theory for affine cell complexes. We will use their results in the simplest case, namely for simplicial complexes of the form~$\Delta(\CP)$. For a simplicial complex, it is enough to specify a function on the vertices; such a function then extends linearly to the simplices. Thus, in the case under consideration, Definition~2.2 in~\cite{BeBr97} takes the following form.

\begin{defin}\label{defin_Morse}
A map $f\colon \CP\to \R$ is a \textit{Morse function} on~$\Delta(\CP)$ if
\begin{itemize}
 \item $f(x)\ne f(y)$ whenever $x$ and~$y$ are distinct and comparable;
 \item the closure of the image of~$f$ is discrete in~$\R$.
\end{itemize}
\end{defin}

\begin{remark}
This definition is \textit{not} equivalent to the definition of a discrete Morse function due to Forman~\cite{For98}.
\end{remark}

If $x\in \CP$, then the \textit{ascending link}~$\Lk^{\uparrow}(x,\Delta(\CP))$ is the full subcomplex of~$\Lk(x,\Delta(\CP))$ spanned by all vertices~$y$ such that $f(y)>f(x)$, and the \textit{descending link}~$\Lk^{\downarrow}(x,\Delta(\CP))$ is the full subcomplex of~$\Lk(x,\Delta(\CP))$ spanned by all vertices~$y$ such that $f(y)<f(x)$. We will write $\Lk^{\uparrow f}$ and $\Lk^{\downarrow f}$ instead of~$\Lk^{\uparrow}$ and $\Lk^{\downarrow}$, respectively, when we need to specify the function~$f$ explicitly.
Let $\CK_x^{\uparrow}$ and $\CK_x^{\downarrow}$ be the subposets of~$\CK_x$ consisting of all~$y$ with $f(y)>f(x)$ and all~$y$ with $f(y)<f(x)$, respectively, and let $\CL_x^{\uparrow}$ and $\CL_x^{\downarrow}$ be the subposets of~$\CL_x$ defined analogously. Then isomorphism~\eqref{eq_Lk} induces isomorphisms
\begin{align}\label{eq_Lk_up}
 \Lk^{\uparrow}(x,\Delta(\CP))&\cong \Delta(\CK^{\uparrow}_x)*\Delta(\CL^{\uparrow}_x),\\
 \Lk^{\downarrow}(x,\Delta(\CP))&\cong \Delta(\CK^{\downarrow}_x)*\Delta(\CL^{\downarrow}_x).
 \label{eq_Lk_down}
\end{align}

For $a\in\R\cup\{+\infty\}$, we denote by $\CP_{(-\infty,a]}$ the pre-image of~$(-\infty,a]$ under the map~$f$. We have the following observation  (compare with~\cite[Lemma~2.5]{BeBr97}).

\begin{propos}\label{propos_MF_cone}
If $a<b$ and the segment~$(a,b]$ contains only one point~$r$ of~$f(\CP)$, then $\Delta\bigl(\CP_{(-\infty,b]}\bigr)$ is isomorphic to $\Delta\bigl(\CP_{(-\infty,a]}\bigr)$ with a cone attached over each copy of\/~$\Lk^{\downarrow}(x,\Delta(\CP))$, where $x$ ranges over the vertices with $f(x)=r$.
\end{propos}

If the descending links~$\Lk^{\downarrow}(x,\Delta(\CP))$ are $k$-connected for some~$k$, then this proposition allows one to deduce the connectivity properties of~$\CP_{(-\infty,a]}$ from that of~$\CP_{(-\infty,b]}$, and vice versa. Moreover, to do this, it is completely immaterial whether the restriction of~$f$ to~$\CP_{(-\infty,a]}$ satisfies conditions from Definition~\ref{defin_Morse} or not. Therefore we arrive at the following definition and proposition.

\begin{defin}\label{defin_MF_rel}
 Let $\CP$ be a poset, and $\CQ\subseteq\CP$ a subposet. A map $f\colon \CP\to \R$ is a \textit{Morse function} on~$(\Delta(\CP),\Delta(\CQ))$ if
\begin{itemize}
 \item there exists $a\in\R$ such that $f(x)\le a$ for all $x\in\CQ$ and $f(x)>a$ for all $x\in\CP\setminus\CQ$;
 \item $f(x)\ne f(y)$ whenever $x,y\in\CP\setminus\CQ$ are distinct and comparable;
 \item the closure of the set $f(\CP\setminus\CQ)$ is discrete in~$\R$.
\end{itemize}
\end{defin}

\begin{propos}\label{propos_MF_k}
 Let $f$ be a Morse function on~$(\Delta(\CP),\Delta(\CQ))$ such that the descending links $\Lk^{\downarrow}(x,\Delta(\CP))$ are $k$-connected for all~$x\in\CP\setminus\CQ$. Then the following assertions hold.
 \begin{enumerate}
  \item If $\Delta(\CQ)$ is $(k+1)$-connected, then $\Delta(\CP)$ is $(k+1)$-connected as well.
  \item If $\Delta(\CP)$ is $k$-connected, then $\Delta(\CQ)$ is $k$-connected as well.
 \end{enumerate}
\end{propos}

\begin{proof}
Though this proposition is well known, we include its proof for the convenience of the reader.
The standard induction using Proposition~\ref{propos_MF_cone}, the Mayer--Vietoris and the Seifert--Van Kampen theorems (cf.~\cite[Corollary~2.6]{BeBr97}) yields that the inclusion $\Delta(\CQ)\hookrightarrow \Delta(\CP)$ induces:
\begin{itemize}
 \item[(a)]  an isomorphism in~$\widetilde{H}_i$ for $i\le k$, and an epimorphism in~$\widetilde{H}_{k+1}$,
 \item[(b)] an isomorphism in~$\pi_1$ if $k\ge1$,
 \item[(c)] an epimorphism in~$\pi_1$ if $k\ge 0$.
\end{itemize}

Assertion~(1) is obvious for~$k\le -1$. If $k\ge 0$, then $\Delta(\CQ)$ is simply-connected.  From~(c) it follows that $\Delta(\CP)$ is also simply-connected. Therefore (a) and the Hurewicz theorem imply that $\Delta(\CP)$ is $(k+1)$-connected.

Assertion~(2) is obvious for~$k\le 0$. If $k\ge 1$, then $\Delta(\CP)$ is simply-connected. From~(b) it follows that $\Delta(\CQ)$ is also simply-connected. Therefore (a) and the Hurewicz theorem imply that $\Delta(\CQ)$ is $k$-connected.
\end{proof}

If~$\CP_1$ and~$\CP_2$ are posets, then their \textit{direct product} is the set $\CP_1\times\CP_2$ equipped with the \textit{product order}: $(x_1,x_2)\preceq(y_1,y_2)$ if and only if $x_1\preceq y_1$ and $x_2\preceq y_2$. It is a standard fact that there is a canonical PL homeomorphism
$$
\Delta(\CP_1\times\CP_2)\approx \Delta(\CP_1)\times\Delta(\CP_2).
$$

The notion of the join of two posets is somewhat less standard. We define the \textit{join} $\CP_1\diamond \CP_2$ as follows. First, add to~$\CP_i$ a smallest extra element~$m_i$, i.e., set $\widehat{\CP}_i=\CP_i\cup\{m_i\}$ with $m_i\prec x$ for all $x\in\CP_i$. Then consider the direct product $\widehat{\CP}_1\times\widehat{\CP}_2$ and set
$$
\CP_1\diamond\CP_2=\left(\widehat{\CP}_1\times\widehat{\CP}_2\right)\setminus\{(m_1,m_2)\}.
$$
The proof of the following  proposition is straightforward.

\begin{propos}
 There is a canonical PL homeomorphism
 $$
 \Delta(\CP_1\diamond\CP_2)\approx \Delta(\CP_1)*\Delta(\CP_2).
 $$
\end{propos}

\begin{remark}
 In general, this PL homeomorphism is not an isomorphism of simplicial complexes. More precisely, $\Delta(\CP_1\diamond\CP_2)$ is a subdivision of~$\Delta(\CP_1)*\Delta(\CP_2)$. There is another way to define a join of two poset such that the order complex of the join is isomorphic to~$\Delta(\CP_1)*\Delta(\CP_2)$. This is why we prefer to denote the join of posets defined above by~$\diamond$ rather than by~$*$.
\end{remark}

It is convenient to identify $\CP_1$ and~$\CP_2$ with the subsets $\CP_1\times\{m_2\}$ and~$\{m_1\}\times\CP_2$ of~$\CP_1\diamond\CP_2$, respectively. Then
$$
\CP_1\diamond\CP_2=\CP_1\sqcup(\CP_1\times\CP_2)\sqcup\CP_2.
$$

The proof of the following  proposition is also straightforward.

\begin{propos}\label{propos_def_retract}
 If $\CQ\subseteq\CP_1\diamond\CP_2$ is a subposet such that $\CQ\supseteq\CP_1$ and $\CQ\cap\CP_2=\varnothing$. Then $\Delta(\CP_1)$ is a strong deformation retract of~$\Delta(\CQ)$.
\end{propos}

\section{Complex of splitting curves}\label{section_split}

\subsection{Connectivity of the complex of splitting curves}
Let $\Sigma$ be a cobordism. Recall that we require that both parts~$B_+(\Sigma)$ and~$B_-(\Sigma)$ of the boundary of~$\Sigma$ are nonempty.

A simple closed curve~$\gamma$ on~$\Sigma$ is called \textit{splitting} if
\begin{itemize}
 \item $\gamma$ separates~$B_+(\Sigma)$ from~$B_-(\Sigma)$, i.e., $B_+(\Sigma)$ is contained in one connected component of~$\Sigma\setminus\gamma$, while $B_-(\Sigma)$ is contained in the other connected component of~$\Sigma\setminus\gamma$,  and
 \item $\gamma$ is not isotopic to a boundary component of~$\Sigma$.
\end{itemize}
We agree that we always orient any splitting curve so that the component of~$\Sigma\setminus\gamma$ containing~$B_+(\Sigma)$ lies to the right of~$\gamma$.

The \textit{complex of splitting curves}~$\CC_{\spl}(\Sigma)$ is the full subcomplex of the complex of curves~$\CC(\Sigma)$ spanned by all splitting curves. We denote by $\CS(\Sigma)$ the poset of (nonempty) simplices of~$\CC_{\spl}(\Sigma)$, i.e., the poset of nonempty multicurves consisting of splitting curves, ordered by inclusion. Then the order complex $\Delta(\CS(\Sigma))$ is isomorphic to the barycentric subdivision of~$\CC_{\spl}(\Sigma)$.

We denote by~$\bbone_A$ the indicator function of a condition~$A$, which evaluates to~$1$ when the condition~$A$ holds true, and~$0$ otherwise.

The goal of this section is to prove the following proposition.

\begin{propos}\label{propos_splitting}
 Let $\Sigma$ be a cobordism that is not homeomorphic to an annulus. Then the complex $\CC_{\spl}(\Sigma)$ is $s(\Sigma)$-spherical, where
$$
s(\Sigma)=g(\Sigma)-2+\bbone_{|B_+(\Sigma)|\ge 2}+\bbone_{|B_-(\Sigma)|\ge 2}.
$$
\end{propos}

In the cases where the number of the boundary components of~$\Sigma$ is~$2$ or~$3$, it is convenient for us to restate this proposition as follows.

\begin{cor}\label{cor_split_2}
 If $|B_+(\Sigma)|=|B_-(\Sigma)|=1$ and $\Sigma$ is not homeomorphic to an annulus, then the complex $\CC_{\spl}(\Sigma)$ is $(e(\Sigma)/2-2)$-spherical, and therefore $(e(\Sigma)/2-3)$-connected.
\end{cor}

\begin{cor}\label{cor_split_3}
 If $|B_+(\Sigma)|+|B_-(\Sigma)|=3$, then the complex $\CC_{\spl}(\Sigma)$ is $(e(\Sigma)/2-3/2)$-spherical, and therefore $(e(\Sigma)/2-5/2)$-connected.
\end{cor}

The proof of Proposition~\ref{propos_splitting} takes the rest of this section.

\begin{lem}\label{lem_dim_C_split}
 If $\Sigma$ is not homeomorphic to an annulus, then $\dim(\CC_{\spl}(\Sigma))=s(\Sigma)$.
\end{lem}
\begin{proof}
 Let $[\gamma_0,\ldots,\gamma_k]$ be a maximal simplex of~$\CC_{\spl}(\Sigma)$. Then the multicurve $$M=\gamma_0\cup\cdots\cup\gamma_k$$ separates~$\Sigma$ into $k+2$ pieces such that one of the pieces contains all components of~$B_+(\Sigma)$ (we denote this piece by~$\Sigma_+$), another piece~$\Sigma_-$ contains all components of~$B_-(\Sigma)$, and any of the other pieces~$\Sigma_1,\ldots,\Sigma_k$ is bounded by some pair of curves~$\gamma_i$ and~$\gamma_j$. Since the curves $\gamma_0,\ldots,\gamma_k$ are not isotopic to each other, we have $g(\Sigma_i)\ge 1$ for $i=1,\ldots,k$. Moreover, $g(\Sigma_+)\ge 1$ whenever $|B_+(\Sigma)|=1$, and $g(\Sigma_-)\ge 1$ whenever $|B_-(\Sigma)|=1$. It follows that
 $$
 g(\Sigma)=g(\Sigma_+)+g(\Sigma_-)+g(\Sigma_1)+\cdots+g(\Sigma_k)\ge k+2-\bbone_{|B_+(\Sigma)|\ge 2}-\bbone_{|B_-(\Sigma)|\ge 2}.
 $$
 Hence $k\le s(\Sigma)$, and therefore $\dim(\CC_{\spl}(\Sigma))\le s(\Sigma)$. Vice versa, there exists a multicurve $M=\gamma_0\cup\cdots\cup\gamma_{s(\Sigma)}$ consisting of splitting components such that $M$ separates~$\Sigma$ into pieces $\Sigma_+,\Sigma_-,\Sigma_1,\ldots,\Sigma_{s(\Sigma)}$ with $g(\Sigma_+)=\bbone_{|B_+(\Sigma)|=1}$, $g(\Sigma_-)=\bbone_{|B_-(\Sigma)|=1}$, and $g(\Sigma_i)=1$ for $i=1,\ldots,s(\Sigma)$. Thus $\dim(\CC_{\spl}(\Sigma))=s(\Sigma)$.
 \end{proof}

 Proposition~\ref{propos_splitting} will be proved by the induction on
 $$e(\Sigma)=2g(\Sigma)-2+|B_+(\Sigma)|+|B_-(\Sigma)|.$$

 \textsl{Base case.} If $e(\Sigma)=1$, then $\Sigma$ is a pair of pants, i.e., sphere with three holes. Hence $s(\Sigma)=-1$. The complex $\CC_{\spl}(\Sigma)$ is empty, and therefore $(-1)$-spherical, as required.
 \smallskip

 \textsl{Induction step.} Assume that $e(\Sigma)\ge2$, and the assertion of Proposition~\ref{propos_splitting} holds true for all cobordisms~$\Xi$ with $e(\Xi)<e(\Sigma)$.

 If $|B_+(\Sigma)|\ge 2$, then we choose two points~$p$ and~$q$ on distinct components of~$B_+(\Sigma)$, and if $|B_+(\Sigma)|=1$, then we choose two distinct points~$p$ and~$q$ on the (single) component of~$B_+(\Sigma)$. Following Harer~\cite{Har85}, consider the following simplicial complex $\CA=\CA_{\mathrm{nosep}}(\Sigma,p,q)$. The vertices of~$\CA$ are the isotopy classes of arcs~$\alpha$ on~$\Sigma$ starting at~$p$ and finishing at~$q$, and such that $\alpha$ does not separate~$\Sigma$. A finite set of vertices~$\alpha_0,\ldots,\alpha_k$ spans a simplex if and only if these isotopy classes of arcs have representatives with pairwise disjoint interiors and whose union does not separate~$\Sigma$. (In notation from~\cite{Har85}, $\CA$ is the complex $BX(\{p,q\},\{p\})$.) The following proposition is a partial case of Theorem~1.4 in~\cite{Har85}.

 \begin{propos}\label{propos_Harer}
  The simplicial complex~$\CA$ is $(2g(\Sigma)-1+\bbone_{|B_+(\Sigma)|\ge2})$-spherical.
 \end{propos}

 Set $\CS=\CS(\Sigma)$. Let $\CZ$ be the poset of (nonempty) simplices of~$\CA$; in other words, $\CZ$ is the poset of nonempty multiarcs~$N$ on~$\Sigma$ such that each component of~$N$ has one endpoint at~$p$ and another at~$q$, and $N$ does not separate~$\Sigma$. Then the order complexes~$\Delta(\CS)$ and~$\Delta(\CZ)$ are isomorphic to the barycentric subdivisions of~$\CC_{\spl}(\Sigma)$ and~$\CA$, respectively.  Further, let
 $$
 \CP\subseteq \CS\diamond\CZ=\CS\sqcup(\CS\times\CZ)\sqcup\CZ
 $$
 be the subposet consisting of all pairs~$(M,N)$ such that $M\in\CS\cup\{\varnothing\}$, $N\in\CZ\cup\{\varnothing\}$, at least one of~$M$ and~$N$ is nonempty, and $M$ and~$N$ have disjoint representatives. It follows immediately from the definition that $\CP$ contains both~$\CS$ and~$\CZ$. We set $\CQ_1=\CP\setminus\CZ$ and $\CQ_2=\CP\setminus\CS$. By Proposition~\ref{propos_def_retract}, there are homotopy equivalences
 \begin{align}
  \Delta(\CQ_1)&\simeq\Delta(\CS)\approx \CC_{\spl}(\Sigma),\label{eq_Q1}\\
  \Delta(\CQ_2)&\simeq\Delta(\CZ)\approx \CA.\label{eq_Q2}
 \end{align}

\subsection{Morse function on $(\Delta(\CP),\Delta(\CQ_1))$} In this subsection, we prove the following proposition.

\begin{propos}\label{propos_PQ1}
 There is a Morse function~$\varphi$ on $(\Delta(\CP),\Delta(\CQ_1))$ such that the descending links of all vertices in~$\CP\setminus\CQ_1$ are $(s(\Sigma)-1)$-connected.
\end{propos}

We define a function $\varphi\colon\CP\to \R$ by
$$
\varphi(M,N)=\left\{
\begin{aligned}
 &0&&\text{if }M\ne\varnothing,\\
 &|N|&&\text{if }M=\varnothing.
\end{aligned}
\right.
$$
Then $\varphi$ is a Morse function on~$(\Delta(\CP),\Delta(\CQ_1))$. Let
$$
\Lk^{\downarrow\varphi}(N)=\Lk^{\downarrow\varphi}\bigl((\varnothing,N),\Delta(\CP)\bigr)
$$
be the descending link of a vertex~$N\in\CZ$ in~$\Delta(\CP)$ with respect to~$\varphi$.

For $N\in\CZ$, we denote by~$\CS_N$ the subposet of~$\CS$ consisting of all multicurves~$M$ such that $M\cap N=\varnothing$. Since $N$ does not separate~$\Sigma$, the surface $\Xi=\Sigma\setminusarrow N$ is again a cobordism; here we set $B_-(\Xi)=B_-(\Sigma)$, and $B_+(\Xi)$ is the set of all other boundary components of~$\Xi$.

The proof of Proposition~\ref{propos_PQ1} will be divided into several lemmas.

\begin{lem}\label{lem_YN}
 \textnormal{(1)} If $|B_+(\Xi)|\ge 2$, then $\Delta(\CS_N)$ is homeomorphic to~$\CC_{\spl}(\Xi)$.

 \textnormal{(2)} If $|B_+(\Xi)|=1$ and $\Xi$ is not homeomorphic to an annulus, then $\Delta(\CS_N)$ is contractible.

 \textnormal{(3)} If\/ $\Xi$ is homeomorphic to an annulus, then $\Delta(\CS_N)$ is empty.
\end{lem}

\begin{proof}
  If $|B_+(\Xi)|\ge 2$, then the splitting curves on~$\Xi$ are exactly the splitting curves on~$\Sigma$ that are disjoint from~$N$. Hence $\CS_N=\CS(\Xi)$, and therefore $\Delta(\CS_N)$ is isomorphic to the barycentric subdivision of~$\CC_{\spl}(\Xi)$.

 Now suppose that $|B_+(\Xi)|=1$. Let $\gamma_0$ be the single boundary component in~$B_+(\Xi)$. Since $N$ is nonempty, it follows that the part of the cobordism~$\Sigma$ enclosed between~$\gamma_0$ and~$B_+(\Sigma)$ is not an annulus. Consequently, $\gamma_0$ is not isotopic to a boundary component in~$B_+(\Sigma)$. If $\Xi$ is not homeomorphic to an annulus, then $\gamma_0$  is not isotopic to a boundary component in~$B_-(\Sigma)$, either. Hence $\gamma_0$ is a splitting curve on~$\Sigma$. All other splitting curves on~$\Sigma$ disjoint from~$N$ are exactly the splitting curves on~$\Xi$. It follows that $\CS_N=\{\gamma_0\}\diamond \CS(\Xi)$. Hence $\Delta(\CS_N)$ is homeomorphic to a cone, and therefore is contractible.

 If $\Xi$ is homeomorphic to an annulus, then no splitting curve on~$\Sigma$ is disjoint from~$N$, and thus $\CS_N$ is empty.
\end{proof}

\begin{lem}\label{lem_YN_con}
 If a multiarc $N\in \CZ$ consists of $n$ arcs, then the simplicial complex~$\Delta(\CS_N)$ is $(s(\Sigma)-n)$-connected.
\end{lem}

\begin{proof}
If $|B_+(\Xi)|=1$ and $\Xi$ is not homeomorphic to an annulus, then $\Delta(\CS_N)$ is contractible by part~(2) of Lemma~\ref{lem_YN}. Hence we may assume that either $|B_+(\Xi)|\ge2$ or $\Xi$ is an annulus.

If we remove from~$\Sigma$ an open regular neighborhood of any arc, then the Euler characteristic of the surface increases by~$1$. Therefore
$$e(\Xi)=e(\Sigma)-n.$$

First, suppose that $\Xi$ is an annulus. Then $e(\Xi)=0$ and $|B_-(\Sigma)|=|B_-(\Xi)|=1$. Hence
$$n=e(\Sigma)=2g(\Sigma)-1+|B_+(\Sigma)|.$$
Therefore
$$
s(\Sigma)-n=-g(\Sigma)-1 +\bbone_{|B_+(\Sigma)|\ge2}-|B_+(\Sigma)|\le -2.
$$
Consequently, $\Delta(\CS_N)=\varnothing$ is $(s(\Sigma)-n)$-connected.

Second, suppose that $|B_+(\Xi)|\ge 2$. If we remove from~$\Sigma$ an open regular neighborhood of an arc~$\alpha$ with endpoints on distinct components of~$\partial\Sigma$, then the genus of the surface does not change; if a nonseparating arc $\alpha$ has both endpoints on the same component of~$\partial\Sigma$, then the genus decreases by~$1$. It follows that if we consecutively remove from~$\Sigma$ the regular neighborhoods of the components of~$N$, then the genus decreases by at most~$n$. Moreover, if $|B_+(\Sigma)|\ge 2$, then the points $p$ and~$q$ lie on distinct components of~$\partial\Sigma$. Therefore, removing from~$\Sigma$ the first component of~$N$ does not change the genus. (Removing further components may still decrease the genus, since the property that the endpoints lie on different components of the boundary may fail after removing arcs.) Thus
 $$
 g(\Xi)\ge g(\Sigma)-n+\bbone_{|B_+(\Sigma)|\ge2}.
 $$
 Since $B_-(\Xi)=B_-(\Sigma)$ and $|B_+(\Xi)|\ge2$, we obtain
 $$
 s(\Xi)\ge s(\Sigma)-n+1.
 $$
By part~(1) of Lemma~\ref{lem_YN}, the complex~$\Delta(\CS_N)$ is homeomorphic to~$\CC_{\spl}(\Xi)$. Since $e(\Xi)<e(\Sigma)$ and $\Xi$ is not homeomorphic to an annulus, the induction hypothesis implies that $\CC_{\spl}(\Xi)$ is $s(\Xi)$-spherical, and therefore $(s(\Xi)-1)$-connected. Thus $\Delta(\CS_N)$ is $(s(\Sigma)-n)$-connected, as required.
\end{proof}

\begin{lem}\label{lem_Lk_phi_split}
 If $N\in\CZ$ is a multiarc consisting of~$n$ arcs, then there is a homotopy equivalence
 $$
 \Lk^{\downarrow\varphi}(N)\simeq S^{n-2}*\Delta(\CS_N).
 $$
\end{lem}

\begin{proof}
We have $\varphi(\varnothing,N)=n$.
By definition, the poset~$\CK_N^{\downarrow\varphi}$ consists of all nonempty multiarcs~$K\subsetneq N$ such that $\varphi(\varnothing,K)<n$. However, this inequality holds for every nonempty multiarc~$K\subsetneq N$. Hence all of them belong to~$\CK_N^{\downarrow\varphi}$. It follows that $\Delta\bigl(\CK_N^{\downarrow\varphi}\bigr)$ is isomorphic to the barycentric subdivision of the boundary of an $(n-1)$-simplex, and therefore homeomorphic to~$S^{n-2}$.

Further, $\CL_N^{\downarrow\varphi}$ consists of all pairs~$(M,K)\in\CP$ such that $K\supseteq N$ and $\varphi(M,K)<n$. But this inequality holds if and only if $M$ is nonempty. Hence $\CL_N^{\downarrow\varphi}$ consists of all pairs~$(M,K)\in\CS\times\CZ$ such that $K\supseteq N$ and $M$ is disjoint from~$K$. Let $\CY_N\subseteq\CL_N^{\downarrow\varphi}$ be the subposet consisting of all such pairs with $K=N$. Then $\Delta(\CY_N)$ is a deformation retract of~$\Delta\bigl(\CL_N^{\downarrow\varphi}\bigr)$, via the standard linear deformation retraction. On the other hand, $\CY_N\cong\CS_N$. Thus $\Delta\bigl(\CL_N^{\downarrow\varphi}\bigr)\simeq \Delta(\CS_N)$. The lemma follows.
\end{proof}

Proposition~\ref{propos_PQ1} follows from Lemmas~\ref{lem_YN_con} and~\ref{lem_Lk_phi_split}.

\subsection{Morse function on $(\Delta(\CP),\Delta(\CQ_2))$} In this subsection, we prove the following proposition.

\begin{propos}\label{propos_PQ2}
 There is a Morse function~$\psi$ on $(\Delta(\CP),\Delta(\CQ_2))$ such that the descending links of all vertices in~$\CP\setminus\CQ_2$ are $(s(\Sigma)-1)$-connected.
\end{propos}

\begin{figure}[!ht]
 \input{fig_split}
 \caption{Multicurve~$M=\gamma_1\cup\cdots\cup\gamma_m$}\label{fig_M}
\end{figure}
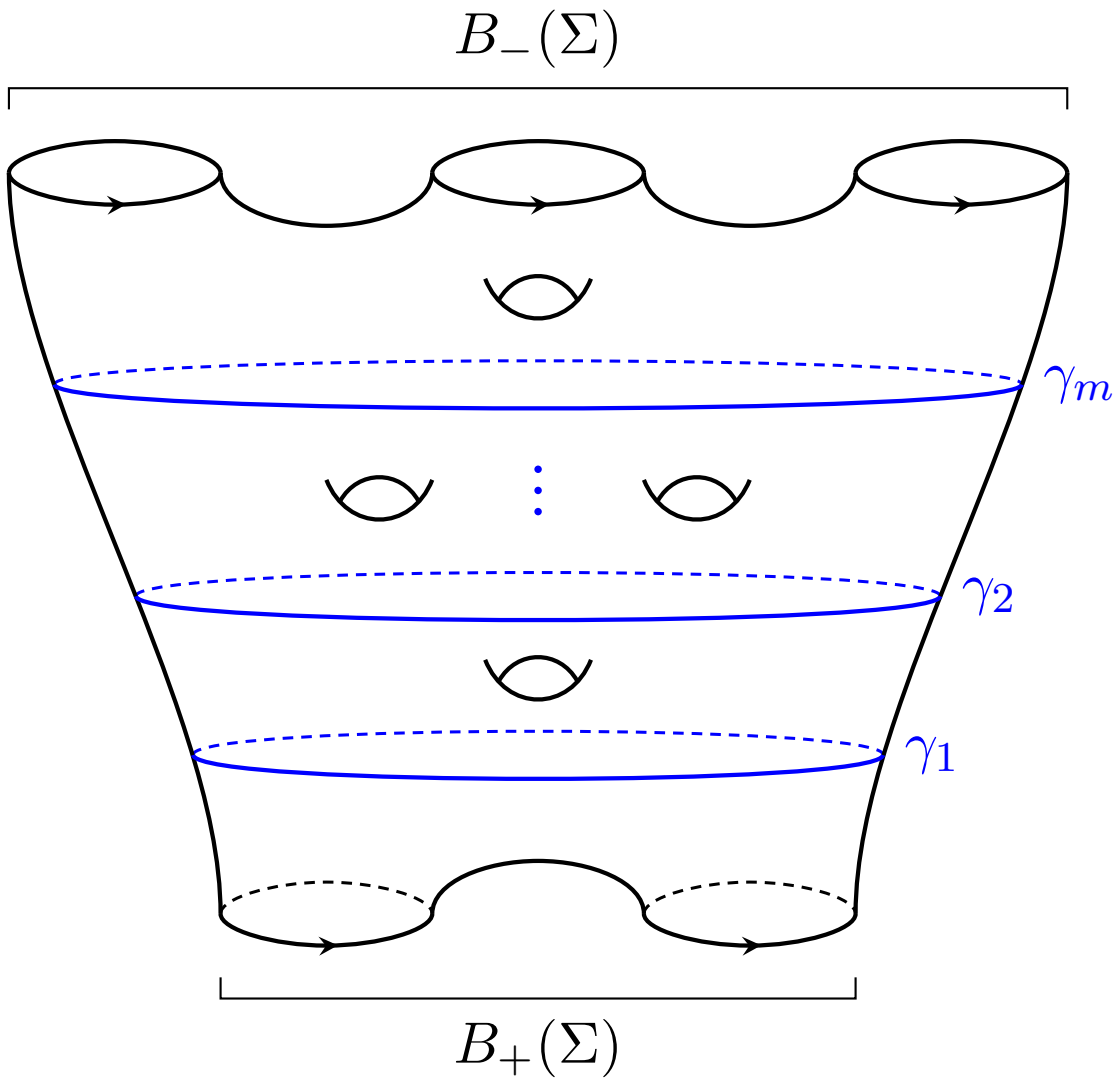

Let $M$ be an arbitrary multicurve in~$\CS$, i.e., a multicurve consisting of splitting components. Let $m$ be the number of the components of~$M$, and let $\gamma_1,\ldots,\gamma_m$ be the components of~$M$ numbered from $B_+(\Sigma)$ to $B_-(\Sigma)$, see Fig.~\ref{fig_M}. Let $g(M)$ denote the genus of the part of the surface~$\Sigma$ enclosed between~$\gamma_1$ and~$B_-(\Sigma)$.

We fix an $\varepsilon$ such that $0<\varepsilon<(s(\Sigma)+2)^{-1}$, and define a function $\psi\colon\CP\to \R$ by
$$
\psi(M,N)=\left\{
\begin{aligned}
 &0&&\text{if }N\ne\varnothing,\\
 &g(M)+1-\varepsilon|M|&&\text{if }N=\varnothing.
\end{aligned}
\right.
$$
By Lemma~\ref{lem_dim_C_split}, we have $\varepsilon|M|<1$ for all $M\in\CS$. Hence $\psi$ is a Morse function on~$(\Delta(\CP),\Delta(\CQ_2))$. Let
$$
\Lk^{\downarrow\psi}(M)=\Lk^{\downarrow\psi}\bigl((M,\varnothing),\Delta(\CP)\bigr)
$$
be the descending link of a vertex~$M\in\CS$ in~$\Delta(\CP)$ with respect to~$\psi$.

Consider the decomposition~\eqref{eq_Lk_down}:
$$
\Lk^{\downarrow\psi}(M)\cong \Delta\bigl(\CK_M^{\downarrow\psi}\bigr)*\Delta\bigl(\CL_M^{\downarrow\psi}\bigr).
$$

\begin{lem}\label{lem_Lk_psi_contr}
If $|M|\ge2$, then $\Delta\bigl(\CK_M^{\downarrow\psi}\bigr)$, and therefore~$\Lk^{\downarrow\psi}(M)$, is contractible.
\end{lem}

\begin{proof}
 By definition, the poset~$\CK_M^{\downarrow\psi}$ consists of all nonempty multicurves~$K\subsetneq M$ such that $\psi(K,\varnothing)<\psi(M,\varnothing)$. Let $M=\gamma_1\cup\cdots\cup\gamma_m$, with the components numbered as in Fig.~\ref{fig_M}.
 The inequality $\psi(K,\varnothing)<\psi(M,\varnothing)$ holds if and only if $g(K)<g(M)$, i.e., if and only if $K$ does not contain~$\gamma_1$. Consequently, the simplicial complex~$\Delta\bigl(\CK_M^{\downarrow\psi}\bigr)$ is isomorphic to the barycentric subdivision of the $(m-2)$-simplex with the vertices~$\gamma_2,\ldots,\gamma_m$. Hence it is contractible.
\end{proof}

Now suppose that $M=\gamma$ is a single splitting simple closed curve. Let $\Sigma_+$ and~$\Sigma_-$ be the connected components of~$\Sigma\setminusarrow\gamma$ adjacent to~$B_+(\Sigma)$ and~$B_-(\Sigma)$, respectively. Then $\Sigma_+$ and~$\Sigma_-$ are cobordisms with
$$
B_+(\Sigma_+)=B_+(\Sigma),\qquad B_-(\Sigma_+)=\gamma_+,\qquad B_+(\Sigma_-)=\gamma_-,\qquad B_-(\Sigma_-)=B_-(\Sigma),
$$
where $\gamma_+$ and~$\gamma_-$ are the boundary components of a regular neighborhood of~$\gamma$ lying in~$\Sigma_+$ and~$\Sigma_-$, respectively. We have $\CK_{\gamma}^{\downarrow\psi}=\varnothing$, and hence $\Lk^{\downarrow\psi}(\gamma)=\Delta\bigl(\CL_{\gamma}^{\downarrow\psi}\bigr)$.

\begin{lem}
 We have a homotopy equivalence
 $$
 \Lk^{\downarrow\psi}(\gamma)\simeq\CC_{\spl}(\Sigma_-)* \CA_{\mathrm{nosep}}(\Sigma_+,p,q).
 $$
\end{lem}

\begin{proof}
By definition, the poset $\CL_{\gamma}^{\downarrow\psi}$ consists of all pairs $(K,N)\in \CP$ such that $K$ contains~$\gamma$ and $\psi(K,N)<\psi(\gamma,\varnothing)$. This inequality holds for a pair $(K,N)\ne (\gamma,\varnothing)$ with $K\supseteq\gamma$ if and only if this pair satisfies at least one of the following two conditions:
\begin{enumerate}
 \item $N\ne\varnothing$, or
 \item $g(K)=g(\gamma)$, i.e.,  $K\setminus\gamma$ is contained in~$\Sigma_-$.
\end{enumerate}
Let $\CR_{\gamma}\subseteq \CL_{\gamma}^{\downarrow\psi}$ be the subposet consisting of all pairs $(K,N)$ such that $K\setminus\gamma$ is contained in~$\Sigma_-$. Then $\CR_{\gamma} \cong  \CS(\Sigma_-)\diamond\CZ(\Sigma_+)$, and therefore $\Delta(\CR_{\gamma})$ is  homeomorphic to $\CC_{\spl}(\Sigma_-)* \CA_{\mathrm{nosep}}(\Sigma_+,p,q)$.

It remains to prove that $\Delta(\CR_{\gamma})$ is a deformation retract of $\Delta\bigl(\CL_{\gamma}^{\downarrow\psi}\bigr)=\Lk^{\downarrow\psi}(\gamma)$. Indeed, a retraction $\Delta\bigl(\CL_{\gamma}^{\downarrow\psi}\bigr)\to \Delta(\CR_{\gamma})$ is induced by the map $r\colon \CL_{\gamma}^{\downarrow\psi}\to \CR_{\gamma}$ given by
$$
r(K,N)=(K_-,N),
$$
where $K_-$ is the submulticurve of~$K$ consisting of~$\gamma$ and all components of~$K$ that are contained in~$\Sigma_-$. Since $(K,N)\ne (\gamma,\varnothing)$ and $(K,N)$ satisfies conditions~(1) and~(2), it follows that either $N\ne\varnothing$ or the inclusion $\gamma\subset K_-$ is strict; therefore, $(K_-,N)$ does actually belong to~$\CR_{\gamma}$. Moreover, the constructed retraction extends to a linear deformation retraction.
\end{proof}

\begin{lem}\label{lem_Lk_psi_conn}
 The simplicial complex $\Lk^{\downarrow\psi}(\gamma)$ is $(s(\Sigma)-1)$-connected.
\end{lem}

\begin{proof}
Since $\gamma$ is not homotopic to a boundary component of~$\Sigma$, we have $e(\Sigma_-)<e(\Sigma)$, and $\Sigma_-$ is not homeomorphic to an annulus. Therefore, by the induction hypothesis, we obtain that the complex $\CC_{\spl}(\Sigma_-)$ is $(g(\Sigma_-)-2+\bbone_{|B_-(\Sigma)|\ge2})$-spherical.
By Proposition~\ref{propos_Harer}, the complex~$\CA_{\mathrm{nosep}}(\Sigma_+,p,q)$ is $(2g(\Sigma_+)-1+\bbone_{|B_+(\Sigma_+)|\ge2})$-spherical. Consequently, the complex $\Lk^{\downarrow\psi}(\gamma)\simeq \CC_{\spl}(\Sigma_-)* \CA_{\mathrm{nosep}}(\Sigma_+,p,q)$ is $k$-spherical for
$$
k=\bigl(g(\Sigma_-)-2+\bbone_{|B_-(\Sigma)|\ge2}\bigr)+(2g(\Sigma_+)-1+\bbone_{|B_+(\Sigma_+)|\ge2})+1=s(\Sigma)+g(\Sigma_+)\ge s(\Sigma).
$$
Hence it is $(s(\Sigma)-1)$-connected.
\end{proof}

Proposition~\ref{propos_PQ2} follows from Lemmas~\ref{lem_Lk_psi_contr} and~\ref{lem_Lk_psi_conn}.

\subsection{End of the induction step}
In this subsection, we complete the induction step in the proof of Proposition~\ref{propos_splitting}.

By~\eqref{eq_Q2} and Proposition~\ref{propos_Harer}, the complex $\Delta(\CQ_2)$ is $(2g(\Sigma)-1+\bbone_{|B_+(\Sigma)|\ge2})$-spherical. Since
$$
2g(\Sigma)-1+\bbone_{|B_+(\Sigma)|\ge2}\ge s(\Sigma),
$$
we obtain that $\Delta(\CQ_2)$ is $(s(\Sigma)-1)$-connected.
From Proposition~\ref{propos_PQ2} and part~(1) of Proposition~\ref{propos_MF_k} it follows that $\Delta(\CP)$ is also $(s(\Sigma)-1)$-connected. Further, by Proposition~\ref{propos_PQ1} and part~(2) of Proposition~\ref{propos_MF_k} it follows that $\Delta(\CQ_1)$ is $(s(\Sigma)-1)$-connected as well. Finally, by~\eqref{eq_Q1} we have $\CC_{\spl}(\Sigma)\simeq \Delta(\CQ_1)$. Therefore $\CC_{\spl}(\Sigma)$ is $(s(\Sigma)-1)$-connected. On the other hand, by Lemma~\ref{lem_dim_C_split}, we have $\dim(\CC_{\spl}(\Sigma))=s(\Sigma)$. Thus $\CC_{\spl}(\Sigma)$ is $s(\Sigma)$-spherical. This completes the proof of Proposition~\ref{propos_splitting}.

\section{Complex of minimizing cycles and links of its cells}\label{section_BBM}

The \textit{complex of cycles} (or \textit{complex of minimizing cycles}) was introduced by Bestvina, Bux, and Margalit~\cite{BBM10}. We recall their construction in a form convenient for us.

Fix an oriented closed surface $S$ of genus $g\ge 2$ and a primitive homology class $x\in H_1(S;\Z)$. Let $\fS$ denote the set of (isotopy classes of) oriented essential simple closed curves  on~$S$. Note that the two orientations of the same curve give different elements of~$\fS$. Consider the orthant $\R_{\ge0}^{\fS}$ of \textit{finite} linear combinations of curves from~$\fS$ with non-negative real coefficients.

An element $\balpha=\sum_{i=1}^m \lambda_i\alpha_i\in \R_{\ge0}^{\fS}$ (where the $\lambda_i$ are positive reals and $\alpha_i\in\fS$) is called a \textit{minimizing} \textit{$1$-cycle} for the homology class~$x$ if it satisfies the following conditions:
\begin{enumerate}
 \item the curves $\alpha_1,\ldots,\alpha_m$ are pairwise disjoint,
 \item $\sum_{i=1}^m \lambda_i[\alpha_i]=x$,
 \item the homology classes~$[\alpha_1],\ldots,[\alpha_m]$ admit no one-sided relations, i.e., relations of the form $\sum_{i\in I} [\alpha_i]=0$ for some  non-empty subset $I\subseteq \{1,\ldots,m\}$.
\end{enumerate}
The last condition, in particular, implies that all curves~$\alpha_i$ are non-separating. Note that two-sided relations, i.e., relations of the form $\sum_{i\in I} [\alpha_i]=\sum_{j\in J} [\alpha_j]$, are allowed.

The subset $\CB_x(S)\subseteq \R_{\ge0}^{\fS}$ consisting of all minimizing $1$-cycles for~$x$ is called the \textit{complex of cycles} (or \textit{complex of minimizing cycles}). This subset has the following natural structure of a regular cell complex. Given a $1$-cycle $\balpha=\sum_{i=1}^m \lambda_i\alpha_i\in \CB_x(S)$, we associate with it the oriented multicurve $M=\alpha_1\cup\cdots\cup\alpha_m$ on~$S$ consisting of all oriented curves that occur in~$\balpha$ with nonzero coefficients; this multicurve is called the \textit{support} of~$\balpha$ and is denoted by~$\supp(\balpha)$. Let $\CM$ be the set of all oriented multicurves on~$S$ that occur as the supports of minimizing $1$-cycles for~$x$. Then for each $M\in\CM$, the set of all minimizing $1$-cycles $\balpha\in \CB_x(S)$ with $\supp(\balpha)\subseteq M$ is a finite-dimensional (compact) convex polytope $P_M\subseteq \CB_x(S)$. Bestvina, Bux, and Margalit~\cite{BBM10} showed that the polytopes~$P_M$ meet face-to-face and give a regular cell decomposition of~$\CB_x(S)$. Also they gave the following formula for the dimension of~$P_M$.

\begin{propos}[\protect{\cite[Lemma~2.1]{BBM10}}]\label{propos_dim_PM}
We have,
 \begin{equation*}
 \dim (P_M)=|\pi_0(S\setminus M)|-1,
 \end{equation*}
 where $|\pi_0(S\setminus M)|$ denotes the number of the connected components of $S\setminus M$.
\end{propos}

In particular, $P_M$ is a vertex of~$\CB_x(S)$ if and only if $M$ does not separate~$S$. Equivalently, vertices of~$\CB_x(S)$ are precisely \textit{basic $1$-cycles} for~$x$, i.e., $1$-cycles $\bgamma=\sum_{i=1}^m \lambda_i\alpha_i$ such that the homology classes $[\alpha_1],\ldots,[\alpha_m]$ are linearly independent. Note that since $x$ is an integral homology class, the coefficients of every basic $1$-cycle for~$x$ are integers. We will need the following combinatorial characterization of the set~$\CM$, see~\cite[Section~2]{BBM10}.

\begin{propos}\label{propos_CM}
 A nonempty oriented multicurve~$M$ belongs to~$\CM$ if and only if it satisfies the following two
 conditions:
 \begin{enumerate}
  \item each component of~$M$ appears in the support of some basic $1$-cycle for~$x$ supported in~$M$,
  \item the homology classes of components of~$M$ satisfy no one-sided relations.
 \end{enumerate}
\end{propos}

\begin{remark}
 Condition~(2) was missed in this characterization in~\cite{BBM10}. The fact that it does not follow from condition~(1), and therefore must be included explicitly, was noticed by the author, see~\cite{Gai24}.
\end{remark}

The main result on the complex of minimizing cycles is the following theorem by Bestvina, Bux, and Margalit.

\begin{theorem}[\protect{\cite[Theorem~E]{BBM10}}]\label{thm_BBM}
 The complex $\CB_x(S)$ is contractible.
\end{theorem}

Since $\CM$ is isomorphic to the poset of cells of~$\CB_x(S)$, we obtain that the order complex~$\Delta(\CM)$ is isomorphic to the barycentric subdivision of the complex~$\CB_x(S)$, and thus is contractible.

\section{Complex of draining cycles and its relatives}\label{section_drain}

\subsection{Poset~$\CN(\Sigma)$ and complex~$\D(\Sigma)$}\label{subsection_N}
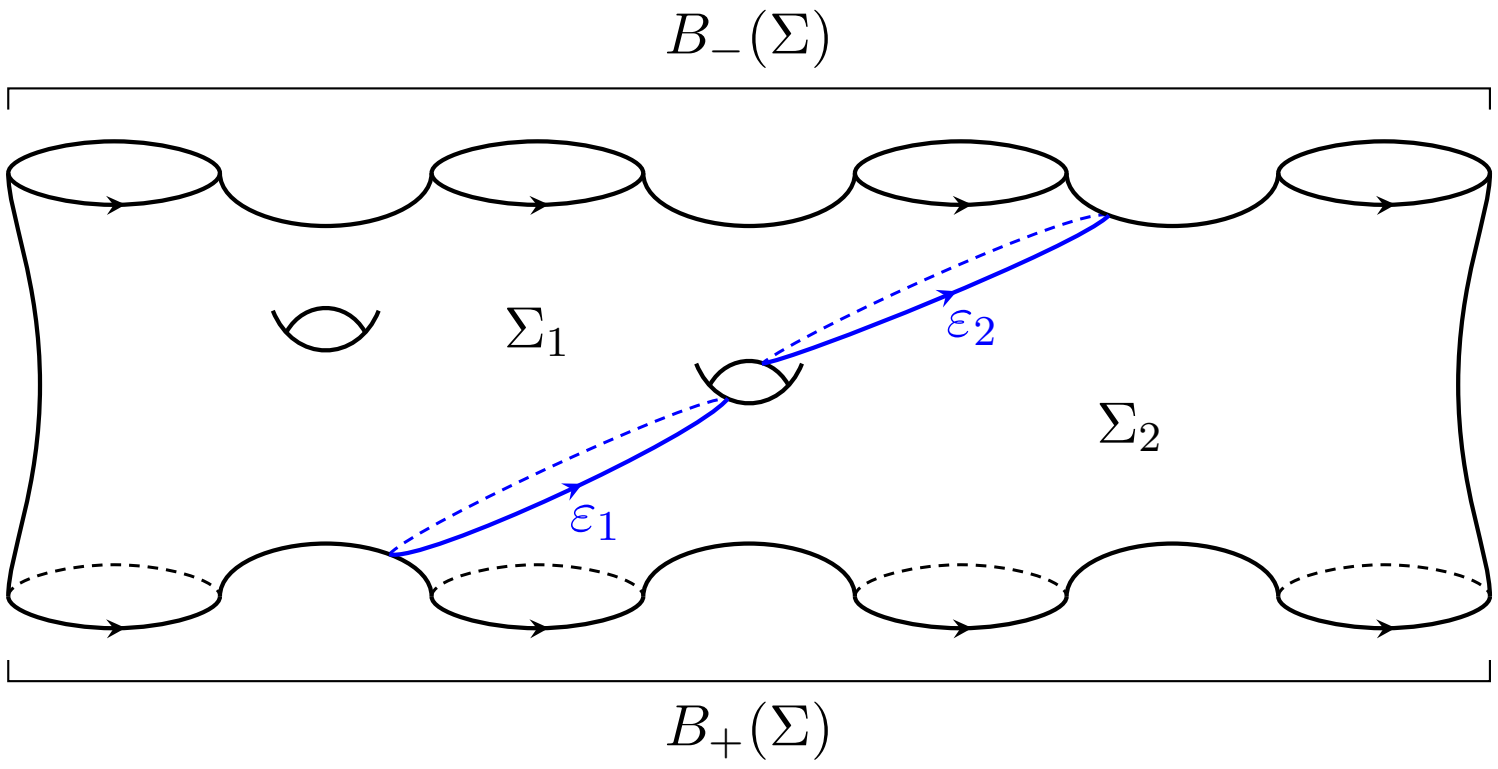
\begin{figure}[!ht]
 \input{fig_elem}
 \caption{Balanced cobordism~$\Sigma$ and an elementary multicurve~$E$}\label{fig_cobordism}
\end{figure}

Let $\Sigma$ be a cobordism. Recall that boundary components in~$B_+(\Sigma)$ are always oriented so that $\Sigma$ lies to their left, and all boundary components in~$B_-(\Sigma)$ are oriented so that $\Sigma$ lies to their right. A cobordism~$\Sigma$ is called \textit{balanced} if $|B_+(\Sigma)|=|B_-(\Sigma)|$, see Fig.~\ref{fig_cobordism}.

\begin{defin}\label{defin_elem}
 Let $\Sigma$ be a cobordism. An oriented multicurve $E$ on~$\Sigma$ is called \textit{elementary} if
 \begin{itemize}
  \item no component of~$E$ is isotopic to a boundary component of~$\Sigma$,
  \item $E$ separates~$\Sigma$ into exactly two connected components~$\Sigma_1$ and~$\Sigma_2$ such that $\Sigma_1$ is adjacent to each component of~$E$ on the left, while $\Sigma_2$ is adjacent to each on the right.
 \end{itemize}
 Now assume that $\Sigma$ is balanced, with $B_+=\{\gamma_1^+,\ldots,\gamma_r^+\}$ and $B_-=\{\gamma_1^-,\ldots,\gamma_r^-\}$. Let $k$ be the number of the components of~$E$, and
  let $l_+$ (respectively,~$l_-$) be the number of the curves~$\gamma_i^+$ (respectively,~$\gamma_i^-$) lying in~$\Sigma_1$. We say that $E$ is \textit{draining}  if  $k+l_+<l_-$ and \textit{balanced} if $k+l_+=l_-$.
\end{defin}

Note that the properties of being draining or balanced are preserved if we swap~$B_+$ and~$B_-$ and simultaneously reverse the orientation of~$\Sigma$. An example of an elementary oriented multicurve~$E=\varepsilon_1\cup\varepsilon_2$ is depicted in Fig.~\ref{fig_cobordism}. For this multicurve, $k=2$, $l_+=1$, and~$l_-=3$; therefore, it is balanced.

\begin{defin}\label{defin_drain}
Let $\Sigma$ be a balanced cobordism. A non-empty oriented multicurve $N$ on~$\Sigma$ is called \textit{draining} (respectively, \textit{balanced}) if
\begin{enumerate}
 \item every elementary oriented submulticurve $E\subseteq N$ is draining (respectively, balanced);
 \item every component of~$N$ is contained in some elementary submulticurve of~$N$.
\end{enumerate}
We denote by $\CN(\Sigma)$ the poset of draining oriented multicurves on~$\Sigma$, ordered by inclusion. The order complex~$\D(\Sigma)=\Delta(\CN(\Sigma))$ is called the \textit{complex of draining cycles} for~$\Sigma$.
\end{defin}

The main property of the complex of draining cycles, which we are going to establish, is as follows.

\begin{propos}\label{propos_D_conn}
 Let $\Sigma$ be a balanced cobordism with $|B_+|=|B_-|\ge 2$. Then $\D(\Sigma)$ is $(e(\Sigma)/2-2)$-connected.
\end{propos}

In the next subsections, we define several relatives of the poset~$\CN(\Sigma)$, which will then be used in the inductive proof of Proposition~\ref{propos_D_conn}. The proof of Proposition~\ref{propos_D_conn} will occupy almost the entire remaining part of this paper; it will be completed in Section~\ref{section_proof_main_prop}.

\subsection{Posets~$\CN(\Sigma,\beta)$ and~$\tCN(\Sigma,\beta)$}\label{subsection_Nb} Consider a cobordism~$\Sigma$ with $|B_+|=r$ and $|B_-|=r+1$, where $r\ge 2$. We distinguish one component~$\beta$ in~$B_-$, and set
$$
B_+=\left\{\gamma_1^+,\ldots,\gamma_r^+\right\},\qquad
B_-=\left\{\beta,\gamma_1^-,\ldots,\gamma_r^-\right\}.
$$
Let $\Sigma_{\beta}$ be the balanced cobordism obtained from~$\Sigma$ by filling in the boundary component~$\beta$ with disc, and let $\iota\colon \Sigma\hookrightarrow\Sigma_{\beta}$ be the inclusion. We define $\CN(\Sigma,\beta)$ to be the poset of all oriented multicurves $N$ on~$\Sigma$ such that
\begin{itemize}
\item for each component $\gamma$ of~$N$, the curve~$\iota(\gamma)$ is homotopically nontrivial and not isotopic to a boundary component of~$\Sigma_{\beta}$, and
\item $\iota(N)\in\CN(\Sigma_{\beta})$.
\end{itemize}

\begin{remark}
The oriented multicurve~$N$ may contain a pair of components~$\gamma_1$ and~$\gamma_2$ that are not isotopic on~$\Sigma$, but become isotopic on~$\Sigma_{\beta}$, with matching orientations. In this case, we adopt the convention that~$\iota(N)$ contains only one of the two isotopic oriented curves~$\iota(\gamma_1)$ and~$\iota(\gamma_2)$. Thus $|\iota(N)|$ always equals either $|N|$ or~$|N|-1$.
\end{remark}

It is convenient to say that an elementary oriented multicurve $E$ on~$\Sigma$ is \textit{relatively draining} if
\begin{itemize}
\item for each component $\varepsilon$ of~$E$, the curve~$\iota(\varepsilon)$ is homotopically nontrivial and not isotopic to a boundary component of~$\Sigma_{\beta}$, and
\item $\iota(E)$ is a draining elementary multicurve on~$\Sigma_{\beta}$.
\end{itemize}
 Then $\CN(\Sigma,\beta)$ is exactly the poset of all oriented multicurves $N$ on~$\Sigma$ such that every component of~$N$ is contained in an elementary submulticurve of~$N$, and every elementary submulticurve of~$N$ is relatively draining.

\begin{propos}\label{propos_he}
 The inclusion~$\iota$ induces a homotopy equivalence $$\Delta(\CN(\Sigma,\beta))\simeq \Delta(\CN(\Sigma_{\beta})).$$
\end{propos}

\begin{proof}
 For a compact surface~$\Xi$ with boundary, the \textit{complex of curves}~$\CC(\Xi)$ is the simplicial complex whose vertices are the isotopy classes of simple closed curves that are homotopically nontrivial and not isotopic to the boundary components of~$\Xi$. As in the closed case, the simplices of~$\CC(\Xi)$ are spanned by finite sets of vertices such that the corresponding isotopy classes admit pairwise disjoint representatives.

 Let $\CC'(\Sigma)\subseteq\CC(\Sigma)$ be the full subcomplex spanned by all vertices corresponding to simple closed curves $\gamma$ such that $\iota(\gamma)$ is not isotopic to a boundary component of~$\Sigma_{\beta}$. Then we have a pullback diagram of simplicial complexes and simplicial maps:
 \begin{equation}\label{eq_cd_iota}
 \begin{tikzcd}
  \Delta(\CN(\Sigma,\beta)) \ar[r] \ar[d,"{\iota_*}"] & \mathrm{bd}(\CC'(\Sigma)) \ar[d,"{\iota_*}"]\\
  \Delta(\CN(\Sigma_{\beta})) \ar[r] & \mathrm{bd}(\CC(\Sigma_{\beta}))
 \end{tikzcd}
 \end{equation}
Here $\mathrm{bd}(-)$ denotes the barycentric subdivision, horizontal arrows are induced  by forgetting the orientations of the curves, and vertical arrows are induced by~$\iota$. Harer~\cite[Lemma~3.6]{Har86} constructed a section~$s$ of the map $\iota_*\colon\CC'(\Sigma)\to \CC(\Sigma_{\beta})$, and proved that $\iota_*$ and~$s$ are homotopically inverse homotopy equivalences. Kent, Leininger, and Schleimer~\cite{KLS09} obtained a more direct proof of this result by showing that the fibres of the map $\iota_*\colon\CC'(\Sigma)\to \CC(\Sigma_{\beta})$ are trees, and therefore $s(\CC(\Sigma_{\beta}))$ is a fibrewise strong deformation retract of~$\CC'(\Sigma)$. The restrictions of the horizontal maps in~\eqref{eq_cd_iota} to every simplex are embeddings. It follows that the pullbacks of~$\iota_*$ and~$s$ provide the required homotopy equivalence $\Delta(\CN(\Sigma,\beta))\simeq \Delta(\CN(\Sigma_{\beta}))$.
\end{proof}

Let now $\fA$ be the set of all simple closed curves~$\alpha$ on~$\Sigma$ for which there is an~$i$ such that $\alpha$, $\beta$,  and~$\gamma_i^-$ bound a pair of pants; we always orient such a curve~$\alpha$ so that $[\alpha]=[\beta]+[\gamma_i^-]$. Note that, for each such curve $\alpha$, the curve $\iota(\alpha)$ is isotopic to a boundary component of~$\Sigma_{\beta}$. We denote by $\tCN(\Sigma,\beta)$ the poset consisting of the following oriented multicurves on~$\Sigma$:
\begin{itemize}
 \item all oriented multicurves $N\in\CN(\Sigma,\beta)$;
 \item all oriented multicurves $\alpha\cup N$, where $\alpha\in\fA$, $N$ is either empty or belongs to~$\CN(\Sigma,\beta)$, and $\alpha$ and~$N$ are disjoint.
\end{itemize}

\begin{propos}\label{propos_tN_he1}
 We have a homotopy equivalence
 $$
 \Delta\left(\tCN(\Sigma,\beta)\right)\simeq
 \fA * \Delta\bigl(\CN(\Sigma,\beta)\bigr),
 $$
 where $\fA$ is endowed with the discrete topology.
\end{propos}

To prove this proposition, we need the following lemma due to Brendle, Broaddus, and Putman.

\begin{lem}[\protect{\cite[Lemma~4.1]{BBP24}}]\label{lem_BBP}
 Let $X$ be a simplicial complex, $\fI$ a discrete set, and $Y$ a subcomplex of the join~$\fI *X$ such that $\fI,X\subseteq Y$. Assume that, for each vertex~$a\in\fI$, the inclusion $\Lk(a,Y)\hookrightarrow X$ is a homotopy equivalence. Then the inclusion $Y\hookrightarrow \fI *X$ is a homotopy equivalence.
\end{lem}

\begin{proof}[Proof of Proposition~\ref{propos_tN_he1}]
The simplices of~$\Delta\bigl(\CN(\Sigma,\beta)\bigr)$ are in one-to-one correspondence with chains $N_0\subsetneq\cdots \subsetneq N_k$ where $N_i\in\CN(\Sigma,\beta)$; we denote the simplex corresponding to such a chain by~$\sigma_{N_0,\ldots, N_k}$. We consider the subcomplex $Y\subseteq \fA *\Delta\bigl(\CN(\Sigma,\beta)\bigr)$ obtained as the disjoint union $\fA\sqcup\Delta\bigl(\CN(\Sigma,\beta)\bigr)$ together with all simplices of the form $\alpha * \sigma_{N_0,\ldots, N_k}$ such that $\alpha\cap N_k=\varnothing$. The simplicial complex~$ \Delta\bigl(\tCN(\Sigma,\beta)\bigr)$ is isomorphic to a subdivision of~$Y$. Indeed,
there are three types of vertices of~$ \Delta\bigl(\tCN(\Sigma,\beta)\bigr)$: the vertices $N\in\CN(\Sigma,\beta)$, the vertices $\alpha\in\fA$, and the vertices $\alpha\cup N$, where $\alpha\in\fA$, $N\in\CN(\Sigma,\beta)$, and $\alpha\cap N=\varnothing$. Sending
\begin{itemize}
 \item every vertex~$N$ to~$N$,
 \item every vertex~$\alpha$ to~$\alpha$,
 \item every vertex~$\alpha\cup N$ to the barycentre of the edge with endpoints~$\alpha$ and~$N$,
\end{itemize}
and then extending this map by linearity, yields a PL homeomorphism $ \Delta\bigl(\tCN(\Sigma,\beta)\bigr)\to Y$. Thus it suffices to prove that $Y\simeq
 \fA * \Delta\bigl(\CN(\Sigma,\beta)\bigr)$.

For each $\alpha\in\fA$, let $\Sigma(\alpha)$ be the complement of the pair of pants~$\Pi(\alpha)$ in~$\Sigma$, where $\Pi(\alpha)$ is bounded by~$\alpha$, $\beta$, and one of the curves~$\gamma_i^-$, and let $\kappa_{\alpha}\colon\Sigma(\alpha)\hookrightarrow \Sigma$ be the inclusion. We have a commutative diagram of simplicial maps:
$$
\begin{tikzcd}
\Lk(\alpha,Y) \arrow[r,hook,"{\kappa_{\alpha *}}"]&
\Delta(\CN(\Sigma,\beta)) \arrow [d,twoheadrightarrow,"{\iota_*}"] \\
\Delta(\CN(\Sigma(\alpha))) \arrow [u,equal] \arrow [r,"\cong"]&
\Delta(\CN(\Sigma_{\beta}))
\end{tikzcd}
$$
The lower horizontal arrow is an isomorphism, since it is induced by the composition of inclusions
$$
\begin{tikzcd}
 \Sigma(\alpha) \arrow[r,hook,"{\kappa_{\alpha}}"] &
 \Sigma \arrow[r,hook,"{\iota}"] &
 \Sigma_{\beta},
\end{tikzcd}
$$
which is isotopic to a homeomorphism.
By Proposition~\ref{propos_he}, the map~$\iota_*$ is a homotopy equivalence. Hence $\kappa_{\alpha *}$ is a homotopy equivalence as well. Lemma~\ref{lem_BBP} now implies that the inclusion $Y\hookrightarrow \fA *\Delta\bigl(\CN(\Sigma,\beta)\bigr)$ is a homotopy equivalence.
\end{proof}

Certainly, we could change the roles of~$B_+$ and~$B_-$, and similarly define the poset~$\CN(\Sigma,\beta)$ for a cobordism~$\Sigma$ with $|B_+|=|B_-|+1$ and a distinguished component~$\beta$ in~$B_+$; Propositions~\ref{propos_he} and~\ref{propos_tN_he1} remain true in this situation.

\subsection{Posets~$\CN(\Sigma,\beta^+,\beta^-)$, $\tCN(\Sigma,\beta^+,\beta^-)$, and~$\hCN(\Sigma,\beta^+,\beta^-)$}\label{subsection_Nbb}
We now suppose that $\Sigma$ is a balanced connected cobordism with $|B_+|=|B_-|=r+1$, where $r\ge 2$. We distinguish one component~$\beta^+$ in~$B_+$ and one component~$\beta^-$ in~$B_-$, and set
$$
B_+=\left\{\beta^+,\gamma_1^+,\ldots,\gamma_r^+\right\},\qquad
B_-=\left\{\beta^-,\gamma_1^-,\ldots,\gamma_r^-\right\}.
$$
Let $\Sigma_{\beta^+,\beta^-}$ be the cobordism obtained from~$\Sigma$ by filling in the boundary components~$\beta^+$ and~$\beta^-$ with discs, and let $\iota\colon \Sigma\hookrightarrow\Sigma_{\beta^+,\beta^-}$ be the inclusion. We denote by~$\CN(\Sigma,\beta^+,\beta^-)$ the poset of all oriented multicurves $N$ on~$\Sigma$ such that
\begin{itemize}
\item for each component $\gamma$ of~$N$, the curve~$\iota(\gamma)$ is homotopically nontrivial and not isotopic to a boundary component of~$\Sigma_{\beta^+,\beta^-}$, and
\item $\iota(N)\in\CN(\Sigma_{\beta^+,\beta^-})$.
\end{itemize}

Likewise the previous subsection, we say that an elementary oriented multicurve $E$ on~$\Sigma$ is \textit{relatively draining} if
\begin{itemize}
\item for each component $\varepsilon$ of~$E$, the curve~$\iota(\varepsilon)$ is homotopically nontrivial and not isotopic to a boundary component of~$\Sigma_{\beta^+,\beta^-}$, and
\item $\iota(E)$ is a draining elementary multicurve on~$\Sigma_{\beta^+,\beta^-}$.
\end{itemize}
Then $\CN(\Sigma,\beta^+,\beta^-)$ is exactly the poset of all oriented multicurves $N$ on~$\Sigma$ such that every component of~$N$ is contained in an elementary submulticurve of~$N$, and every elementary submulticurve of~$N$ is relatively draining.

Let now $\fA_+$ be the set of all simple closed curves~$\alpha$ on~$\Sigma$ for which there is an~$i$ such that $\alpha$, $\beta^+$,  and~$\gamma_i^+$ bound a pair of pants; we always orient such a curve~$\alpha$ so that $[\alpha]=[\beta^+]+[\gamma_i^+]$. Similarly, let $\fA_-$ be the set of all simple closed curves~$\alpha$ on~$\Sigma$ for which there is an~$i$ such that $\alpha$, $\beta^-$,  and~$\gamma_i^-$ bound a pair of pants; we orient~$\alpha$ so that $[\alpha]=[\beta^-]+[\gamma_i^-]$. Note that, for each curve $\alpha\in\fA_+\cup\fA_-$, the curve $\iota(\alpha)$ is isotopic to a boundary component of~$\Sigma_{\beta^+,\beta^-}$. We denote by $\tCN(\Sigma,\beta^+,\beta^-)$ the poset consisting of the following oriented multicurves on~$\Sigma$:
\begin{itemize}
 \item all oriented multicurves $N\in\CN(\Sigma,\beta^+,\beta^-)$;
 \item all oriented multicurves $\alpha^+\cup N$, where $\alpha^+\in\fA_+$, $N$ is either empty or belongs to~$\CN(\Sigma,\beta^+,\beta^-)$, and $\alpha^+$ and~$N$ are disjoint;
 \item all oriented multicurves $\alpha^-\cup N$, where $\alpha^-\in\fA_-$, $N$ is either empty or belongs to~$\CN(\Sigma,\beta^+,\beta^-)$, and $\alpha^-$ and~$N$ are disjoint;
 \item all oriented multicurves $\alpha^+\cup\alpha^-\cup N$, where $\alpha^+\in\fA_+$, $\alpha^-\in\fA_-$, $N$ is either empty or belongs to~$\CN(\Sigma,\beta^+,\beta^-)$, and $\alpha^+$, $\alpha^-$, and~$N$ are mutually disjoint.
\end{itemize}

Repeating twice the arguments in the proof of Proposition~\ref{propos_he}, we obtain the following proposition.

\begin{propos}\label{propos_he2}
 The inclusion $\iota$ induces a homotopy equivalence
 \begin{equation*}
 \Delta\bigl(\CN(\Sigma,\beta^+,\beta^-)\bigr)\simeq \Delta\bigl(\CN(\Sigma_{\beta^+,\beta^-})\bigr).
 \end{equation*}
\end{propos}

\begin{propos}\label{propos_tN_he2}
 If the complex $\Delta\bigl(\CN(\Sigma_{\beta^+,\beta^-})\bigr)$ is $k$-connected, then the complex $\Delta\bigl(\tCN(\Sigma,\beta^+,\beta^-)\bigr)$ is $(k+1)$-connected.
\end{propos}

\begin{proof}
 As in the proof of Proposition~\ref{propos_tN_he1}, the complex $\Delta\bigl(\tCN(\Sigma,\beta^+,\beta^-)\bigr)$ is PL homeomorphic to the subcomplex
 $$
 Y\subseteq\fA_+*\fA_-*\Delta\bigl(\CN(\Sigma,\beta^+,\beta^-)\bigr)
 $$
 obtained as the disjoint union $\fA_+\sqcup\fA_-\sqcup \Delta\bigl(\CN(\Sigma,\beta^+,\beta^-)\bigr)$ together with all simplices of the forms $\alpha^+ * \sigma_{N_0,\ldots, N_k}$, $\alpha^- * \sigma_{N_0,\ldots, N_k}$, $\alpha^+*\alpha^-$, $\alpha^+ *\alpha^-* \sigma_{N_0,\ldots, N_k}$ such that all curves and muticurves are pairwise disjoint. Hence it suffices to prove that $Y$ is $(k+1)$-connected.

Let $Y_-$ be the full subcomplex of~$Y$ on the vertex set~$\fA_-\cup\CN(\Sigma,\beta^+,\beta^-)$. Repeating the argument in the proof of Proposition~\ref{propos_tN_he1}, we obtain that
$$
Y_-\simeq \fA_-*\Delta\bigl(\CN(\Sigma,\beta^+,\beta^-)\bigr)\simeq \fA_-*\Delta\bigl(\CN(\Sigma_{\beta^+,\beta^-})\bigr),
$$
and therefore $Y_-$ is $(k+1)$-connected.
The simplicial complex~$Y$ is obtained from~$Y_-$ by attaching a cone over each copy of~$\Lk(\alpha^+,Y)$, where $\alpha^+$ ranges over~$\fA_+$. Thus to prove that $Y$ is $(k+1)$-connected it suffices to show that $\Lk(\alpha^+,Y)$ is $k$-connected for every~$\alpha^+$; let us prove that it is even $(k+1)$-connected.

Let $\Pi(\alpha^+)$ be the connected component of~$\Sigma\setminusarrow\alpha^+$ homeomorphic to a pair of pants, and let $\Sigma(\alpha^+)$ be the other connected component of~$\Sigma\setminusarrow\alpha^+$. Then the simplicial complex~$\Lk(\alpha^+,Y)$ is PL homeomorphic to the simplicial complex $\Delta\bigl(\tCN(\Sigma(\alpha^+),\beta^-)\bigr)$. (More precisely, $\Lk(\alpha^+,Y)$ is exactly those complex corresponding to the pair~$(\Sigma(\alpha^+),\beta^-)$ which was denoted by~$Y$ in the proof of Proposition~\ref{propos_tN_he1}.) Since $\Sigma(\alpha^+)\approx\Sigma_{\beta^+}$, we obtain that
$$
\Lk(\alpha^+,Y)\approx \Delta\bigl(\tCN(\Sigma_{\beta^+},\beta^-)\bigr).
$$
Since $(\Sigma_{\beta^+})_{\beta^-}=\Sigma_{\beta^+,\beta^-}$ and the complex $\Delta\bigl(\CN(\Sigma_{\beta^+,\beta^-})\bigr)$ is $k$-connected, Propositions~\ref{propos_he} and~\ref{propos_tN_he1} imply that $\Lk(\alpha^+,Y)$ is $(k+1)$-connected, as required.
\end{proof}

\begin{figure}[!ht]
 \input{fig_N_mult}
 \caption{One-component multicurves: (a) lying in $\CN(\Sigma)$ but not in~$\tCN(\Sigma,\beta^+,\beta^-)$; (b) lying in $\tCN(\Sigma,\beta^+,\beta^-)$ but not in~$\CN(\Sigma)$}\label{fig_example_N_not_belong}
\end{figure}
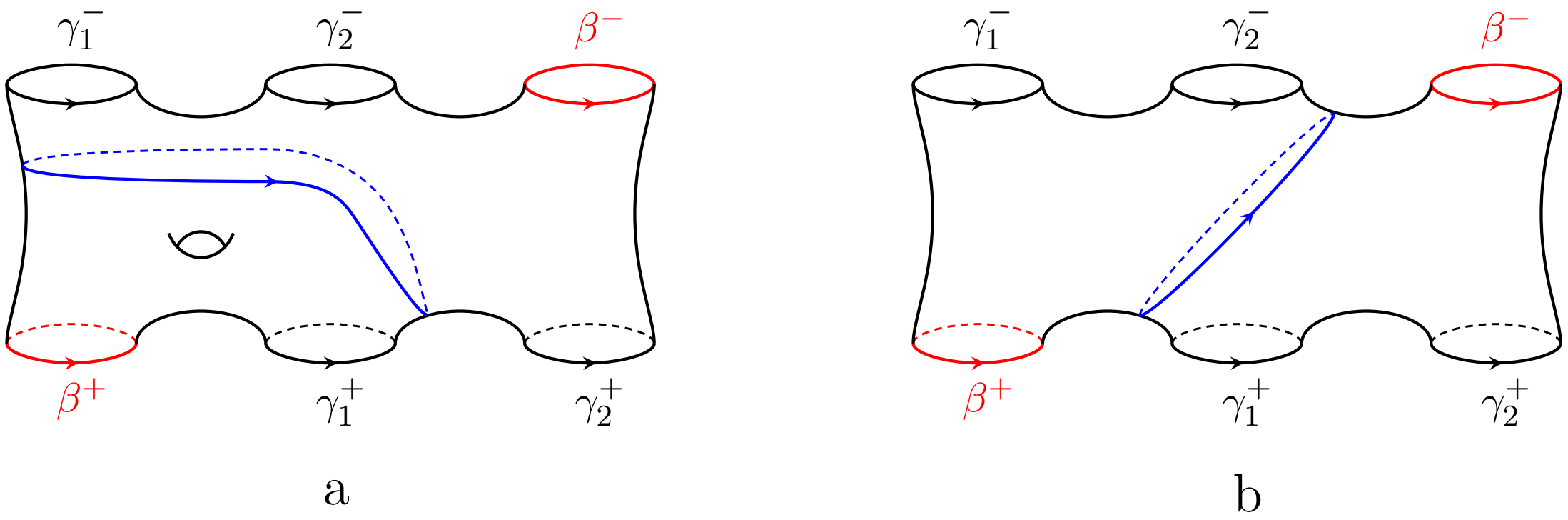

Proposition~\ref{propos_tN_he2} allows us to derive connectivity properties of~$\Delta\bigl(\tCN(\Sigma,\beta^+,\beta^-)\bigr)$ from connectivity properties of~$\Delta\bigl(\CN(\Sigma_{\beta^+,\beta^-})\bigr)$. To perform the induction step in the proof of Proposition~\ref{propos_D_conn}, we will further need to derive connectivity properties of~$\Delta\bigl(\CN(\Sigma)\bigr)$ from that of~$\Delta\bigl(\tCN(\Sigma,\beta^+,\beta^-)\bigr)$. In general, neither of the posets~$\CN(\Sigma)$ and~$\tCN(\Sigma,\beta^+,\beta^-)$ is contained in the other. Examples of one-component oriented multicurves that belong to one of these posets and do not belong to the other are given in Fig.~\ref{fig_example_N_not_belong}; there are similar examples of multicurves with greater numbers of components. Let us construct a poset $\hCN(\Sigma,\beta^+,\beta^-)$ that contains both~$\CN(\Sigma)$ and~$\tCN(\Sigma,\beta^+,\beta^-)$.

We define $\hCN(\Sigma,\beta^+,\beta^-)$ to be the poset consisting of all non-empty oriented multicurves~$N$ on~$\Sigma$ such that
\begin{itemize}
 \item every elementary submulticurve $E\subseteq N$ is either draining or relatively draining;
 \item every component of~$N$ is contained in an elementary submulticurve of~$N$.
\end{itemize}

It follows immediately from the definition that the poset $\hCN(\Sigma,\beta^+,\beta^-)$ contains both posets~$\CN(\Sigma)$ and~$\CN(\Sigma,\beta^+,\beta^-)$. Moreover, the poset~$\tCN(\Sigma,\beta^+,\beta^-)$ is also contained in $\hCN(\Sigma,\beta^+,\beta^-)$, since every curve $\alpha\in\fA_+\cup\fA_-$ is itself a one-component draining elementary multicurve on~$\Sigma$. Thus we have a diagram of inclusions.

  \begin{equation*}
  \begin{tikzcd}[row sep=tiny]
   & \CN(\Sigma) \arrow[rd,phantom,sloped,"\subseteq"] &\\
   & & \hCN(\Sigma,\beta^+,\beta^-)  \\
   \CN(\Sigma,\beta^+,\beta^-) \arrow[r,phantom,"\subseteq"]& \tCN(\Sigma,\beta^+,\beta^-) \arrow[ru,phantom,sloped,"\subseteq"] &
  \end{tikzcd}
 \end{equation*}

 \subsection{Balanced and relatively balanced submulticurves}
Similarly to relatively draining elementary multicurves, one can define relatively balanced elementary multicurves in an analogous way. However, a subtlety arises here: an elementary multicurve on~$\Sigma$ may cease to be elementary on $\Sigma_{\beta^+,\beta^-}$. The reason is that in the definition of an elementary multicurve we required that its components not be isotopic to the boundary components of~$\Sigma$. In particular, the one-component multicurves $\alpha\in\fA_+\cup\fA_-$ are elementary multicurves on~$\Sigma$ that are no longer elementary on~$\Sigma_{\beta^+,\beta^-}$. These should also be regarded as relatively balanced. Hence, the precise definition of a relatively balanced elementary multicurve is as follows. An elementary multicurve~$E$ on~$\Sigma$ is called \textit{relatively balanced} if either~$\iota(E)$ is a balanced elementary multicurve on~$\Sigma_{\beta^+,\beta^-}$, or~$E$ is an oriented multicurve consisting of a single component $\alpha\in\fA_+\cup\fA_-$.

Let $E$ be an elementary oriented multicurve on~$\Sigma$. Then the difference  $k+l_+-l_-$ from Definition~\ref{defin_elem} changes by at most~$1$ after filling the boundary components~$\beta^{\pm}$ with discs. Hence we obtain the following proposition.

\begin{propos}\label{propos_dr_nfl}
 A relatively draining elementary multicurve is either draining or balanced; conversely, a draining elementary multicurve is either relatively draining or relatively balanced.
\end{propos}

\begin{cor}
 If $N\in\hCN(\Sigma,\beta^+,\beta^-)$, then every elementary submulticurve of~$N$ is either draining or balanced, and also either relatively draining or relatively balanced.
\end{cor}

\begin{defin}\label{defin_bal_rbal}
 Suppose that $N\in\hCN(\Sigma,\beta^+,\beta^-)$. The \textit{balanced submulticurve} $N^{\bal}\subseteq N$ is the union of all balanced elementary submulticurves of~$N$. Similarly, the \textit{relatively balanced submulticurve} $N^{\rbal}\subseteq N$ is the union of all relatively balanced elementary submulticurves of~$N$.
\end{defin}

The following proposition is an immediate consequence of the definitions.

\begin{propos}\label{propos_bal_rbal}
 If $N\in\hCN(\Sigma,\beta^+,\beta^-)\setminus\CN(\Sigma)$, then $N^{\bal}$ is non-empty and also belongs to $\hCN(\Sigma,\beta^+,\beta^-)\setminus\CN(\Sigma)$.  Similarly, if $N\in\hCN(\Sigma,\beta^+,\beta^-)\setminus\CN(\Sigma,\beta^+,\beta^-)$, then $N^{\rbal}$ is non-empty and also belongs to $\hCN(\Sigma,\beta^+,\beta^-)\setminus\CN(\Sigma,\beta^+,\beta^-)$.  If moreover,  $N\notin\tCN(\Sigma,\beta^+,\beta^-)$, then $N^{\rbal}\notin\tCN(\Sigma,\beta^+,\beta^-)$.
\end{propos}

\section{Cone of non-negative linear relations}\label{section_cone}

The definitions of the posets~$\CN(\Sigma)$, $\CN(\Sigma,\beta)$, $\CN(\Sigma,\beta^+,\beta^-)$, and~$\hCN(\Sigma,\beta^+,\beta^-)$ given in the previous section are not always convenient. In this section, we characterize these posets in terms of linear relations among the homology classes of the components of oriented multicurves.

First, as in Subsection~\ref{subsection_N}, let $\Sigma$ be a balanced cobordism with
$$
B_+=\left\{\gamma_1^+,\ldots,\gamma_r^+\right\},\qquad
B_-=\left\{\gamma_1^-,\ldots,\gamma_r^-\right\}.
$$
Let $N=\delta_1\cup\cdots\cup\delta_n$ be a nonempty oriented multicurve on~$\Sigma$ without components isotopic to the boundary components of~$\Sigma$.

Consider the $\R$-vector space~$V_{\Sigma,N}\cong \R^{n+2r-1}$ generated by the elements
$$
 \delta_1,\ldots,\delta_n,\gamma_1^+,\ldots,\gamma_r^+,\gamma_1^-,\ldots,\gamma_r^-
$$
subject to the single relation
\begin{equation}\label{eq_rel_gpm}
\sum_{i=1}^r\gamma_i^+=\sum_{i=1}^r\gamma_i^-.
\end{equation}
Let $w$ be the linear function on~$V_{\Sigma,N}$ such that $w(\delta_i)=1$ for $i=1,\ldots,n$, and $w(\gamma_i^{\pm})=1$ for $i=1,\ldots,r$. This function is well defined, since the cobordism~$\Sigma$ is balanced.

Let $C_{\Sigma,N}\subseteq V_{\Sigma,N}$ be the closed cone consisting of all vectors
$$
 \sum_{i=1}^n \lambda_i\delta_i+\sum_{i=1}^r \mu_i^+\gamma_i^++\sum_{i=1}^r \mu_i^-\gamma_i^-
$$
such that
\begin{equation}\label{eq_ld_Sigma}
    \sum_{i=1}^n \lambda_i[\delta_i]+\sum_{i=1}^r \mu_i^+[\gamma_i^+]+\sum_{i=1}^r \mu_i^-[\gamma_i^-]=0
\end{equation}
   in $H_1(\Sigma;\R)$, and $\lambda_i\ge 0$ for all~$i$. (Note that we do not require that $\mu^{\pm}_i$ are non-negative.) The cone $C_{\Sigma,N}$ will be called the \textit{cone of non-negative linear relations} for~$N$.

Since
$$
\sum_{i=1}^r\bigl[\gamma_i^+\bigr]=\sum_{i=1}^r\bigl[\gamma_i^-\bigr]
$$
is the only linear relation among the homology classes~$\bigl[\gamma_i^{\pm}\bigr]$, it follows that the cone~$C_{\Sigma,N}$ is strictly convex, i.e., it contains no lines through the origin.

For each elementary submulticurve $E\subseteq N$, the boundary of the corresponding component~$\Sigma_1$ of~$\Sigma\setminus E$ yields a vector $v_E\in C_{\Sigma,N}$. (Note that, by relation~\eqref{eq_rel_gpm}, the boundary of~$\Sigma_2$ with the opposite orientation gives the same vector~$v_E$.) It follows immediately from Definition~\ref{defin_elem} that $E$ is draining if and only if $w(v_E)<0$ and $E$ is balanced if and only if $w(v_E)=0$.

The proof of the following proposition is straightforward.

\begin{propos}\label{propos_cone_dim}
 Assume that there exists a dependence~\eqref{eq_ld_Sigma} with all $\lambda_i>0$. Then the following assertions hold.
 \begin{enumerate}
  \item $\dim(C_{\Sigma,N})=|\pi_0(\Sigma\setminus N)|-1$.
  \item Each vector~$v_E$ generates an extremal ray of the cone~$C_{\Sigma,N}$; conversely, each extremal ray of~$C_{\Sigma,N}$ is generated by some vector~$v_E$, where $E$ is an elementary submulticurve of~$N$.
 \end{enumerate}
\end{propos}

We are now ready to characterize the poset~$\CN(\Sigma)$.

\begin{propos}\label{propos_drain}
 Let $\Sigma$ be a balanced cobordism with $$B_+=\{\gamma_1^+,\ldots,\gamma_r^+\},\qquad B_-=\{\gamma_1^-,\ldots,\gamma_r^-\},$$ and let $N=\delta_1\cup\cdots\cup\delta_n$  be a non-empty oriented multicurve on~$\Sigma$ whose components are not isotopic to the boundary components of\/~$\Sigma$. Then $N\in\CN(\Sigma)$ if and only if  the following conditions hold:
  \begin{enumerate}
   \item For every linear relation of the form~\eqref{eq_ld_Sigma}
    with  $\lambda_i\ge0$ and at least one $\lambda_i>0$, the inequality
   \begin{equation}\label{eq_ineq_Sigma}
    \sum_{i=1}^n \lambda_i+\sum_{i=1}^r \mu_i^++\sum_{i=1}^r \mu_i^-<0
   \end{equation}
   holds.
   \item There exists a dependence of the form~\eqref{eq_ld_Sigma} with all $\lambda_i>0$.
  \end{enumerate}
\end{propos}

\begin{proof}
If $N\in\CN(\Sigma)$, then $N$ satisfies condition~(2). Indeed, for the required relation~\eqref{eq_ld_Sigma} with all $\lambda_i>0$ one can take the sum of the relations~\eqref{eq_ld_Sigma} corresponding to the elementary submulticurves of~$N$. Thus assertions~(1) and~(2) of Proposition~\ref{propos_cone_dim} hold true for all $N\in\CN(\Sigma)$. They also hold true for all oriented multicurves satisfying conditions~(1) and~(2).

Since $C_{\Sigma,N}$ is strictly convex, it is the convex hull of its extremal rays. It follows that conditions~(1) and~(2) of Definition~\ref{defin_drain} are equivalent to conditions~(1) and~(2) of Proposition~\ref{propos_drain}. Indeed, condition~(1) of Proposition~\ref{propos_drain} requires  inequality $w(v)<0$ to hold for all non-zero vectors $v\in C_{\Sigma,N}$. Since  the cone~$C_{\Sigma,N}$ is generated by its extremal rays, this is equivalent to checking the inequality for the generators~$v_E$, which is precisely condition~(1) of Definition~\ref{defin_drain}. Likewise, condition~(2) of Proposition~\ref{propos_drain} states that every component of~$N$ occurs with non-zero coefficient in some vector of~$C_{\Sigma,N}$, while condition~(2) of  Definition~\ref{defin_drain} states the same but with a vector~$v_E$. The proposition follows.
\end{proof}

Proposition~\ref{propos_drain} immediately gives similar characterizations for the posets~$\CN(\Sigma,\beta)$ and~$\CN(\Sigma,\beta^+,\beta^-)$ from Subsections~\ref{subsection_Nb} and~\ref{subsection_Nbb}, respectively.

\begin{propos}\label{propos_drain_b}
 Let $\Sigma$ be a cobordism with either $$B_+=\{\gamma_1^+,\ldots,\gamma_r^+\}, \qquad B_-=\{\beta,\gamma_1^-,\ldots,\gamma_r^-\}$$ or $$B_+=\{\beta,\gamma_1^+,\ldots,\gamma_r^+\},\qquad  B_-=\{\gamma_1^-,\ldots,\gamma_r^-\},$$ and let $N=\delta_1\cup\cdots\cup\delta_n$  be a non-empty oriented multicurve on~$\Sigma$ whose components are not isotopic to the boundary components of\/~$\Sigma$. Then $N\in\CN(\Sigma,\beta)$ if and only if  the following conditions hold:
  \begin{enumerate}
   \item For every linear relation of the form
    \begin{equation}\label{eq_ld_Sigma_b}
    \sum_{i=1}^n \lambda_i[\delta_i]+\sum_{i=1}^r \mu_i^+[\gamma_i^+]+\sum_{i=1}^r \mu_i^-[\gamma_i^-]+\nu[\beta]=0
   \end{equation}
    with  $\lambda_i\ge0$ and at least one $\lambda_i>0$, the inequality
   \begin{equation*}
    \sum_{i=1}^n \lambda_i+\sum_{i=1}^r \mu_i^++\sum_{i=1}^r \mu_i^-<0
   \end{equation*}
   holds.
   \item There exists a dependence of the form~\eqref{eq_ld_Sigma_b} with all $\lambda_i>0$.
  \end{enumerate}
\end{propos}

\begin{propos}\label{propos_drain_bb}
 Let $\Sigma$ be a balanced cobordism with $$B_+=\{\beta^+,\gamma_1^+,\ldots,\gamma_r^+\},\qquad B_-=\{\beta^-,\gamma_1^-,\ldots,\gamma_r^-\},$$ and let $N=\delta_1\cup\cdots\cup\delta_n$  be a non-empty oriented multicurve on~$\Sigma$ whose components are not isotopic to the boundary components of\/~$\Sigma$. Then $N\in\CN(\Sigma,\beta^+,\beta^-)$ if and only if  the following conditions hold:
  \begin{enumerate}
   \item For every linear relation of the form
   \begin{equation}\label{eq_ld_Sigma_bb}
    \sum_{i=1}^n \lambda_i[\delta_i]+\sum_{i=1}^r \mu_i^+[\gamma_i^+]+\sum_{i=1}^r \mu_i^-[\gamma_i^-]+\nu^+[\beta^+]+\nu^-[\beta^-]=0
   \end{equation}
    with  $\lambda_i\ge0$ and at least one $\lambda_i>0$, the inequality
   \begin{equation*}
    \sum_{i=1}^n \lambda_i+\sum_{i=1}^r \mu_i^++\sum_{i=1}^r \mu_i^-<0
   \end{equation*}
   holds.
   \item There exists a dependence of the form~\eqref{eq_ld_Sigma_bb} with all $\lambda_i>0$.
  \end{enumerate}
\end{propos}

\begin{remark}
 Note that condition~(1) from Proposition~\ref{propos_drain_bb} differs from condition~(1) in the characterization of~$\CN(\Sigma)$ given by Proposition~\ref{propos_drain}. Indeed, if $\Sigma$ is as in Proposition~\ref{propos_drain_bb}, then condition~(1) from Proposition~\ref{propos_drain} for~$\Sigma$ is the following: \textit{For every linear relation of the form~\eqref{eq_ld_Sigma_bb} with  $\lambda_i\ge0$ and at least one $\lambda_i>0$, the inequality
   \begin{equation*}
    \sum_{i=1}^n \lambda_i+\sum_{i=1}^r \mu_i^++\sum_{i=1}^r \mu_i^-+\nu^++\nu^-<0
   \end{equation*}
   holds.}
\end{remark}

Finally, we give the following characterization of the poset~$\hCN(\Sigma,\beta^+,\beta^-)$.

\begin{propos}\label{propos_drain_hN}
 Let $\Sigma$ and~$N$ be as in Proposition~\ref{propos_drain_bb}. Then $N\in\hCN(\Sigma,\beta^+,\beta^-)$ if and only if  the following conditions hold:
  \begin{enumerate}
   \item For every linear relation of the form~\eqref{eq_ld_Sigma_bb}
    with  $\lambda_i\ge0$ and at least one $\lambda_i>0$, the inequalities
   \begin{gather}\label{eq_ineq_Sigma_hN1}
    \sum_{i=1}^n \lambda_i+\sum_{i=1}^r \mu_i^++\sum_{i=1}^r \mu_i^-+\nu^++\nu^-\le0, \\
   \label{eq_ineq_Sigma_hN2}
    \sum_{i=1}^n \lambda_i+\sum_{i=1}^r \mu_i^++\sum_{i=1}^r \mu_i^-\le0
   \end{gather}
   hold, and at least one of them is strict.
   \item There exists a dependence of the form~\eqref{eq_ld_Sigma_bb} with all $\lambda_i>0$.
  \end{enumerate}
\end{propos}

\begin{proof}
 The proof is similar to the proof of Proposition~\ref{propos_drain}. Indeed, in our situation, $V_{\Sigma,N}\cong \R^{n+2r+1}$ is the space generated by the elements
$$
 \delta_1,\ldots,\delta_n,\beta^+,\gamma_1^+,\ldots,\gamma_r^+,\beta^-,\gamma_1^-,\ldots,\gamma_r^-
$$
subject to the single relation
\begin{equation*}
\beta^++\sum_{i=1}^r\gamma_i^+=\beta^-+\sum_{i=1}^r\gamma_i^-,
\end{equation*}
and
\begin{multline*}
w\left(\sum_{i=1}^n\lambda_i\delta_i+\sum_{i=1}^r\mu_i^+\gamma_i^++\sum_{i=1}^r\mu_i^-\gamma_i^- +\nu^+\beta^++\nu^-\beta^-\right)\\{}=\sum_{i=1}^n\lambda_i+\sum_{i=1}^r\mu_i^++\sum_{i=1}^r\mu_i^- +\nu^++\nu^-.
\end{multline*}
We also consider the relative analogue of~$w$:
$$
w_{\rel}\left(\sum_{i=1}^n\lambda_i\delta_i+\sum_{i=1}^r\mu_i^+\gamma_i^++\sum_{i=1}^r\mu_i^-\gamma_i^- +\nu^+\beta^++\nu^-\beta^-\right)=\sum_{i=1}^n\lambda_i+\sum_{i=1}^r\mu_i^++\sum_{i=1}^r\mu_i^-.
$$
From Proposition~\ref{propos_dr_nfl} it follows that an elementary submulticurve $E\subseteq N$ is draining if and only if $w(v_E)<0$ and $w_{\rel}(v_E)\le 0$, while it is relatively draining if and only if $w(v_E)\le0$ and $w_{\rel}(v_E)<0$. Thus $N\in\hCN(\Sigma,\beta^+,\beta^-)$ if and only if $N$ satisfies condition~(2), and for every elementary $E\subseteq N$, we have $w(v_E)\le 0$, $w_{\rel}(v_E)\le 0$, and $w(v_E)+w_{\rel}(v_E)<0$. The proposition then follows because the condition that $w(v)\le 0$, $w_{\rel}(v)\le 0$, and $w(v)+w_{\rel}(v)<0$  holds for all non-zero $v\in C_{\Sigma,N}$ is equivalent to its holding for the generators of the extremal rays of~$C_{\Sigma,N}$.
\end{proof}

Multicurves $N\in\hCN(\Sigma,\beta^+,\beta^-)$ with either $N^{\bal}=N$ or~$N^{\rbal}=N$ will be of a special interest for us.

\begin{propos}\label{propos_cut_cob_bal}
If $N\in\hCN(\Sigma,\beta^+,\beta^-)$ and $N^{\bal}=N$, then every connected component of~$\Sigma\setminusarrow N$ is a balanced cobordism. Similarly, if $N\in\hCN(\Sigma,\beta^+,\beta^-)$ and $N^{\rbal}=N$, then every connected component of~$\Sigma\setminusarrow N$ is a relatively balanced cobordism, that is, becomes a balanced cobordism after filling~$\beta^{\pm}$ with discs.
\end{propos}

\begin{proof}
We prove the first assertion; the proof of the second one is completely similar. Since $N^{\bal}=N$, we have $N=E_1\cup\cdots\cup E_k$, where $E_i$ are balanced elementary multicurves. Then the vector
 $$
 v=v_{E_1}+\cdots+v_{E_k}\in C_{\Sigma,N}
 $$ contains all components of~$N$ with strictly positive coefficients, and $w(v)=0$. Assume that $\Sigma\setminusarrow N$ has a non-balanced connected component~$\Theta$. Then the boundary of~$\Theta$ yields a vector~$u\in V_{\Sigma,N}$ with~$w(u)\ne 0$. But we have $v+\varepsilon u\in C_{\Sigma,N}$ for all sufficiently small~$\varepsilon$. Moreover, if the sign of~$\varepsilon$ coincides with the sign of~$w(u)$, then we obtain that $w(v+\varepsilon u)>0$, which contradicts Proposition~\ref{propos_drain_hN}. Thus all components of~$\Sigma\setminusarrow N$ are balanced.
\end{proof}

We can now make the statement of Proposition~\ref{propos_drain_hN} more precise.

\begin{cor}\label{cor_cut_cob_bal}
  Suppose that $N\in\hCN(\Sigma,\beta^+,\beta^-)$. Then inequality~\eqref{eq_ineq_Sigma_hN1} is strict if and only if $\lambda_i>0$ for some $\delta_i\notin N^{\bal}$, and similarly  inequality~\eqref{eq_ineq_Sigma_hN2} is strict if and only if $\lambda_i>0$ for some $\delta_i\notin N^{\rbal}$.
\end{cor}

\begin{proof}
Let us consider the case of inequality~\eqref{eq_ineq_Sigma_hN1}; the case of~\eqref{eq_ineq_Sigma_hN2} is completely similar.
Write the vector~$v$ corresponding to the linear dependence~\eqref{eq_ld_Sigma_bb} as a linear combination of the vectors~$v_E$ with non-negative coefficients. If $\lambda_i>0$ for some $\delta_i\notin N^{\bal}$, then some draining elementary multicurve~$E$ occurs in this linear combination with a positive coefficient, and therefore inequality~\eqref{eq_ineq_Sigma_hN1} is strict. Suppose now that $\lambda_i=0$ for all $\delta_i\notin N^{\bal}$. Then only the homology classes of the components of~$N^{\bal}$ appear in the linear combination. But by Proposition~\ref{propos_cut_cob_bal}, all components of~$\Sigma\setminusarrow N^{\bal}$ are balanced cobordisms. Hence inequality~\eqref{eq_ineq_Sigma_hN1} becomes an equality.
\end{proof}

We will also need the following proposition.

\begin{propos}\label{propos_KN}
 Suppose that $N\in\hCN(\Sigma,\beta^+,\beta^-)$. Let $\CK_N\subseteq\hCN(\Sigma,\beta^+,\beta^-)$ be the subposet consisting of all oriented multicurves~$K$ that are strictly contained in~$N$. Then $\CK_N$ is isomorphic to the poset of positive-dimensional proper faces of the cone~$C_{\Sigma,N}$.
\end{propos}

\begin{proof}
 It follows immediately from the definition of the poset~$\hCN(\Sigma,\beta^+,\beta^-)$ that an oriented submulticurve $K\subsetneq N$ belongs to~$\hCN(\Sigma,\beta^+,\beta^-)$, and hence to~$\CK_N$, if and only if it is a union of several elementary submulticurves.

 Let~$F$ be a proper positive-dimensional face of~$C_{\Sigma,N}$, and let $E_1,\ldots,E_k$ be all elementary submulticurves of~$N$ such that $v_{E_i}\in F$. Then $K=E_1\cup\cdots\cup E_k$ is a submulticurve belonging to~$\CK_N$, and $C_{\Sigma,K}=F$.

 To prove the proposition it remains to show that such oriented multicurves exhaust the whole set~$\CK_N$. Indeed, assume that $J$ is an arbitrary oriented multicurve belonging to~$\CK_N$. Since $J$ is the union of several elementary submulticurves of~$N$, we obtain that $C_{\Sigma,J}$ is the convex hull of several extremal rays of~$C_{\Sigma,N}$. Let $F$ be the minimal face of~$C_{\Sigma,N}$ containing~$C_{\Sigma,J}$. Then there exists a vector~$u$ that belongs simultaneously to the relative interior of~$C_{\Sigma,J}$ and to the relative interior of~$F$. By the above, we have that $F=C_{\Sigma,K}$ for some $K\in \CK_N\cup\{N\}$. Let $L$ be the oriented multicurve consisting of all components~$\delta_i$ of~$N$ that occur in~$u$ with positive coefficients. Since $u$ lies in the relative interior of~$C_{\Sigma,J}$, it is a linear combination with strictly positive coefficients of all extremal rays of~$C_{\Sigma,J}$. Since $J$ is the union of its elementary submulticurves, we obtain that $L=J$. Similarly, from the fact that  $u$ lies in the relative interior of~$C_{\Sigma,K}$, it follows that $L=K$. Thus $J=K$. The proposition follows.
 \end{proof}

\section{Cutting along a $W$-constant multicurve}\label{section_cut}

\subsection{Cutting a closed surface}
Fix an oriented closed surface $S$ of genus $g\ge 2$ and a primitive homology class $x\in H_1(S;\Z)$. Consider the complex of cycles $\CB=\CB_x(S)$ and the corresponding poset~$\CM$ of oriented multicurves, ordered by inclusion. Let $\CX\subseteq \CM$ be the poset consisting of the multicurves with all components in the homology class~$x$. Then $\Delta(\CX)$ is the barycentric subdivision of the complex of homologous curves~$\CC_x(S)$.

Following~\cite{HaMa12}, \cite{Min23a} consider the \textit{weight function} $W\colon\CB\to \R_{>0}$ given by
$$
W\left(\sum_{i=1}^m \lambda_i\alpha_i\right)=\sum_{i=1}^m \lambda_i,
$$
where $M=\alpha_1\cup\cdots\cup\alpha_m\in\CM$ and $\lambda_i\in\R_{>0}$. The function~$W$ is affine linear on each cell~$P_M$ of~$\CB$. Hence the maximum
$$
\max_{z\in P_M}W(z)
$$
is attained on a face of~$P_M$; we denote the submulticurve of~$M$ corresponding to this face by~$M^{\max}$, and call it the \textit{maximum submulticurve} of~$M$. Since $M^{\max}$ corresponds to a cell of~$\CB$, we have $M^{\max}\in \CM$. Moreover, $W(\balpha)=1$ if $\balpha\in\CC_x(S)$ and $W(\balpha)>1$ if $\balpha\in\CB\setminus\CC_x(S)$. Consequently,
if $M\notin\CX$, then $M^{\max}\notin\CX$.

A multicurve $M\in\CM$ is called \textit{$W$-constant} if $W$ is constant on~$P_M$, that is, $M^{\max}=M$.

\begin{propos}\label{propos_cut_bal}
 If $M$ is $W$-constant, then every connected component of~$S\setminusarrow M$ is a balanced cobordism.
\end{propos}

\begin{proof}
 Indeed, if a connected component~$\Theta$ of~$S\setminusarrow M$ were not balanced, then the boundary of~$\Theta$ would yield a vector~$v$ parallel to~$P_M$ with $W(v)\ne0$, and therefore, $W$ would be not constant on~$P_M$.
\end{proof}

The main result of this section is the following proposition.

\begin{propos}\label{propos_max}
 Let $M=\alpha_1\cup\cdots\cup\alpha_m\in\CM$ be a $W$-constant oriented multicurve, and let $\Theta_1,\ldots, \Theta_l$ be the connected components of~$S\setminusarrow M$. Let $K=\xi_1\cup\cdots\cup\xi_k$ be a non-empty oriented multicurve on $S$ such that $K$ is disjoint from~$M$ and no component of~$K$ is isotopic to a component of~$M$. Then the following two assertions are equivalent:
 \begin{enumerate}
  \item $M\cup K\in\CM$ and $(M\cup K)^{\max}=M$;
   \item for each $i=1,\ldots,l$, either $K|_{\Theta_i}=\varnothing$ or $K|_{\Theta_i}\in\CN(\Theta_i)$.
 \end{enumerate}
 \end{propos}

 \begin{proof} Let us prove that each of assertions~(1) and~(2) is equivalent to the following assertion:
 \begin{itemize}
 \item[($*$)] \textit{For every linear dependence
   \begin{equation}\label{eq_ld_S}
    \sum_{i=1}^k \kappa_i[\xi_i]+\sum_{i=1}^m \lambda_i[\alpha_i]=0
   \end{equation}
   in $H_1(S;\R)$, with  $\kappa_i\ge0$ and at least one $\kappa_i>0$, the inequality
   \begin{equation}\label{eq_ineq_S}
    \sum_{i=1}^k \kappa_i+\sum_{i=1}^m \lambda_i<0
   \end{equation}
   holds; moreover, there exists a dependence of the form~\eqref{eq_ld_S} with all $\kappa_i>0$.}
   \end{itemize}

  Choose an arbitrary $1$-cycle $\balpha=\sum_{i=1}^m\rho_i\alpha_i$ in the relative interior of~$P_M$. Then $\rho_i>0$ for all~$i$.

  First, let us prove that (1) $\Rightarrow$ ($*$).  Consider any linear dependence of the form~\eqref{eq_ld_S} with $\kappa_i\ge0$ and at least one $\kappa_i>0$. Then
  \begin{equation}\label{eq_bgamma_eps}
  \balpha_{\varepsilon}=\balpha+\varepsilon\left(\sum_{i=1}^k \kappa_i \xi_i+\sum_{i=1}^m \lambda_i\alpha_i\right)
  \end{equation}
  is a minimizing $1$-cycle for~$x$, provided $\varepsilon>0$ is sufficiently small (specifically, so that $\rho_i+\varepsilon\lambda_i>0$ for all~$i$). Moreover, $\supp(\balpha_{\varepsilon})\subseteq M\cup K$ and $\supp(\balpha_{\varepsilon})\not\subseteq M$ (since at least one $\kappa_i>0$). Hence $\balpha_{\varepsilon}$ is a point of~$P_{M\cup K}$ that does not lie in~$P_M$. Since $(M\cup K)^{\max}=M$, it follows that $W(\balpha_{\varepsilon})<W(\balpha)$, which yields the required inequality~\eqref{eq_ineq_S}.

  Moreover, any point $\bgamma$ in the relative interior of~$P_{M\cup K}$ is a minimizing $1$-cycle for~$x$ with strictly positive coefficients of all curves~$\xi_i$. Then $\bgamma-\balpha$ provides a required relation~\eqref{eq_ld_S} with all $\kappa_i>0$.

  Let us now prove that ($*$) $\Rightarrow$ (1). First, note that the homology classes of the components of~$M\cup K$ admit no one-sided relations. Indeed, if such a one-sided relation existed,  it would involve at least one class~$[\xi_i]$ (since $M\in\CM$) and would then violate inequality~\eqref{eq_ineq_S}.

  Second, take a linear dependence of the form~\eqref{eq_ld_S} with all $\kappa_i>0$. Then, for  sufficiently small $\varepsilon>0$, the $1$-cycle~$\balpha_{\varepsilon}$ given by~\eqref{eq_bgamma_eps} has support $M\cup K$. Moreover, $\balpha_{\varepsilon}\in\CB$, since the homology classes of the components of~$M\cup K$ admit no one-sided relations. Thus $M\cup K\in\CM$.

  Third, let $\bgamma$ be a point in $P_{M\cup K}\setminus P_M$. Then $\bgamma-\balpha$ provides a linear dependence of the form~\eqref{eq_ld_S} with  $\kappa_i\ge0$ and at least one $\kappa_i>0$. Inequality~\eqref{eq_ineq_S} then says that $W(\bgamma)<W(\balpha)$. Hence $(M\cup K)^{\max}=M$.

  Let us now prove that (2) $\Leftrightarrow$~$(*)$. For each $\alpha_i$, let $\alpha_i^+$ and~$\alpha_i^-$ be the corresponding boundary components of~$S\setminusarrow M$ such that $\alpha_i^+$ lies to the left of~$\alpha_i$ and $\alpha_i^-$ lies to the right of~$\alpha_i$. Let $U$ be the image of~$H_1(\Theta_1;\R)\oplus\cdots\oplus H_1(\Theta_l;\R)$ in~$H_1(S;\R)$. Then $U$  is the quotient of
  $
  H_1(\Theta_1;\R)\oplus\cdots\oplus H_1(\Theta_l;\R)
  $
  by the subspace generated by all differences $[\alpha_i^+]-[\alpha_i^-]$. Note that the homology classes of the components of~$M\cup K$ lie in~$U$. Hence inequalities~\eqref{eq_ineq_Sigma} for all dependences of the form~\eqref{eq_ld_Sigma} for balanced cobordisms~$\Theta_j$ with $K|_{\Theta_j}\ne \varnothing$ are equivalent to inequalities~\eqref{eq_ineq_S} for all dependences of the form~\eqref{eq_ld_S}. Moreover,  the existence of dependences~\eqref{eq_ld_Sigma} for all~$\Theta_j$ with all $\lambda_i>0$ is equivalent to the existence of a dependence of the form~\eqref{eq_ld_S} with all $\kappa_i>0$. Thus the equivalence (2)~$\Leftrightarrow$~$(*)$ follows from Proposition~\ref{propos_drain}.
 \end{proof}

\subsection{Cutting a cobordism}

As in Subsection~\ref{subsection_Nbb}, let now $\Sigma$ be a balanced cobordism with $B_+=\{\beta^+,\gamma_1^+,\ldots,\gamma_r^+\}$, $B_-=\{\beta^-,\gamma_1^-,\ldots,\gamma_r^-\}$, and distinguished boundary components~$\beta^+$ and~$\beta^-$. Consider an oriented multicurve $N\in\hCN(\Sigma,\beta^+,\beta^-)$. In this setting, we have two analogues of the submulticurve~$M^{\max}$, specifically, the balanced submulticurve~$N^{\bal}$ and the relatively balanced submulticurve~$N^{\rbal}$. The analogues of Proposition~\ref{propos_cut_bal} in these cases are given by Proposition~\ref{propos_cut_cob_bal}. Let us prove in turn the analogues of Proposition~\ref{propos_max}.

\begin{propos}\label{propos_max_Phi}
 Let $N=\delta_1\cup\cdots\cup\delta_n\in\hCN(\Sigma,\beta^+,\beta^-)$ be an oriented multicurve such that $N^{\bal}=N$, and let $\Theta_1,\ldots, \Theta_l$ be the connected components of~$\Sigma\setminusarrow N$. Let $K=\xi_1\cup\cdots\cup\xi_k$ be a non-empty oriented multicurve on $\Sigma$ such that $K$ is disjoint from~$N$ and no component of~$K$ is isotopic to a component of~$N$ or to a boundary component of~$\Sigma$. Then the following two assertions are equivalent:
 \begin{enumerate}
  \item $N\cup K\in\hCN(\Sigma,\beta^+,\beta^-)$ and $(N\cup K)^{\bal}=N$.
 \item for each $i=1,\ldots,l$, either $K|_{\Theta_i}=\varnothing$ or $K|_{\Theta_i}\in\CN(\Theta_i)$.
 \end{enumerate}
 \end{propos}

\begin{proof}
We prove that  assertions~(1) and~(2) are each equivalent to the following assertion:

\begin{itemize}
 \item[($**$)] \textit{For every linear dependence
   \begin{equation}\label{eq_ld_Phi}
    \sum_{i=1}^k \kappa_i[\xi_i]+ \sum_{i=1}^n \lambda_i[\delta_i]+\sum_{i=1}^r \mu_i^+[\gamma_i^+]+\sum_{i=1}^r \mu_i^-[\gamma_i^-]+\nu^+[\beta^+]+\nu^-[\beta^-] =0
   \end{equation}
   in $H_1(\Sigma;\R)$, with $\kappa_i\ge0$ and at least one $\kappa_i>0$, the inequality
   \begin{equation}\label{eq_ineq_Phi}
    \sum_{i=1}^k \kappa_i+ \sum_{i=1}^n\lambda_i+\sum_{i=1}^r \mu_i^+ +\sum_{i=1}^r \mu_i^-+\nu^+ +\nu^-<0
   \end{equation}
   holds; moreover, there exists a linear dependence of the form~\eqref{eq_ld_Phi} with all $\kappa_i>0$.}
\end{itemize}

The equivalence (2)~$\Leftrightarrow$~($**$) is proved in exactly the same way as the corresponding equivalence in the proof of Proposition~\ref{propos_max}. Thus it remains to prove (1)~$\Leftrightarrow$~($**$).

 Since $N\in \hCN(\Sigma,\beta^+,\beta^-)$ and $N^{\bal}=N$, from Proposition~\ref{propos_drain_hN} and Corollary~\ref{cor_cut_cob_bal} it follows that there exists a linear dependence
 \begin{equation}\label{eq_lin_dep_aux_Phi}
 \sum_{i=1}^n\rho_i[\delta_i]+\sum_{i=1}^r \sigma_i^+[\gamma_i^+]+\sum_{i=1}^r \sigma_i^-[\gamma_i^-]+\tau^+[\beta^+]+\tau^-[\beta^-] =0
 \end{equation}
 with all $\rho_i>0$ such that
 \begin{gather}\label{eq_lin_dep_aux_coeff2_Phi}
 \sum_{i=1}^n\rho_i+\sum_{i=1}^r \sigma_i^++\sum_{i=1}^r \sigma_i^-+\tau^++\tau^-=0,\\
 \sum_{i=1}^n\rho_i+\sum_{i=1}^r \sigma_i^++\sum_{i=1}^r \sigma_i^-<0.\notag
 \end{gather}

 Let us prove that (1) $\Rightarrow$ ($**$).  Consider a linear dependence of the form~\eqref{eq_ld_Phi} with $\kappa_i\ge0$ and at least one $\kappa_i>0$. Multiplying this linear dependence by $\varepsilon>0$ and adding~\eqref{eq_lin_dep_aux_Phi}, we obtain
 \begin{multline}\label{eq_ld_Phi_aux}
    \sum_{i=1}^k \varepsilon \kappa_i[\xi_i]+ \sum_{i=1}^n (\rho_i+\varepsilon \lambda_i)[\delta_i]+\sum_{i=1}^r \bigl(\sigma_i^+ + \varepsilon \mu_i^+\bigr)[\gamma_i^+]+\sum_{i=1}^r \bigl(\sigma_i^- + \varepsilon \mu_i^-\bigr)[\gamma_i^-]\\
    {}+(\tau^+ + \varepsilon \nu^+)[\beta^+]+(\tau^- + \varepsilon \nu^-)[\beta^-] =0.
   \end{multline}
If $\varepsilon$ is sufficiently small (specifically, so that $\rho_i+\varepsilon \lambda_i>0$ for all~$i$), then the coefficients of all~$[\xi_i]$ and all~$[\delta_i]$ in~\eqref{eq_ld_Phi_aux} are nonnegative, and at least one coefficient of~$[\xi_i]$ is strictly positive. Since $N\cup K\in\hCN(\Sigma,\beta^+,\beta^-)$ and $(N\cup K)^{\bal}=N$, Corollary~\ref{cor_cut_cob_bal}  implies that
$$
\sum_{i=1}^k \varepsilon \kappa_i+ \sum_{i=1}^n (\rho_i+\varepsilon \lambda_i)+\sum_{i=1}^r \bigl(\sigma_i^+ + \varepsilon \mu_i^+\bigr)+\sum_{i=1}^r \bigl(\sigma_i^- + \varepsilon \mu_i^-\bigr)+\tau^+ + \varepsilon \nu^+ +\tau^- + \varepsilon \nu^-<0.
$$
Combining this with~\eqref{eq_lin_dep_aux_coeff2_Phi}, we obtain the required inequality~\eqref{eq_ineq_Phi}.

The existence of a linear dependence of the form~\eqref{eq_ld_Phi} with all $\kappa_i>0$ follows immediately from the fact that $N\cup K\in \hCN(\Sigma,\beta^+,\beta^-)$ and Proposition~\ref{propos_drain_hN}.

Let us now prove that ($**$) $\Rightarrow$ (1).  To prove that $N\cup K\in \hCN(\Sigma,\beta^+,\beta^-)$, we need to check that every component of~$N\cup K$ is contained in an elementary submulticurve of~$N\cup K$ and every elementary submulticurve of~$N\cup K$ is either draining or relatively draining.

First, we have linear dependences~\eqref{eq_ld_Phi} and~\eqref{eq_lin_dep_aux_Phi} with all $\kappa_i>0$ and all $\rho_i>0$, respectively. Then, for a sufficiently small $\varepsilon>0$, the linear dependence~\eqref{eq_ld_Phi_aux} has positive coefficients of all~$[\xi_i]$ and all~$[\delta_i]$. By Proposition~\ref{propos_cone_dim}, this linear dependence is a linear combination with positive coefficients of linear dependencies corresponding to elementary submulticurves $E\subseteq N\cup K$. Consequently, every component of~$N\cup K$ is contained in such an elementary submulticurve.

Second, let $E\subseteq N\cup K$ be an arbitrary elementary submulticurve. If $E$ is contained in~$N$, then  $E$ is either draining or relatively draining, since $N\in\hCN(\Sigma,\beta^+,\beta^-)$. Assume that $E$ contains at least one component of~$K$. Then the vector~$v_E$  yields a linear dependence of the form~\eqref{eq_ld_Phi} with all $\kappa_i\ge0$ and at least one $\kappa_i>0$. The corresponding inequality~\eqref{eq_ineq_Phi} implies that $E$ is draining. Thus $N\cup K\in\hCN(\Sigma,\beta^+,\beta^-)$. Moreover, we have proved that any elementary submulticurve $E\subseteq N\cup K$ containing at least one component of~$K$ is draining, and therefore, is not balanced. It follows that $(N\cup K)^{\bal}\subseteq N$. On the other hand, $(N\cup K)^{\bal}\supseteq N^{\bal}=N$. Thus $(N\cup K)^{\bal}=N$.
\end{proof}

Before stating an analogue of Proposition~\ref{propos_max_Phi} for the case $N^{\rbal}=N$, let us prove the following auxiliary proposition.

\begin{propos}
 Suppose that $N\in \hCN(\Sigma,\beta^+,\beta^-)$ and $N^{\rbal}\ne \varnothing$. Then $\beta^+$ and~$\beta^-$ lie in different connected components of~$\Sigma\setminusarrow N$.
\end{propos}

\begin{proof}
 If $E$ is an elementary multicurve that does not separate~$\beta^+$ from~$\beta^-$, then the properties of being draining and relatively draining  are equivalent for~$E$. Consequently, if an oriented multicurve $N\in \hCN(\Sigma,\beta^+,\beta^-)$ does not separate~$\beta^+$ from~$\beta^-$, then all its elementary submulticurves are relatively draining, and therefore $N^{\rbal}=\varnothing$.
\end{proof}

\begin{propos}\label{propos_max_Psi}
 Let $N=\delta_1\cup\cdots\cup\delta_n\in\hCN(\Sigma,\beta^+,\beta^-)$ be an oriented multicurve such that $N^{\rbal}=N$. Let $R^+$ and~$R^-$ be the connected components of~$\Sigma\setminusarrow N$ containing~$\beta^+$ and~$\beta^-$, respectively, and let $\Theta_1,\ldots, \Theta_l$ be all other connected components of~$\Sigma\setminusarrow N$. Let $K=\xi_1\cup\cdots\cup\xi_k$ be a non-empty oriented multicurve on $\Sigma$ such that $K$ is disjoint from~$N$ and no component of~$K$ is isotopic to a component of~$N$ or to a boundary component of~$\Sigma$. Then the following two assertions are equivalent:
 \begin{enumerate}
  \item $N\cup K\in\hCN(\Sigma,\beta^+,\beta^-)$ and $(N\cup K)^{\rbal}=N$.
 \item for each $i=1,\ldots,l$, either $K|_{\Theta_i}=\varnothing$ or $K|_{\Theta_i}\in\CN(\Theta_i)$, and for $\sigma\in\{+,-\}$, either $K|_{R^{\sigma}}=\varnothing$ or $K|_{R^{\sigma}}\in\CN(R^{\sigma},\beta^{\sigma})$.
 \end{enumerate}
 \end{propos}

 \begin{remark}
In Subsection~\ref{subsection_Nb}, the poset~$\CN(R^{\sigma},\beta^{\sigma})$ was defined when $R^{\sigma}$ has at least five boundary components. If $R^{\sigma}$ has three boundary components, then we mean that $\CN(R^{\sigma},\beta^{\sigma})=\varnothing$.
 \end{remark}
The proof of Proposition~\ref{propos_max_Psi} is completely analogous to the proof of Proposition~\ref{propos_max_Phi}, with assertion~($**$) replaced by the following assertion:
\begin{itemize}
 \item[($*{*}*$)] \textit{For every linear dependence
   \begin{equation*}
    \sum_{i=1}^k \kappa_i[\xi_i]+ \sum_{i=1}^n \lambda_i[\delta_i]+\sum_{i=1}^r \mu_i^+[\gamma_i^+]+\sum_{i=1}^r \mu_i^-[\gamma_i^-]+\nu^+[\beta^+]+\nu^-[\beta^-] =0
   \end{equation*}
   in $H_1(\Sigma;\R)$, with $\kappa_i\ge0$ and at least one $\kappa_i>0$, the inequality
   \begin{equation*}
    \sum_{i=1}^k \kappa_i+ \sum_{i=1}^n\lambda_i+\sum_{i=1}^r \mu_i^+ +\sum_{i=1}^r \mu_i^-<0
   \end{equation*}
   holds; moreover, there exists a linear dependence of the form~\eqref{eq_ld_Phi} with all $\kappa_i>0$.}
\end{itemize}

\section{Proof of Theorem~\ref{thm_main}}\label{section_F}

In this section, we derive Theorem~\ref{thm_main} from Proposition~\ref{propos_D_conn}. The proof of Proposition~\ref{propos_D_conn} will be given in Sections~\ref{section_Phi}--\ref{section_proof_main_prop}.

\subsection{Morse function $F$}

Recall that we have a homeomorphism
$$
(\CB_x(S),\CC_x(S))\approx (\Delta(\CM),\Delta(\CX)).
$$

Following Hatcher and Margalit~\cite{HaMa12}, Minahan~\cite{Min23a} considered the \textit{weight function} $W\colon\CB_x(S)\to \R_{>0}$ given by
$$
W\left(\sum \lambda_i\alpha_i\right)=\sum \lambda_i.
$$
In~\cite{Min23a} Minahan claimed that $W$ is a $(g-3)$-acyclic PL Morse function on~$\CB_x(S)$. (He used a more general definition of a PL Morse function that allows $W$-constant cells; then the $(g-3)$-acyclicity means that the descending link of every $W$-constant $k$-cell is $(g-3-k)$-acyclic.) However, the following example shows that this claim is false (see also the discussion in~\cite{Put_new}).

\begin{ex}\label{example_mistake}
Let $M=\alpha_1\cup\alpha_2\cup\alpha_3$ be  a three-component oriented multicurve such that $[\alpha_1]=[\alpha_2]$,  $x=[\alpha_1]+[\alpha_3]$, and the connected component of~$S\setminus (\alpha_1\cup\alpha_2)$ containing~$\alpha_3$ has genus~$1$. Then $P_M$ is a $W$-constant $1$-cell of~$\CB$, with $W|_{P_M}=2$. To compute the descending link of~$P_M$ we need to find all oriented multicurves $L\in\CM$ such that $L\supsetneq M$ and $W(z)\le 2$ for all $z\in P_L$, with equality if and only if $z\in P_M$. Any such $L$ has the form $L=M\cup\delta$, where $\delta$ is an oriented simple closed curve in the pair of pants bounded by $\alpha_1$, $\alpha_2$, $\alpha_3$ and satisfying $[\delta]=x$. It follows that the descending link of~$P_M$ is an infinite discrete set; hence it is not connected. Consequently, the function~$W$ is not even $1$-acyclic.
\end{ex}

Nevertheless, we will show that  the function~$W$ can be modified so as to obtain a Morse function~$F$ on~$(\Delta(\CM),\Delta(\CX))$ (in the sense of Definition~\ref{defin_MF_rel})
with $(g-3)$-connected descending links of vertices. This modification reduces to a suitable perturbation of~$W$ that yields a function~$F$ with no constant cells of positive dimension outside~$\Delta(\CX)$. Let us now construct~$F$.

\begin{figure}[!ht]
\input{fig_piles}
 \caption{Special components and piles (outer and inner components are colored red and blue, respectively, special components are filled with pink)}\label{fig_piles}
\end{figure}
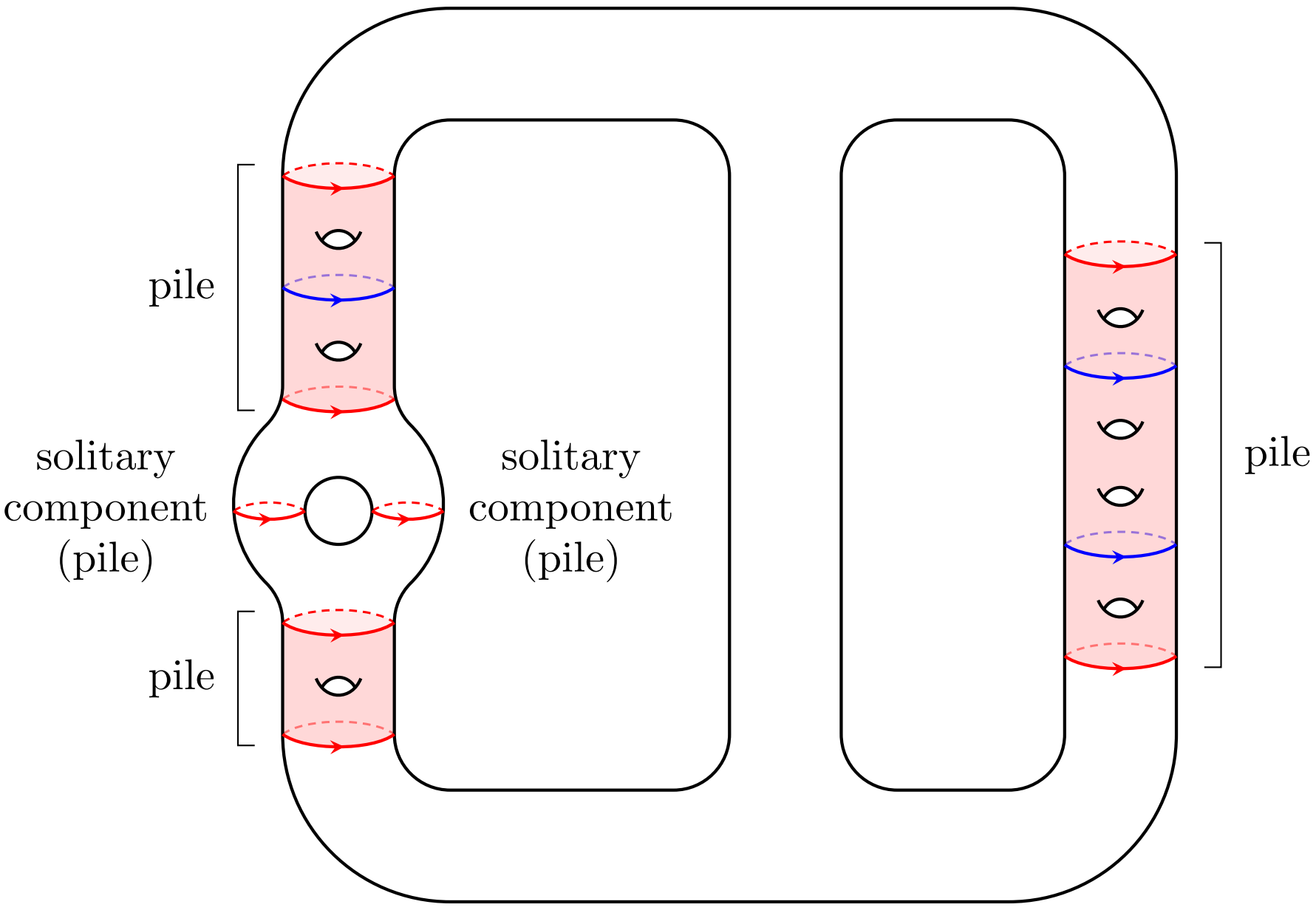

First, we need  to introduce some terminology. Consider an oriented multicurve $M\in\CM$. A connected component $\Sigma$ of~$S\setminusarrow M$ will be called \textit{special} if it has exactly two boundary components; see Fig.~\ref{fig_piles}. (Note that any connected component of~$S\setminusarrow M$ has at least two boundary components, since $M$ has no separating components.) Any special component is bounded by a pair of homologous components of~$M$. (In the exceptional case  of a single-component multicurve~$M$, both boundary component of~$S\setminusarrow M$ come from the same curve.) A component~$\gamma$ of~$M$ will be called \textit{inner} if the components of~$S\setminusarrow M$ lying on both sides of~$\gamma$ are special. All other components of~$M$ will be called \textit{outer}. Let $M^{\out}$ denote the submulticurve of~$M$ consisting of all outer components.

A \textit{pile} is a maximal (by inclusion) sequence $\alpha_1,\ldots,\alpha_k$ of (distinct) components of~$M$ such that $\alpha_i$ and~$\alpha_{i+1}$ bound a special connected component of~$S\setminusarrow M$ for each $i=1,\ldots,k-1$. (We consider pile as a subset of the set of components of~$M$; in particular, we do not distinguish between a sequence and its reverse.) If all components of~$M$ are mutually homologous, i.e., $M\in\CX$, then every connected component of~$S\setminusarrow M$ is special. Thus, all components of~$M$ form a \textit{cyclic pile}, i.e., a pile with no outer components. However, if $M\notin\CX$, then the first and last components in every pile are outer, while all intermediate components are inner. (If $k=1$, then the pile consists of a single outer component; such components of~$M$ will be called \textit{solitary}.) Consequently, if $M\notin\CX$, then every component of~$M$ is homologous to a component of~$M^{\out}$. We therefore have the following proposition.

\begin{propos}\label{propos_one_nonspec}
 If $M\in \CM\setminus\CX$, then
 \begin{enumerate}
  \item the oriented multicurve~$M^{\out}$ is non-empty and belongs to~$\CM\setminus \CX$;
  \item at least one of the components of~$S\setminusarrow M$ is non-special.
 \end{enumerate}
\end{propos}

Fix a small $\varepsilon>0$ (in fact, any $\varepsilon<\frac{1}{12g}$ will do). We define the required Morse function $F\colon \CM\to\R$ as follows. If $M\in\CX$, then we set $F(M)=1$. The restriction of~$F$ to~$\CM\setminus\CX$ will be given by
\begin{equation}\label{eq_F}
F=F_0+\varepsilon F_1+\varepsilon^2F_2+\varepsilon^3F_3.
\end{equation}
Let us now define the functions $F_0,\ldots,F_3\colon\CM\setminus\CX\to\R$ in turn.

First, set
\begin{equation}\label{eq_F0}
F_0(M)=\max_{z\in P_M}W(z).
\end{equation}
Then $F_0(M)$ is a positive integer and $F_0(M)>1$ whenever $M\notin\CX$.
Recall that we denote by $M^{\max}$ the submulticurve of~$M$ such that the maximum~\eqref{eq_F0} is attained on the face~$P_{M^{\max}}$ of~$P_M$. We have $M^{\max}\in\CM\setminus \CX$ whenever $M\in\CM\setminus \CX$.

Let $p$ be the number of piles in~$M^{\max}$, and let $\Xi_1,\ldots,\Xi_s$ be all special components of~$S\setminusarrow M^{\max}$. (We stress that we consider piles and special components for~$M^{\max}$ rather than for~$M$ itself.)  We set
\begin{align}
 F_1(M)&=p,\label{eq_F1}\\
 F_2(M)&=\sum_{i=1}^se(\Xi_i),\\
 F_3(M)&=-|M|.\label{eq_F3}
\end{align}
and then define the function~$F$ by~\eqref{eq_F}.

The functions $F_0,\ldots,F_3$ take integer values. Moreover, we have $|F_i(M)|<3g$ for each $i=1,2,3$ and all~$M$. Since $\varepsilon$ is small enough, we obtain the following proposition.

\begin{propos}
 The order on~$\CM\setminus\CX$ induced by the function~$F$ coincides with the lexicographic order induced by the tuple of functions~$(F_0,F_1,F_2,F_3)$. Specifically, $F(M_1)<F(M_2)$ if and only if there is an index~$j$ such that $F_i(M_1)=F_i(M_2)$ for all $i<j$, and $F_j(M_1)<F_j(M_2)$.
\end{propos}

We now define
$$
M^{\omax}=(M^{\max})^{\out}.
$$
The oriented multicurve~$M^{\omax}$ will be called the \textit{outer maximum submulticurve} of~$M$. Proposition~\ref{propos_one_nonspec} immediately implies the following.

\begin{cor}
 If $M\in \CM\setminus\CX$, then the submulticurve~$M^{\omax}$ is non-empty and belongs to~$\CM\setminus\CX$ as well.
\end{cor}

\begin{propos}\label{propos_order_explicit}
 Suppose that $M_1,M_2\in\CM$, $M_2\notin\CX$, and $M_1\subsetneq M_2$. Then $F(M_1)\ne F(M_2)$. Moreover,
 \begin{enumerate}
  \item $F(M_1)>F(M_2)$ if $M_1^{\omax}=M_2^{\omax}$,
  \item $F(M_1)<F(M_2)$, otherwise.
 \end{enumerate}
 Thus $F$ is a Morse function on~$(\Delta(\CM),\Delta(\CX))$ in the sense of Definition~\ref{defin_MF_rel}.
\end{propos}

\begin{proof}
If $M_1\in\CX$, then $F(M_1)=1$, $F(M_2)>1$, $M_1^{\omax}=\varnothing$, and $M_2^{\omax}\ne \varnothing$. Hence the assertion of the proposition holds.

We now suppose that $M_1\notin\CX$. Since $M_1\subsetneq M_2$, the cell $P_{M_1}$ is a proper face of~$P_{M_2}$. Hence $F_0(M_1)\le F_0(M_2)$.

First, assume that $F_0(M_1)<F_0(M_2)$. Then $F(M_1)<F(M_2)$. Moreover, $M_1^{\omax}\ne M_2^{\omax}$, since the function~$W$ equals~$F_0(M_1)$ on~$P_{M_1^{\omax}}$ and equals~$F_0(M_2)$ on~$P_{M_2^{\omax}}$.

Second, assume that $F_0(M_1)=F_0(M_2)$. Then $M_1^{\max}\subseteq M_2^{\max}$. Let us consider two cases.

\textsl{Case 1: all components of~$M_2^{\max}$ not lying in~$M_1^{\max}$ are inner.}  Then $M_1^{\omax}=M_2^{\omax}$. Further, the numbers of piles in~$M_1^{\max}$ and~$M_2^{\max}$ are equal; hence, $F_1(M_1)=F_1(M_2)$. Moreover, each special component of~$S\setminusarrow M_1^{\max}$ is subdivided by the (inner) components of~$M_2^{\max}\setminus M_1^{\max}$ into special components of~$S\setminusarrow M_2^{\max}$. Therefore, the sum of the Euler characteristics of the special components of~$S\setminusarrow M_1^{\max}$ equals that of~$S\setminusarrow M_2^{\max}$. Consequently, $F_2(M_1)=F_2(M_2)$. Since $M_1\subsetneq M_2$, we have $F_3(M_1)> F_3(M_2)$. Thus $F(M_1)>F(M_2)$.

\textsl{Case 2: $M_2^{\max}$ contains an outer component $\gamma\notin M_1^{\max}$.} Then $M_1^{\omax}\ne M_2^{\omax}$. Let us prove that $F(M_1)<F(M_2)$.
If $M_2^{\max}$ has a pile with no components in~$M_1^{\max}$, then $M_1^{\max}$ has strictly fewer piles than~$M_2^{\max}$, so $F_1(M_1)<F_1(M_2)$, and hence $F(M_1)<F(M_2)$. Now, suppose that every pile in~$M_2^{\max}$ contains a component lying in~$M_1^{\max}$; then $F_1(M_1)=F_1(M_2)$. Further, every special component of~$S\setminusarrow M_1^{\max}$ is contained in the union of special components of~$S\setminusarrow M_2^{\max}$. Moreover, let $\Sigma$ be the (unique) special component of~$S\setminusarrow M_2^{\max}$ adjacent to~$\gamma$; then $\Sigma$ becomes part of a non-special component of~$S\setminusarrow M_1^{\max}$. Consequently,
$$
F_2(M_1)\le F_2(M_2)-e(\Sigma)\le F_2(M_2)-1,
$$
and therefore $F(M_1)<F(M_2)$.
\end{proof}

\subsection{Descending links of vertices}\label{subsection_desc_link}

Let
$$
\Lk^{\downarrow}(M)=\Lk^{\downarrow}(M,\Delta(\CM))
$$ denote the descending link of a vertex~$M\in\CM\setminus\CX$  for the function~$F$. In this subsection, we prove the following proposition.

\begin{propos}\label{propos_link_B_conn}
Suppose that $M\in\CM\setminus\CX$ . Then $\Lk^{\downarrow}(M)$ is $(g-3)$-connected.
\end{propos}

We consider the decompositions~\eqref{eq_Lk} and~\eqref{eq_Lk_down}:
\begin{align}
\Lk(M)&=\Delta(\CK_M)*\Delta(\CL_M),\notag\\
\Lk^{\downarrow}(M)&=\Delta\bigl(\CK^{\downarrow}_M\bigr)*\Delta\bigl(\CL^{\downarrow}_M\bigr),\label{eq_Lk_KMLM}
\end{align}
Here
\begin{itemize}
\item $\CK_M$ is the subposet of~$\CM$ consisting of all multicurves~$K$ such that $K\subsetneq M$,
\item $\CL_M$ is the subposet of~$\CM$ consisting of all multicurves~$L$ such that $M\subsetneq L$,
\item $\CK_M^{\downarrow}$ and~$\CL_M^{\downarrow}$ are the subposets of~$\CK_M$ and $\CL_M$, respectively, consisting of all multicurves~$J$ with $F(J)<F(M)$.
\end{itemize}

The proof of Proposition~\ref{propos_link_B_conn} will be divided into several lemmas.

\begin{lem}\label{lem_K_contr}
 Suppose that $M\in \CM\setminus\CX$. If $M^{\omax}\ne M$, then $\Delta\bigl(\CK_M^{\downarrow}\bigr)$, and hence $\Lk^{\downarrow}(M)$, is contractible. If $M^{\omax}= M$, then $\Delta\bigl(\CK_M^{\downarrow}\bigr)$ is homeomorphic to the sphere~$S^{\dim(P_M)-1}$. \textnormal{(}We use a convention that $S^{-1}=\varnothing$.\textnormal{)}
\end{lem}

\begin{proof}
  The simplicial complex~$\Delta(\CK_M)$ is isomorphic to the barycentric subdivision of~$\partial P_M$, and hence is homeomorphic to~$S^{\dim(P_M)-1}$. If $M^{\omax}=M$, then from Proposition~\ref{propos_order_explicit} it follows that $\CK_M^{\downarrow}=\CK_M$. Therefore, $\Delta\bigl(\CK_M^{\downarrow}\bigr)\approx S^{\dim(P_M)-1}$.

  Assume that $M^{\omax}\ne M$.
  Since $M\notin\CX$,  we have $M^{\omax}\ne\varnothing$. Hence $P_{M^{\omax}}$ is a proper face of~$P_M$. We set $\CK_M^{\uparrow}=\CK_M\setminus\CK_M^{\downarrow}$. By Proposition~\ref{propos_order_explicit}, $\CK_M^{\uparrow}$ is the poset of all oriented multicurves $K\subsetneq M$ such that $K\supseteq M^{\omax}$. If $Q$ is a convex polytope dual to~$P_M$, then there is a canonical isomorphism $\mathrm{bd}(\partial P_M)\cong\mathrm{bd}(\partial Q)$, where $\mathrm{bd}(-)$ denotes the barycentric subdivision. From the obtained description of~$\CK_M^{\uparrow}$ it follows that this isomorphism takes the subcomplex~$\Delta(\CK_M^{\uparrow})$ to the barycentric subdivision of the face~$F$ of~$Q$ dual to the face~$P_{M^{\omax}}$ of~$P_M$. Therefore the pair~$\bigl(\Delta(\CK_M),\Delta\bigl(\CK_M^{\uparrow}\bigr)\bigr)$ is PL homeomorphic to the standard pair $$\left(S^{\dim(P_M)-1}, D^{\dim(P_M)-\dim(P_{M^{\omax}})-1}\right).$$ Hence the complement $\Delta(\CK_M)\setminus \Delta\bigl(\CK_M^{\uparrow}\bigr)$ is contractible. The simplicial complex~$\Delta\bigl(\CK_M^{\downarrow}\bigr)$ is a deformation retract of~$\Delta(\CK_M)\setminus \Delta\bigl(\CK_M^{\uparrow}\bigr)$. Consequently, it is also contractible.
\end{proof}

\begin{lem}\label{lem_omax}
 Let $M\in\CM\setminus\CX$ be an oriented multicurve such that $M^{\omax}=M$. Let $\Xi_1,\ldots,\Xi_s$ be the special components of~$S\setminusarrow M$ and $\CT_1,\ldots\CT_t$ the non-special components of~$S\setminusarrow M$. Let $K$ be a non-empty oriented multicurve on $S$ such that $K$ is disjoint from~$M$ and no component of~$K$ is isotopic to a component of~$M$. Then the following two assertions are equivalent:
 \begin{enumerate}
  \item $M\cup K\in\CM$ and $(M\cup K)^{\omax}=M$,
  \item the following conditions hold:
\begin{enumerate}
 \item for each $i=1,\ldots,s$, either $K|_{\Xi_i}=\varnothing$ or $K|_{\Xi_i}\in\CS(\Xi_i)$,
 \item for each $i=1,\ldots,t$, either $K|_{\CT_i}=\varnothing$ or $K|_{\CT_i}\in\CN(\CT_i)$.
\end{enumerate}
 \end{enumerate}
\end{lem}

\begin{proof}
First, let us prove that (1) $\Rightarrow$ (2). We set $L=(M\cup K)^{\max}$, $K_1=L\setminus M$, and $K_2=(M\cup K)\setminus L$. Then $M=L^{\out}$ is obtained from~$L$ by removing the inner components. Hence, $K_1$ is contained in the union $\Xi=\Xi_1\cup\cdots\cup\Xi_s$ and, for each $i=1,\ldots,s$, we have either $K_1|_{\Xi_i}=\varnothing$ or $K_1|_{\Xi_i}\in\CS(\Xi_i)$. Further, the non-special connected components of~$S\setminusarrow L$ are exactly the non-special connected components $\CT_1,\ldots,\CT_t$ of~$S\setminusarrow M$. Moreover, from Definition~\ref{defin_drain} it follows immediately that $\CN(\Theta)=\varnothing$ for every special connected component~$\Theta$ of~$S\setminusarrow L$. Hence, by Proposition~\ref{propos_max},
$K_2$ is contained in the union $\CT=\CT_1\cup\cdots\cup\CT_t$, and each $K_2|_{\CT_i}$ is either empty or belongs to~$\CN(\CT_i)$. Since $K_1\subseteq \Xi$ and $K_2 \subseteq\CT$, we finally obtain that $K|_{\Xi_i}=K_1|_{\Xi_i}$ and $K|_{\CT_i}=K_2|_{\CT_i}$, which completes the proof of assertion~(2).

Let us now show that (2) $\Rightarrow$ (1). Let $K_1$ be the union of all $K|_{\Xi_i}$ for $i=1,\ldots,s$, and let $K_2$ be the union of all $K|_{\CT_i}$ for $i=1,\ldots,t$.
Since every component of~$K_1$ is homologous to a component of~$M$, we obtain that $M\cup K_1\in\CM$; moreover, $(M\cup K_1)^{\out}=M$. Further, by Proposition~\ref{propos_max}, we obtain that the multicurve $M\cup K=M\cup K_1\cup K_2$ belongs to~$\CM$ and $(M\cup K)^{\max}=M\cup K_1$. Therefore, $(M\cup K)^{\omax}=M$.
\end{proof}

\begin{cor}\label{cor_omax}
 Let $M$, $\Xi_1,\ldots,\Xi_s$, $\CT_1,\ldots\CT_t$ be as in Lemma~\ref{lem_omax}. Then
 $$
 \CL_M^{\downarrow}=\CS(\Xi_1)\diamond\cdots \diamond\CS(\Xi_s)\diamond\CN(\CT_1)\diamond\cdots \diamond\CN(\CT_t).
 $$
\end{cor}

Combining formula~\eqref{eq_Lk_KMLM}, Lemma~\ref{lem_K_contr}, and Corollary~\ref{cor_omax}, and taking into account that $\dim(P_M)=s+t-1$ by Proposition~\ref{propos_dim_PM}, we obtain the following corollary.

\begin{cor}\label{cor_Lk_expl}
Let $M$, $\Xi_1,\ldots,\Xi_s$, $\CT_1,\ldots\CT_t$ be as in Lemma~\ref{lem_omax}. Then there is a homeomorphism
\begin{equation*}
\Lk^{\downarrow}(M)
\approx S^{s+t-2}*\CC_{\spl}(\Xi_1)*\cdots *\CC_{\spl}(\Xi_s)*\D(\CT_1)*\cdots *\D(\CT_t).
\end{equation*}
\end{cor}

\begin{proof}[Proof of Proposition~\ref{propos_link_B_conn}]
If $M^{\omax}\ne M$, then $\Lk^{\downarrow}(M)$ is contractible by Lemma~\ref{lem_K_contr}. Assume that $M^{\omax}= M$. By Corollary~\ref{cor_split_2}, every complex~$\CC_{\spl}(\Xi_i)$ is $(e(\Xi_i)/2-3)$-connected; by Proposition~\ref{propos_D_conn}, every complex~$\D(\CT_i)$ is $(e(\CT_i)/2-2)$-connected. Therefore, by Corollary~\ref{cor_Lk_expl} and Proposition~\ref{propos_join_conn}, the complex~$\Lk^{\downarrow}(M)$ is $q$-connected with
\begin{align*}
q&=s+t-3+\sum_{i=1}^s\left(\frac{e(\Xi_i)}{2}-1\right)+\sum_{i=1}^t\frac{e(\CT_i)}{2}\\
{}&=\frac{e(S)}2+t-3=g+t-4\ge g-3,
\end{align*}
where the last inequality holds by Proposition~\ref{propos_one_nonspec}.
\end{proof}

\subsection{Proof of Theorem~\ref{thm_main}} The complex $\Delta(\CM)\approx\CB$ is contractible by Theorem~\ref{thm_BBM}. The function~$F$ is a Morse function on~$(\Delta(\CM),\Delta(\CX))$; moreover, by Proposition~\ref{propos_link_B_conn}, the descending links~$\Lk^{\downarrow}(M)$ are $(g-3)$-connected for all $M\in\CM\setminus\CX$. By part~(2) of Proposition~\ref{propos_MF_k}, we obtain that the complex $\Delta(\CX)\approx\CC_x(S)$ is also $(g-3)$-connected. This completes the proof of Theorem~\ref{thm_main}.

\section{Morse function on $\bigl(\Delta\bigl(\hCN(\Sigma,\beta^+,\beta^-)\bigr),\Delta\bigl(\CN(\Sigma)\bigr)\bigr)$}\label{section_Phi}

The aim of the present section is to prove the following proposition.

\begin{propos}\label{propos_ind_step1}
 Let $\Sigma$ be a balanced cobordism with $|B_+(\Sigma)|=|B_-(\Sigma)|=r+1$, where $r\ge 2$, with two distinguished boundary components~$\beta^+\in B_+(\Sigma)$ and~$\beta^-\in B_-(\Sigma)$. Assume inductively that the assertion of Proposition~\ref{propos_D_conn} holds for all balanced cobordisms~$\Theta$ with $e(\Theta)<e(\Sigma)$ and $|B_+(\Theta)|=|B_-(\Theta)|\ge 2$. Then there exists a Morse function on $$\bigl(\Delta\bigl(\hCN(\Sigma,\beta^+,\beta^-)\bigr),\Delta\bigl(\CN(\Sigma)\bigr)\bigr)$$
 such that the descending links of all vertices in~$\hCN(\Sigma,\beta^+,\beta^-)\setminus\CN(\Sigma)$ are $(e(\Sigma)/2-2)$-connected.
\end{propos}

\subsection{Morse function~$\Phi$}

Let us introduce analogues of all objects from Section~\ref{section_F} in our setting, and then use them to construct a Morse function $$\Phi\colon \hCN(\Sigma,\beta^+,\beta^-)\to\R,$$ which will serve as an analogue of the function~$F$. We again fix a small $\varepsilon>0$. If $N\in\CN(\Sigma)$, then we set $\Phi(N)=0$. The restriction of~$\Phi$ to~$\hCN(\Sigma,\beta^+,\beta^-)\setminus\CN(\Sigma)$ is given by
\begin{equation}\label{eq_Phi}
\Phi=1+\varepsilon \Phi_1+\varepsilon^2\Phi_2+\varepsilon^3\Phi_3,
\end{equation}
where the functions $\Phi_1,\Phi_2,\Phi_3$ will be defined below.

Consider an oriented multicurve $N\in\hCN(\Sigma,\beta^+,\beta^-)$. The definitions of special and non-special components of~$\Sigma\setminusarrow N$, inner and outer components of~$N$, the outer submulticurve~$N^{\out}\subseteq N$, and piles are literally as in the closed case (see Section~\ref{section_F}). Specifically,
\begin{itemize}
 \item a connected component $\Xi$ of~$\Sigma\setminusarrow N$ is \textit{special} if and only if it has exactly two boundary components,
 \item a component $\delta$ of~$N$ is \textit{inner} if and only if the components of~$\Sigma\setminusarrow N$ lying on both sides of~$\delta$ are special,
 \item a \textit{pile} is a maximal (by inclusion) sequence $\delta_1,\ldots,\delta_k$ of components of~$N$ such that $\delta_i$ and~$\delta_{i+1}$ bound a special connected component of~$\Sigma\setminusarrow N$ for each $i=1,\ldots,k-1$.
\end{itemize}

\begin{propos}\label{propos_bound_two_N}
 If $N\in\hCN(\Sigma,\beta^+,\beta^-)$ and\/ $\Xi$ is a special component of~$\Sigma\setminusarrow N$, then $\Xi$ is bounded by a pair of homologous components of~$N$.
\end{propos}

\begin{proof}
  Since $\Sigma$ has more than two boundary components, $\Xi$  cannot be bounded by two boundary components of~$\Sigma$.
  If $\Xi$ were bounded by a boundary component~$\eta$ of~$\Sigma$ and a component~$\delta$ of~$N$, then we would obtain a linear dependence
 $$
 [\delta]-[\eta]=0,
 $$
 which violates condition~(1) from Proposition~\ref{propos_drain_hN}. Hence this is impossible, and  the proposition follows.
\end{proof}

Proposition~\ref{propos_bound_two_N} allows us to obtain the following analogue of Proposition~\ref{propos_one_nonspec}.

\begin{propos}\label{propos_two_nonspec}
 If $N\in \hCN(\Sigma,\beta^+,\beta^-)$, then
 \begin{enumerate}
  \item the oriented multicurve~$N^{\out}$ is non-empty and belongs to~$\hCN(\Sigma,\beta^+,\beta^-)$,
  \item at least two of the components of~$\Sigma\setminusarrow N$ are non-special.
 \end{enumerate}
 Moreover, $N^{\out}\in\CN(\Sigma)$ if and only if $N\in\CN(\Sigma)$.
\end{propos}

\begin{proof}
 From Proposition~\ref{propos_bound_two_N} it follows that every pile in~$N$ contains an outer component. Hence $N^{\out}$ is non-empty and every component of~$N$ is homologous to a component of~$N^{\out}$. Since Proposition~\ref{propos_drain_hN} characterizes the oriented multicurves in~$\hCN(\Sigma,\beta^+,\beta^-)$ solely in terms of the homology classes of their components, we immediately get $N^{\out}\in\hCN(\Sigma,\beta^+,\beta^-)$. Similarly, Proposition~\ref{propos_drain} implies that $N^{\out}\in\CN(\Sigma)$ if and only if $N\in\CN(\Sigma)$.

 We now prove assertion~(2). By Proposition~\ref{propos_bound_two_N}, any component of~$\Sigma\setminusarrow N$ that contains a boundary component of~$\Sigma$ is non-special. Therefore $\Sigma\setminusarrow N$ has a non-special component. Moreover, to prove that $\Sigma\setminusarrow N$ has at least two non-special components it suffices to show that $N$ separates some pair of boundary components of~$\Sigma$ from each other. This is indeed the case, since $N$ contains  either a draining or a relatively draining elementary multicurve.
\end{proof}

The  role of the maximum submulticurve $M^{\max}\subseteq M$ in our situation will be played by the balanced submulticurve $N^{\bal}\subseteq N$.

We are now ready to define the functions
$$
\Phi_i\colon \hCN(\Sigma,\beta^+,\beta^-)\setminus \CN(\Sigma)\to\R,\qquad i=1,2,3,
$$
by analogy with the functions~$F_i$ given by~\eqref{eq_F1}--\eqref{eq_F3}.

Suppose that $N\in \hCN(\Sigma,\beta^+,\beta^-)\setminus \CN(\Sigma)$. Let $p$ be the number of piles in~$N^{\bal}$. Let $\Xi_1,\ldots,\Xi_s$ be all special components of~$\Sigma\setminusarrow N^{\bal}$.  We set
\begin{align*}
 \Phi_1(N)&=p,\\
 \Phi_2(N)&=\sum_{i=1}^se(\Xi_i),\\
 \Phi_3(N)&=-|N|,
\end{align*}
and then define the function~$\Phi$ by~\eqref{eq_Phi}.

For $N\in\hCN(\Sigma,\beta^+,\beta^-)$, we define the \textit{outer balanced submulticurve} of~$N$ by
$$
N^{\obal}=(N^{\bal})^{\out}.
$$
(We agree that $N^{\obal}=\varnothing$ whenever $N^{\bal}=\varnothing$.)
From Propositions~\ref{propos_bal_rbal} and~\ref{propos_two_nonspec} it follows that $N^{\obal}\in\hCN(\Sigma,\beta^+,\beta^-)\setminus \CN(\Sigma)$ whenever $N\in\hCN(\Sigma,\beta^+,\beta^-)\setminus \CN(\Sigma)$.

\begin{propos}\label{propos_order_explicit_Phi}
 Suppose that $N_1,N_2\in\hCN(\Sigma,\beta^+,\beta^-)$, $N_2\notin\CN(\Sigma)$, and $N_1\subsetneq N_2$. Then $\Phi(N_1)\ne \Phi(N_2)$. Moreover,
 \begin{enumerate}
  \item $\Phi(N_1)>\Phi(N_2)$ if $N_1^{\obal}=N_2^{\obal}$,
  \item $\Phi(N_1)<\Phi(N_2)$, otherwise.
 \end{enumerate}
 Thus $\Phi$ is a Morse function on~$\bigl(\Delta\bigl(\hCN(\Sigma,\beta^+,\beta^-)\bigr),\Delta(\CN(\Sigma))\bigr)$.
\end{propos}

\begin{proof}
 If $N_1\in\CN(\Sigma)$, then $\Phi(N_1)=0$, $\Phi(N_2)>0$, $N_1^{\obal}=\varnothing$, and $N_2^{\obal}\ne \varnothing$. Hence the assertion of the proposition holds.

 We now suppose that $N_1\notin\CN(\Sigma)$. From Definition~\ref{defin_bal_rbal} it follows that $N_1^{\bal}\subseteq N_2^{\bal}$. Further the proof is literally the same as the proof of the case $F_0(M_1)=F_0(M_2)$ in Proposition~\ref{propos_order_explicit}.
\end{proof}

\subsection{Descending links of vertices}
Now let $\Lk^{\downarrow\Phi}(N)$ denote the descending link of a vertex~$N$ in~$\Delta\bigl(\hCN(\Sigma,\beta^+,\beta^-)\bigr)$ for the function~$\Phi$.
In this subsection, we prove that the function~$\Phi$ satisfies the requirements of Proposition~\ref{propos_ind_step1}, that is, $\Lk^{\downarrow\Phi}(N)$ is $(e(\Sigma)/2-2)$-connected for every $N\in\hCN(\Sigma,\beta^+,\beta^-)\setminus\CN(\Sigma)$. (This is an analogue of Proposition~\ref{propos_link_B_conn} in our setting.)

We consider the decompositions~\eqref{eq_Lk} and~\eqref{eq_Lk_down}:
\begin{align*}
\Lk(N)&=\Delta(\CK_N)*\Delta(\CL_N),\\
\Lk^{\downarrow\Phi}(N)&=\Delta\bigl(\CK^{\downarrow\Phi}_N\bigr)*\Delta\bigl(\CL^{\downarrow\Phi}_N\bigr).
\end{align*}
Here
\begin{itemize}
\item $\CK_N$ is the subposet of~$\hCN(\Sigma,\beta^+,\beta^-)$ consisting of all multicurves~$K$ such that $K\subsetneq N$,
\item $\CL_N$ is the subposet of~$\hCN(\Sigma,\beta^+,\beta^-)$ consisting of all multicurves~$L$ such that $L\supsetneq N$,
\item $\CK_N^{\downarrow\Phi}$ and~$\CL_N^{\downarrow\Phi}$ are the subposets of~$\CK_N$ and $\CL_N$, respectively, consisting of all multicurves~$J$ with $\Phi(J)<\Phi(N)$.
\end{itemize}

The following lemma is deduced from  Propositions~\ref{propos_KN} and~\ref{propos_cone_dim} in just the same way as Lemma~\ref{lem_K_contr} was deduced from the fact that $\CK_M$ for~$M\in \CM$ is isomorphic to the poset of proper faces of~$P_M$.

\begin{lem}\label{lem_K_contr_Phi}
 Suppose that $N\in \hCN(\Sigma,\beta^+,\beta^-)\setminus\CN(\Sigma)$. If $N^{\obal}\ne N$, then $\Delta\bigl(\CK_N^{\downarrow\Phi}\bigr)$, and hence $\Lk^{\downarrow\Phi}(N)$, is contractible. If $N^{\obal}= N$, then $\Delta\bigl(\CK_N^{\downarrow\Phi}\bigr)$ is homeomorphic to the sphere~$S^{|\pi_0(\Sigma\setminus N)|-3}$.
\end{lem}

The next lemma is deduced from Propositions~\ref{propos_cut_cob_bal} and~\ref{propos_max_Phi} in just the same way as Lemma~\ref{lem_omax} was from Propositions~\ref{propos_cut_bal} and~\ref{propos_max}.

\begin{lem}\label{lem_omax_Phi}
 Let $N\in\hCN(\Sigma,\beta^+,\beta^-)$ be an oriented multicurve such that $N^{\obal}=N$. Let  $\Xi_1,\ldots,\Xi_s$ be the special components of~$\Sigma\setminusarrow N$, and $\CT_1,\ldots\CT_t$  the non-special components of\/~$\Sigma\setminusarrow N$. Let $K$ be a non-empty oriented multicurve on $\Sigma$ such that $K$ is disjoint from~$N$ and no component of~$K$ is isotopic to a component of~$N$ or a boundary component of~$\Sigma$. Then the following assertions are equivalent:
 \begin{enumerate}
  \item $N\cup K\in\hCN(\Sigma,\beta^+,\beta^-)$ and $(N\cup K)^{\obal}=N$,
  \item the following conditions hold:
  \begin{enumerate}
   \item for each $i=1,\ldots,s$, either $K|_{\Xi_i}=\varnothing$ or $K|_{\Xi_i}\in\CS(\Xi_i)$,
   \item for each $i=1,\ldots,t$, either $K|_{\CT_i}=\varnothing$ or $K|_{\CT_i}\in\CN(\CT_i)$.
  \end{enumerate}
 \end{enumerate}
\end{lem}

\begin{cor}\label{cor_obal}
 Let $N$, $\Xi_1,\ldots,\Xi_s$, $\CT_1,\ldots\CT_t$ be as in Lemma~\ref{lem_omax_Phi}. Then
 $$
 \CL_N^{\downarrow\Phi}=\CS(\Xi_1)\diamond\cdots \diamond\CS(\Xi_s)\diamond\CN(\CT_1)\diamond\cdots \diamond\CN(\CT_t).
 $$
 Hence we have a homeomorphism
\begin{equation*}
\Lk^{\downarrow\Phi}(N)
\approx S^{s+t-3}*\CC_{\spl}(\Xi_1)*\cdots *\CC_{\spl}(\Xi_s)*\D(\CT_1)*\cdots *\D(\CT_t).
\end{equation*}
\end{cor}

\begin{proof}[Proof of Proposition~\ref{propos_ind_step1}]
 If $N^{\obal}\ne N$, then $\Lk^{\downarrow\Phi}(N)$ is contractible by Lemma~\ref{lem_K_contr_Phi}. Assume that $N^{\obal}= N$.  By Corollary~\ref{cor_split_2}, every complex~$\CC_{\spl}(\Xi_i)$ is $(e(\Xi_i)/2-3)$-connected. By the assertion of  Proposition~\ref{propos_D_conn} for~$\CT_i$ (which we assume inductively), every complex~$\D(\CT_i)$ is $(e(\CT_i)/2-2)$-connected. Therefore, by Corollary~\ref{cor_obal} and Proposition~\ref{propos_join_conn}, the complex~$\Lk^{\downarrow\Phi}(N)$ is $q$-connected with
\begin{align*}
q&=s+t-4+\sum_{i=1}^s\left(\frac{e(\Xi_i)}{2}-1\right)+\sum_{i=1}^t\frac{e(\CT_i)}{2}\\
{}&=\frac{e(\Sigma)}2+t-4\ge \frac{e(\Sigma)}2-2,
\end{align*}
where the last inequality holds by Proposition~\ref{propos_two_nonspec}.
\end{proof}

\section{Morse function on $\bigl(\Delta\bigl(\hCN(\Sigma,\beta^+,\beta^-)\bigr),\Delta\bigl(\tCN(\Sigma,\beta^+,\beta^-)\bigr)\bigr)$}\label{section_Psi}

The aim of the present section is to prove the following proposition.

\begin{propos}\label{propos_ind_step2}
 Let $\Sigma$ be a balanced cobordism with $|B_+(\Sigma)|=|B_-(\Sigma)|=r+1$, where $r\ge 2$, with two distinguished boundary components~$\beta^+\in B_+(\Sigma)$ and~$\beta^-\in B_-(\Sigma)$. Assume inductively that the assertion of Proposition~\ref{propos_D_conn} holds for all balanced cobordisms~$\Theta$ with $e(\Theta)<e(\Sigma)$ and $|B_+(\Theta)|=|B_-(\Theta)|\ge 2$. Then there exists a Morse function on
 $$\bigl(\Delta\bigl(\hCN(\Sigma,\beta^+,\beta^-)\bigr),\Delta\bigl(\tCN(\Sigma,\beta^+,\beta^-)\bigr)\bigr)$$
 such that the descending links of all vertices in $\hCN(\Sigma,\beta^+,\beta^-)\setminus\tCN(\Sigma,\beta^+,\beta^-)$ are $(e(\Sigma)/2-3)$-connected.
\end{propos}

\subsection{Morse function~$\Psi$}

Let us introduce analogues of all objects from Sections~\ref{section_F} and~\ref{section_Phi} for the pair of posets $\bigl(\hCN(\Sigma,\beta^+,\beta^-),\tCN(\Sigma,\beta^+,\beta^-)\bigr)$, and then use them to construct a Morse function $$\Psi\colon \hCN(\Sigma,\beta^+,\beta^-)\to\R,$$ which will serve as an analogue of the functions~$F$ and~$\Phi$.

We again fix a small $\varepsilon>0$. If $N\in\tCN(\Sigma,\beta^+,\beta^-)$, then we set $\Psi(N)=0$. The restriction of~$\Psi$ to $\hCN(\Sigma,\beta^+,\beta^-)\setminus\tCN(\Sigma,\beta^+,\beta^-)$ is given by
\begin{equation}\label{eq_Psi}
\Psi=1+\varepsilon \Psi_1+\varepsilon^2\Psi_2+\varepsilon^3\Psi_3,
\end{equation}
where the functions $\Psi_1,\Psi_2,\Psi_3$ will be defined below.

\begin{propos}
 Suppose that $N\in \hCN(\Sigma,\beta^+,\beta^-)\setminus\CN(\Sigma,\beta^+,\beta^-)$. Then $\beta^+$ and~$\beta^-$ lie in different connected components of~$\Sigma\setminusarrow N$.
\end{propos}

\begin{proof}
 If $E$ is an elementary multicurve that does not separate~$\beta^+$ from~$\beta^-$, then the properties of being draining and relatively draining  are equivalent for~$E$. Consequently, if an oriented multicurve $N\in \hCN(\Sigma,\beta^+,\beta^-)$ does not separate~$\beta^+$ from~$\beta^-$, then all its elementary submulticurves are simultaneously draining and relatively draining, and therefore $N\in \CN(\Sigma,\beta^+,\beta^-)$.
\end{proof}

Consider an oriented multicurve $N\in\hCN(\Sigma,\beta^+,\beta^-)\setminus \CN(\Sigma,\beta^+,\beta^-)$, and let~$R^+$ and~$R^-$ be the connected components of~$\Sigma\setminusarrow N$ containing the curves~$\beta^+$ and~$\beta^-$, respectively. Recall that by Proposition~\ref{propos_bound_two_N}, every connected component of~$\Sigma\setminusarrow N$ containing a boundary component of~$\Sigma$ (in particular, each of~$R^{\pm}$) has at least three boundary components.

A connected component~$\Xi$ of~$\Sigma\setminusarrow N$ is called \textit{relatively special} if the number of its boundary components becomes two after filling~$\beta^+$ and~$\beta^-$ with discs. In other words, a component~$\Xi\ne R^{\pm}$ is relatively special if and only if it is special, and a component~$R^{\sigma}$, with $\sigma\in\{+,-\}$, is relatively special if and only if it has exactly three boundary components. All other components of~$\Sigma\setminusarrow N$ are called \textit{relatively non-special}.

A component $\delta$ of~$N$ is called \textit{relatively inner} if the components of~$\Sigma\setminusarrow N$ lying on both sides of~$\delta$ are relatively special, and \textit{relatively outer}, otherwise. Let $N^{\rout}$ denote the submulticurve of~$N$ consisting of all relatively outer components.

A \textit{relative pile} is a maximal (by inclusion) sequence $\delta_1,\ldots,\delta_k$ of components of~$N$ such that $\delta_i$ and~$\delta_{i+1}$ (possibly, together with~$\beta^{\pm}$) bound a relatively special connected component of~$\Sigma\setminusarrow N$ for each $i=1,\ldots,k-1$.

We need the following analogue of Propositions~\ref{propos_one_nonspec} and~\ref{propos_two_nonspec}.

\begin{propos}\label{propos_rout}
 If $N\in \hCN(\Sigma,\beta^+,\beta^-)\setminus\CN(\Sigma,\beta^+,\beta^-)$, then
 \begin{enumerate}
  \item every relative pile in~$N$ contains a relatively outer component,
  \item the oriented multicurve~$N^{\rout}$ is non-empty and belongs to $$\hCN(\Sigma,\beta^+,\beta^-)\setminus\CN(\Sigma,\beta^+,\beta^-).$$
 \end{enumerate}
 If, moreover, $N\notin\tCN(\Sigma,\beta^+,\beta^-)$, then $N^{\rout}\notin\tCN(\Sigma,\beta^+,\beta^-)$ either.
\end{propos}

\begin{proof}
 Let us prove assertion~(1).
 Let $\delta_1,\ldots,\delta_k$ form a relative pile. Note that the relatively special component bounded by $\delta_i$ and~$\delta_{i+1}$ (possibly, together with~$\beta^{\pm}$) can lie neither to the left of both $\delta_i$ and~$\delta_{i+1}$ simultaneously, nor to the right of both~$\delta_i$ and~$\delta_{i+1}$ simultaneously. Indeed, if this happened, then the relation between~$[\delta_i]$ and~$[\delta_{i+1}]$ (possibly, together with~$[\beta^{\pm}]$) corresponding to this relatively special component would violate condition~(1) in Proposition~\ref{propos_drain_hN}.
 Therefore this relatively special component always lies to the left of one of the two curves~$\delta_i$ and~$\delta_{i+1}$ and to the right of the other. Reversing the numbering of $\delta_1,\ldots,\delta_k$, we  may assume that the relatively special component bounded by $\delta_i$ and~$\delta_{i+1}$ (possibly, together with~$\beta^{\pm}$) lies to the left of~$\delta_i$ and to the right of~$\delta_{i+1}$.

 Unlike the non-relative case, it may happen that the component of~$\Sigma\setminusarrow N$ lying to the right of~$\delta_1$ is relatively special. However, this occurs only if this component is~$R^+$ and it has exactly three boundary components: $\delta_1$, $\beta^+$, and~$\gamma_i^+$ for some~$i$. (Note that if the boundary component of~$R^+$  different from~$\delta_1$ and~$\beta^+$ were a component of~$N$, then that component would belong to the same pile, and $\delta_1$ would not be the first curve in the pile.) Similarly, if the component of~$\Sigma\setminusarrow N$ lying to the left of~$\delta_k$ is relatively special, then this component is~$R^-$ and it has exactly three boundary components: $\delta_k$, $\beta^-$, and~$\gamma_j^-$ for some~$j$. Consequently, if both $\delta_1$ and~$\delta_k$ were relatively inner, then the surface~$\Sigma$ would have only four boundary components $\beta^+$, $\gamma_i^+$, $\beta^-$, and~$\gamma_j^-$, which is impossible because we have assumed that $|B_+(\Sigma)|=|B_-(\Sigma)|=r+1\ge 3$. Thus at least one of~$\delta_1$ and~$\delta_k$ is relatively outer.

Let us prove assertion~(2). An elementary submulticurve~$E$ of~$N$ contains at most one curve from every relative pile. Moreover, the property of being elementary will not violate if we replace any component of~$E$ by another component from the same pile.
Since every relative pile contains a relatively outer component, it follows that $N^{\rout}$ is the union of all elementary submulticurves of~$N$ that are contained in~$N^{\rout}$. Consequently, $N^{\rout}\in\hCN(\Sigma,\beta^+,\beta^-)$. Further, if $E$ is a relatively draining elementary submulticurve of~$N$, then the property of being relatively draining will not violate if we replace any component of~$E$ by another component from the same pile. Since $N\notin\CN(\Sigma,\beta^+,\beta^-)$, it follows that $N$ contains an elementary submulticurve that is not relatively draining. Consequently, $N^{\rout}$ also contains an elementary submulticurve that is not relatively draining. Therefore $N^{\rout}\notin\CN(\Sigma,\beta^+,\beta^-)$.

Let us now prove the ``moreover'' part of the proposition. Suppose, to the contrary, that $N^{\rout}\in\tCN(\Sigma,\beta^+,\beta^-)$. Assume that $N^{\rout}$ contains a component $\alpha^-\in\fA_-$. Then the connected component of~$\Sigma\setminusarrow N$ lying to the left of~$\alpha^-$ is~$R^-$, and it is bounded by $\alpha^-$, $\beta^-$, and some~$\gamma_i^-$; hence it is a relatively special connected component of~$\Sigma\setminusarrow N$. Since $\alpha^-$ is a relatively outer component of~$N$, we obtain that the connected component of~$\Sigma\setminusarrow N$ lying to the right of~$\alpha^-$ is relatively non-special. Thus $\alpha^-$ forms a one-component relative pile of~$N$. Similarly, if $N^{\rout}$ contains a component $\alpha^+\in\fA_+$, then $\alpha^+$ also forms a one-component relative pile of~$N$.

 Now  let $L\subseteq N$ be the submulticurve consisting of all components of~$N$, except possibly~$\alpha^{\pm}$ (if they exist). Then $L$ is the union of all elementary submulticurves of~$N$, except for the one-component multicurves~$\alpha^+$ and~$\alpha^-$. Therefore $L\in\hCN(\Sigma,\beta^+,\beta^-)\cup\{\varnothing\}$. If $L$ were empty or were contained in~$\CN(\Sigma,\beta^+,\beta^-)$, then we would obtain that $N\in\tCN(\Sigma,\beta^+,\beta^-)$, which contradicts the assumption made. Consequently, $L\in\hCN(\Sigma,\beta^+,\beta^-)\setminus\CN(\Sigma,\beta^+,\beta^-)$. Since $\alpha^{\pm}$ (if they exist) form one-component relative piles of~$N$, it follows that $L^{\rout}$ is the submulticurve obtained from~$N^{\rout}$ by removing~$\alpha^{\pm}$. By the definition of the poset $\tCN(\Sigma,\beta^+,\beta^-)$, we obtained that $L^{\rout}\in \CN(\Sigma,\beta^+,\beta^-)$, which have already been proved to be impossible.
\end{proof}

The functions
$$
\Psi_i\colon \hCN(\Sigma,\beta^+,\beta^-)\setminus \tCN(\Sigma,\beta^+,\beta^-)\to\R,\qquad i=1,2,3,
$$
are defined analogously to the functions~$\Phi_i$ from the previous section. Namely, let $p$ be the number of relative piles in~$N^{\rbal}$, and let $\Xi_1,\ldots,\Xi_s$ be all relatively special components of~$\Sigma\setminusarrow N^{\rbal}$.  Then we set
\begin{align*}
 \Psi_1(N)&=p,\\
 \Psi_2(N)&=\sum_{i=1}^se(\Xi_i),\\
 \Psi_3(N)&=-|N|,
\end{align*}
and then define the function~$\Psi$ by~\eqref{eq_Psi}.

Further, we set
$$
N^{\robal}=(N^{\rbal})^{\rout},
$$
and agree that $N^{\robal}=\varnothing$ whenever $N^{\rbal}=\varnothing$.
From Propositions~\ref{propos_bal_rbal} and~\ref{propos_rout} it follows that $$N^{\robal}\in\hCN(\Sigma,\beta^+,\beta^-)\setminus \tCN(\Sigma,\beta^+,\beta^-)$$ whenever $$N\in\hCN(\Sigma,\beta^+,\beta^-)\setminus \tCN(\Sigma,\beta^+,\beta^-).$$

\begin{propos}\label{propos_order_explicit_Psi}
 Suppose that $N_1,N_2\in\hCN(\Sigma,\beta^+,\beta^-)$, $N_2\notin \tCN(\Sigma,\beta^+,\beta^-)$, and $N_1\subsetneq N_2$. Then $\Psi(N_1)\ne \Psi(N_2)$. Moreover,
 \begin{enumerate}
  \item $\Psi(N_1)>\Psi(N_2)$ if $N_1^{\robal}=N_2^{\robal}$,
  \item $\Psi(N_1)<\Psi(N_2)$, otherwise.
 \end{enumerate}
 Thus $\Psi$ is a Morse function on $\bigl(\Delta\bigl(\hCN(\Sigma,\beta^+,\beta^-)\bigr),\Delta\bigl(\tCN(\Sigma,\beta^+,\beta^-)\bigr)\bigr)$.
\end{propos}

\begin{proof}
 If $N_1\in\tCN(\Sigma,\beta^+,\beta^-)$, then $\Psi(N_1)=0$, $\Psi(N_2)>0$, $N_1^{\robal}\in\tCN(\Sigma,\beta^+,\beta^-)\cup\{\varnothing\}$, and $N_2^{\robal}\notin\tCN(\Sigma,\beta^+,\beta^-)\cup\{\varnothing\}$. Hence the assertion of the proposition holds. The case $N_1\notin\tCN(\Sigma,\beta^+,\beta^-)$ is considered exactly in the same way as the corresponding cases in the proofs of Propositions~\ref{propos_order_explicit} and~\ref{propos_order_explicit_Phi}.
\end{proof}

\subsection{Descending links of vertices} Now let $\Lk^{\downarrow\Psi}(N)$ denote the descending link of a vertex~$N$ in~$\Delta\bigl(\hCN(\Sigma,\beta^+,\beta^-)\bigr)$ for the function~$\Psi$. In this subsection, we prove that the function~$\Psi$ satisfies the requirements of Proposition~\ref{propos_ind_step2}, that is, $\Lk^{\downarrow\Psi}(N)$ is $(e(\Sigma)/2-3)$-connected for every $N\in\hCN(\Sigma,\beta^+,\beta^-)\setminus\tCN(\Sigma,\beta^+,\beta^-)$.

We have,
\begin{equation}
\Lk^{\downarrow\Psi}(N)=\Delta\bigl(\CK^{\downarrow\Psi}_N\bigr)*\Delta\bigl(\CL^{\downarrow\Psi}_N\bigr),\label{eq_Lk_KMLM_Psi}
\end{equation}
where $\CK_N$ and~$\CL_N$ are as in the previous section, and $\CK_N^{\downarrow\Psi}$ and~$\CL_N^{\downarrow\Psi}$ are the subposets of~$\CK_N$ and $\CL_N$, respectively, consisting of all multicurves~$J$ with $\Psi(J)<\Psi(N)$.

The following lemma is proved exactly as Lemma~\ref{lem_K_contr_Phi}.

\begin{lem}\label{lem_K_contr_Psi}
 Suppose that $N\in \hCN(\Sigma,\beta^+,\beta^-)\setminus\tCN(\Sigma,\beta^+,\beta^-)$. If $N^{\robal}\ne N$, then $\Delta\bigl(\CK_N^{\downarrow\Psi}\bigr)$, and hence $\Lk^{\downarrow\Psi}(N)$, is contractible. If $N^{\robal}= N$, then $\Delta\bigl(\CK_N^{\downarrow\Psi}\bigr)$ is homeomorphic to the sphere~$S^{|\pi_0(\Sigma\setminus N)|-3}$.
\end{lem}

The next lemma is deduced from Propositions~\ref{propos_cut_cob_bal} and~\ref{propos_max_Psi} in just the same way as Lemma~\ref{lem_omax} was from Propositions~\ref{propos_cut_bal} and~\ref{propos_max}   and Lemma~\ref{lem_omax_Phi} was from Propositions~\ref{propos_cut_cob_bal} and~\ref{propos_max_Phi}.

\begin{lem}\label{lem_omax_Psi}
 Let $N\in\hCN(\Sigma,\beta^+,\beta^-)\setminus\tCN(\Sigma,\beta^+,\beta^-)$ be an oriented multicurve such that $N^{\robal}=N$. Let $R^+$ and~$R^-$ be the connected components of~$\Sigma\setminusarrow N$ containing~$\beta^+$ and~$\beta^-$, respectively, let\/ $\Xi_1,\ldots,\Xi_s$ be the special components of~$\Sigma\setminusarrow N$ different from~$R^{\pm}$, and let $\CT_1,\ldots\CT_t$ be the non-special components of~$\Sigma\setminusarrow N$ different from~$R^{\pm}$. Let $K$ be a non-empty oriented multicurve on $\Sigma$ such that $K$ is disjoint from~$N$ and no component of~$K$ is isotopic to a component of~$N$ or a boundary component of~$\Sigma$. Then the following assertions are equivalent:
 \begin{enumerate}
  \item $N\cup K\in\hCN(\Sigma,\beta^+,\beta^-)$ and $(N\cup K)^{\robal}=N$;
  \item the following conditions hold:
  \begin{enumerate}
   \item for each $i=1,\ldots,s$, either $K|_{\Xi_i}=\varnothing$ or $K|_{\Xi_i}\in\CS(\Xi_i)$;
   \item for each $i=1,\ldots,t$, either $K|_{\CT_i}=\varnothing$ or $K|_{\CT_i}\in\CN(\CT_i)$;
   \item for $\sigma\in\{+,-\}$, if $R^{\sigma}$ is relatively special, then either $K|_{R^{\sigma}}=\varnothing$ or $K|_{R^{\sigma}}\in\CS(R^{\sigma})$, and if $R^{\sigma}$ is relatively non-special, then either $K|_{R^{\sigma}}=\varnothing$ or $K|_{R^{\sigma}}\in\CN(R^{\sigma},\beta^{\sigma})$.
  \end{enumerate}
 \end{enumerate}
\end{lem}

\begin{cor}\label{cor_robal}
 Let $N$, $R^{\pm}$,  $\Xi_1,\ldots,\Xi_s$, $\CT_1,\ldots\CT_t$ be as in Lemma~\ref{lem_omax_Psi}. Then
 $$
 \CL_N^{\downarrow\Psi}=\CS(\Xi_1)\diamond\cdots \diamond\CS(\Xi_s)\diamond\CN(\CT_1)\diamond\cdots \diamond\CN(\CT_t)\diamond\CQ^+\diamond\CQ^-,
 $$
 where $\CQ^{\sigma}=\CS(R^{\sigma})$ if $R^{\sigma}$ is relatively special and $\CQ^{\sigma}=\CN(R^{\sigma},\beta^{\sigma})$ if $R^{\sigma}$ is relatively non-special.
 Hence we have a homeomorphism
\begin{equation*}
\Lk^{\downarrow\Psi}(N)
\approx S^{s+t-1}*\CC_{\spl}(\Xi_1)*\cdots *\CC_{\spl}(\Xi_s)*\D(\CT_1)*\cdots *\D(\CT_t)*\Delta(\CQ^+)*\Delta(\CQ^-).
\end{equation*}
\end{cor}

\begin{proof}[Proof of Proposition~\ref{propos_ind_step2}]
 If $N^{\robal}\ne N$, then $\Lk^{\downarrow\Psi}(N)$ is contractible by Lemma~\ref{lem_K_contr_Psi}. Assume that $N^{\robal}= N$.  By Corollary~\ref{cor_split_2}, every complex~$\CC_{\spl}(\Xi_i)$ is $(e(\Xi_i)/2-3)$-connected. By the assertion of  Proposition~\ref{propos_D_conn} for~$\CT_i$ (which we assume inductively), every complex~$\D(\CT_i)$ is $(e(\CT_i)/2-2)$-connected.

 If $R^{\sigma}$ is relatively special, i.e., has three boundary components, then, by Corollary~\ref{cor_split_3}, the complex $\Delta(\CQ^{\sigma})\approx \CC_{\spl}(R^{\sigma})$ is $c_{\sigma}$-connected with
 $$
 c_{\sigma}=\frac{e(R^{\sigma})}2-\frac52
 $$

 If $R^{\sigma}$ is relatively non-special, i.e., has at least five boundary components, then, by Proposition~\ref{propos_he}, the complex $\Delta(\CQ^{\sigma})=\Delta\bigl(\CN(R^{\sigma},\beta^{\sigma})\bigr)$ is homotopy equivalent to~$\D\left(R^{\sigma}_{\beta^{\sigma}}\right)$, where $R^{\sigma}_{\beta^{\sigma}}$ is obtained from~$R^{\sigma}$ by filling~$\beta^{\sigma}$ with a disc. By the assertion of  Proposition~\ref{propos_D_conn} for~$R^{\sigma}_{\beta^{\sigma}}$ (which we assume inductively), this complex is again $c_{\sigma}$-connected with
 $$
 c_{\sigma}=\frac{e\left(R^{\sigma}_{\beta^{\sigma}}\right)}2-2=\frac{e(R^{\sigma})}2-\frac52
 $$

 Therefore, by Corollary~\ref{cor_robal} and Proposition~\ref{propos_join_conn}, the complex~$\Lk^{\downarrow\Psi}(N)$ is $q$-connected with
\begin{align*}
q&=s+t-2+\sum_{i=1}^s\left(\frac{e(\Xi_i)}{2}-1\right)+\sum_{i=1}^t\frac{e(\CT_i)}{2}+
\left(\frac{e(R^+)}2-\frac12\right)+\left(\frac{e(R^-)}2-\frac12\right)\\
{}&=\frac{e(\Sigma)}2+t-3\ge \frac{e(\Sigma)}2-3,
\end{align*}
as required.
\end{proof}

\section{Proof of Proposition~\ref{propos_D_conn}}\label{section_proof_main_prop}

The proof is by induction on $e(\Sigma)$.
\smallskip

\textsl{Base case.} If $|B_+(\Sigma)|=|B_-(\Sigma)|=2$, then $\CN(\Sigma)=\CS(\Sigma)$, and hence $\D(\Sigma)\approx \CC_{\spl}(\Sigma)$. By Proposition~\ref{propos_splitting}, the complex~$\CC_{\spl}(\Sigma)$ is $g(\Sigma)$-spherical, and therefore $(g(\Sigma)-1)$-connected. Since $e(\Sigma)=2g(\Sigma)+2$, this gives exactly the required assertion.
\smallskip

\textsl{Induction step.} Assume that the assertion of Proposition~\ref{propos_D_conn} holds for all cobordisms~$\Theta$ with $|B_+(\Theta)|=|B_-(\Theta)|\ge 2$ and $e(\Theta)<e(\Sigma)$; let us prove the assertion for~$\Sigma$. If $|B_{\pm}(\Sigma)|=2$, then the assertion holds by the base case. Hence we may assume that $|B_{\pm}(\Sigma)|\ge 3$. Choose a distinguished component $\beta^+$ of~$B_+(\Sigma)$ and a distinguished component $\beta^-$ of~$B_-(\Sigma)$, and consider the posets~$\CN(\Sigma)$, $\tCN(\Sigma,\beta^+,\beta^-)$, and $\hCN(\Sigma,\beta^+,\beta^-)$ constructed in Section~\ref{section_drain}. Let $\Sigma_{\beta^+,\beta^-}$ be the surface~$\Sigma$ with the boundary components~$\beta^+$ and~$\beta^-$ filled in with discs. Since $e(\Sigma_{\beta^+,\beta^-})=e(\Sigma)-2$, the induction hypothesis implies that the complex $\Delta(\CN(\Sigma_{\beta^+,\beta^-}))\approx \D(\Sigma_{\beta^+,\beta^-})$ is $(e(\Sigma)/2-3)$-connected. By Proposition~\ref{propos_tN_he2}, we obtain that the complex $\Delta\bigl(\tCN(\Sigma,\beta^+,\beta^-)\bigr)$ is  $(e(\Sigma)/2-2)$-connected. From  Proposition~\ref{propos_ind_step2} and part~(1) of Proposition~\ref{propos_MF_k} it follows that the complex $\Delta\bigl(\hCN(\Sigma,\beta^+,\beta^-)\bigr)$ is also $(e(\Sigma)/2-2)$-connected. Further, from Proposition~\ref{propos_ind_step1}, and part~(2) of Proposition~\ref{propos_MF_k} it follows that the complex $\Delta(\CN(\Sigma))\approx \D(\Sigma)$ is  $(e(\Sigma)/2-2)$-connected as well. This completes the proof of Proposition~\ref{propos_D_conn}.

\end{document}

%% file: fig_split.tex
\begin{tikzpicture}[scale=.7,
        mid arrow/.style={
            postaction={
                decorate,
                decoration={
                    markings,
                    mark=at position 0.55 with {
                        \arrow[#1]{stealth}
                    }
                }
            }
        },
        mid arrow/.default=black,
    ]

\small
\tikzset{every path/.append style={line width=.2mm}}
\tikzset{my dash/.style={dash pattern=on 2pt off 1.5pt}}


\draw[blue, my dash] (-3.26,1.5) .. controls (-3.3,1.8) and (3.3,1.8) .. (3.26,1.5);
\draw[blue, my dash] (-3.8,3) .. controls (-3.84,3.3) and (3.84,3.3) .. (3.8,3);
\draw[blue, my dash] (-4.57,5) .. controls (-4.61,5.3) and (4.61,5.3) .. (4.57,5);

\begin{scope}[xshift=-2cm]
\draw [my dash] (-1,0) .. controls (-1,.15) and (-.5,.3) .. (0,.3) .. controls (.5,.3) and (1,.15) .. (1,0);
\draw [thick,mid arrow] (-1,0) .. controls (-1,-.15) and (-.5,-.3) .. (0,-.3) .. controls (.5,-.3) and (1,-.15) .. (1,0);
\end{scope}

\begin{scope}[xshift=2cm]
\draw [my dash] (-1,0) .. controls (-1,.15) and (-.5,.3) .. (0,.3) .. controls (.5,.3) and (1,.15) .. (1,0);
\draw [thick,mid arrow] (-1,0) .. controls (-1,-.15) and (-.5,-.3) .. (0,-.3) .. controls (.5,-.3) and (1,-.15) .. (1,0);
\end{scope}

\begin{scope}[yshift=7cm]
\begin{scope}
\draw [thick] (-1,0) .. controls (-1,.15) and (-.5,.3) .. (0,.3) .. controls (.5,.3) and (1,.15) .. (1,0);
\draw [thick,mid arrow] (-1,0) .. controls (-1,-.15) and (-.5,-.3) .. (0,-.3) .. controls (.5,-.3) and (1,-.15) .. (1,0);
\end{scope}

\begin{scope}[xshift=4cm]
\draw [thick] (-1,0) .. controls (-1,.15) and (-.5,.3) .. (0,.3) .. controls (.5,.3) and (1,.15) .. (1,0);
\draw [thick,mid arrow] (-1,0) .. controls (-1,-.15) and (-.5,-.3) .. (0,-.3) .. controls (.5,-.3) and (1,-.15) .. (1,0);
\end{scope}

\begin{scope}[xshift=-4cm]
\draw [thick] (-1,0) .. controls (-1,.15) and (-.5,.3) .. (0,.3) .. controls (.5,.3) and (1,.15) .. (1,0);
\draw [thick,mid arrow] (-1,0) .. controls (-1,-.15) and (-.5,-.3) .. (0,-.3) .. controls (.5,-.3) and (1,-.15) .. (1,0);
\end{scope}

\begin{scope}[xshift=2cm]
\draw[thick] (-1,0) .. controls (-1,-.3) and (-.5,-.5) .. (0,-.5) .. controls (.5,-.5) and (1,-.3) .. (1,0);
\end{scope}

\begin{scope}[xshift=-2cm]
\draw[thick] (-1,0) .. controls (-1,-.3) and (-.5,-.5) .. (0,-.5) .. controls (.5,-.5) and (1,-.3) .. (1,0);
\end{scope}
\end{scope}

\draw[thick](-5,7) .. controls (-5,5) and (-3,2) .. (-3,0);
\draw[thick](5,7) .. controls (5,5) and (3,2) .. (3,0);
\draw[thick] (-1,0) .. controls (-1,.3) and (-.5,.5) .. (0,.5) .. controls (.5,.5) and (1,.3) .. (1,0);

\begin{scope}[yshift=2.2cm]
 \draw[thick] (-.5,.2) .. controls (-.3,-.3) and (.3,-.3) .. (.5,.2);
 \draw[thick] (-.37,0) .. controls (-.2,.3) and (.2,.3) .. (.37,0);
\end{scope}

\begin{scope}[yshift=5.8cm]
 \draw[thick] (-.5,.2) .. controls (-.3,-.3) and (.3,-.3) .. (.5,.2);
 \draw[thick] (-.37,0) .. controls (-.2,.3) and (.2,.3) .. (.37,0);
\end{scope}

\draw[blue, thick] (-3.26,1.5) .. controls (-3.2,1.2) and (3.2,1.2) .. (3.26,1.5) node [right] {$\gamma_1$};

\draw[blue, thick] (-3.8,3) .. controls (-3.74,2.7) and (3.74,2.7) .. (3.8,3) node [right] {$\gamma_2$};

\fill[blue] (0,4) circle (1pt);
\fill[blue] (0,3.8) circle (1pt);
\fill[blue] (0,4.2) circle (1pt);

\draw[blue, thick] (-4.57,5) .. controls (-4.51,4.7) and (4.51,4.7) .. (4.57,5) node [right] {$\gamma_m$};

\begin{scope}[xshift=1.5cm,yshift=3.9cm]
 \draw[thick] (-.5,.2) .. controls (-.3,-.3) and (.3,-.3) .. (.5,.2);
 \draw[thick] (-.37,0) .. controls (-.2,.3) and (.2,.3) .. (.37,0);
\end{scope}

\begin{scope}[xshift=-1.5cm,yshift=3.9cm]
 \draw[thick] (-.5,.2) .. controls (-.3,-.3) and (.3,-.3) .. (.5,.2);
 \draw[thick] (-.37,0) .. controls (-.2,.3) and (.2,.3) .. (.37,0);
\end{scope}

\draw [thin] (-3,-.6)--(-3,-.8)--(3,-.8) node [below,pos=.5] {$B_+(\Sigma)$}--(3,-.6);
\draw [thin] (-5,7.6)--(-5,7.8)--(5,7.8) node [above,pos=.5] {$B_-(\Sigma)$}--(5,7.6);

\end{tikzpicture}

%% file: fig_elem.tex
\begin{tikzpicture}[scale=.7,
        mid arrow/.style={
            postaction={
                decorate,
                decoration={
                    markings,
                    mark=at position 0.55 with {
                        \arrow[#1]{stealth}
                    }
                }
            }
        }
    ]

\small
\tikzset{every path/.append style={line width=.2mm}}
\tikzset{my dash/.style={dash pattern=on 2pt off 1.5pt}}


\draw [blue,my dash] (-3.4,.4) .. controls (-3.1,.7) and (-.5,1.9) .. (-.2,1.87);
\draw [blue,my dash] (3.4,3.6) .. controls (3.1,3.7) and (.5,2.5) .. (.12,2.2);

\begin{scope}[xshift=-2cm]
\draw [my dash] (-1,0) .. controls (-1,.15) and (-.5,.3) .. (0,.3) .. controls (.5,.3) and (1,.15) .. (1,0);
\draw [thick,mid arrow] (-1,0) .. controls (-1,-.15) and (-.5,-.3) .. (0,-.3) .. controls (.5,-.3) and (1,-.15) .. (1,0);
\end{scope}

\begin{scope}[xshift=2cm]
\draw [my dash] (-1,0) .. controls (-1,.15) and (-.5,.3) .. (0,.3) .. controls (.5,.3) and (1,.15) .. (1,0);
\draw [thick,mid arrow] (-1,0) .. controls (-1,-.15) and (-.5,-.3) .. (0,-.3) .. controls (.5,-.3) and (1,-.15) .. (1,0);
\end{scope}

\begin{scope}[xshift=-6cm]
\draw [my dash] (-1,0) .. controls (-1,.15) and (-.5,.3) .. (0,.3) .. controls (.5,.3) and (1,.15) .. (1,0);
\draw [thick,mid arrow] (-1,0) .. controls (-1,-.15) and (-.5,-.3) .. (0,-.3) .. controls (.5,-.3) and (1,-.15) .. (1,0);
\end{scope}

\begin{scope}[xshift=6cm]
\draw [my dash] (-1,0) .. controls (-1,.15) and (-.5,.3) .. (0,.3) .. controls (.5,.3) and (1,.15) .. (1,0);
\draw [thick,mid arrow] (-1,0) .. controls (-1,-.15) and (-.5,-.3) .. (0,-.3) .. controls (.5,-.3) and (1,-.15) .. (1,0);
\end{scope}

\begin{scope}[yshift=4cm]
\begin{scope}[xshift=2cm]
\draw [thick] (-1,0) .. controls (-1,.15) and (-.5,.3) .. (0,.3) .. controls (.5,.3) and (1,.15) .. (1,0);
\draw [thick,mid arrow] (-1,0) .. controls (-1,-.15) and (-.5,-.3) .. (0,-.3) .. controls (.5,-.3) and (1,-.15) .. (1,0);
\end{scope}

\begin{scope}[xshift=-2cm]
\draw [thick] (-1,0) .. controls (-1,.15) and (-.5,.3) .. (0,.3) .. controls (.5,.3) and (1,.15) .. (1,0);
\draw [thick,mid arrow] (-1,0) .. controls (-1,-.15) and (-.5,-.3) .. (0,-.3) .. controls (.5,-.3) and (1,-.15) .. (1,0);
\end{scope}

\begin{scope}[xshift=-6cm]
\draw [thick] (-1,0) .. controls (-1,.15) and (-.5,.3) .. (0,.3) .. controls (.5,.3) and (1,.15) .. (1,0);
\draw [thick,mid arrow] (-1,0) .. controls (-1,-.15) and (-.5,-.3) .. (0,-.3) .. controls (.5,-.3) and (1,-.15) .. (1,0);
\end{scope}

\begin{scope}[xshift=6cm]
\draw [thick] (-1,0) .. controls (-1,.15) and (-.5,.3) .. (0,.3) .. controls (.5,.3) and (1,.15) .. (1,0);
\draw [thick,mid arrow] (-1,0) .. controls (-1,-.15) and (-.5,-.3) .. (0,-.3) .. controls (.5,-.3) and (1,-.15) .. (1,0);
\end{scope}

\begin{scope}
\draw[thick] (-1,0) .. controls (-1,-.3) and (-.5,-.5) .. (0,-.5) .. controls (.5,-.5) and (1,-.3) .. (1,0);
\end{scope}

\begin{scope}[xshift=4cm]
\draw[thick] (-1,0) .. controls (-1,-.3) and (-.5,-.5) .. (0,-.5) .. controls (.5,-.5) and (1,-.3) .. (1,0);
\end{scope}

\begin{scope}[xshift=-4cm]
\draw[thick] (-1,0) .. controls (-1,-.3) and (-.5,-.5) .. (0,-.5) .. controls (.5,-.5) and (1,-.3) .. (1,0);
\end{scope}
\end{scope}

\draw[thick] (-1,0) .. controls (-1,.3) and (-.5,.5) .. (0,.5) .. controls (.5,.5) and (1,.3) .. (1,0);

\begin{scope}[xshift=4cm]
 \draw[thick] (-1,0) .. controls (-1,.3) and (-.5,.5) .. (0,.5) .. controls (.5,.5) and (1,.3) .. (1,0);
\end{scope}

\begin{scope}[xshift=-4cm]
 \draw[thick] (-1,0) .. controls (-1,.3) and (-.5,.5) .. (0,.5) .. controls (.5,.5) and (1,.3) .. (1,0);
\end{scope}

\draw[thick](-7,4) .. controls (-7,3.6) and (-6.7,3) .. (-6.7,2) .. controls (-6.7,1) and (-7,.4) .. (-7,0);
\draw[thick](7,4) .. controls (7,3.6) and (6.7,3) .. (6.7,2) .. controls (6.7,1) and (7,.4) .. (7,0);

\begin{scope}[yshift=2cm]
 \draw[thick] (-.5,.2) .. controls (-.3,-.3) and (.3,-.3) .. (.5,.2);
 \draw[thick] (-.37,0) .. controls (-.2,.3) and (.2,.3) .. (.37,0);
\end{scope}

\begin{scope}[yshift=2.5cm,xshift=-4cm]
 \draw[thick] (-.5,.2) .. controls (-.3,-.3) and (.3,-.3) .. (.5,.2);
 \draw[thick] (-.37,0) .. controls (-.2,.3) and (.2,.3) .. (.37,0);
\end{scope}


%

\draw [thick,blue,mid arrow] (-3.4,.4) .. controls (-3.1,.3) and (-.5,1.5) .. (-.2,1.87) node [pos=.5, below right=-2pt]{$\varepsilon_1$};

\draw [thick,blue,mid arrow] (.12,2.2) .. controls (.42,2.23) and (3.1,3.3) .. (3.4,3.6) node [pos=.5, below right=-2pt]{$\varepsilon_2$};

\draw [thin] (-7,-.6)--(-7,-.8)--(7,-.8) node [below,pos=.5] {$B_+(\Sigma)$}--(7,-.6);
\draw [thin] (-7,4.6)--(-7,4.8)--(7,4.8) node [above,pos=.5] {$B_-(\Sigma)$}--(7,4.6);

\draw(-2,2.5) node {$\Sigma_1$};
\draw(3.6,1.6) node {$\Sigma_2$};

\end{tikzpicture}

%% file: fig_N_mult.tex
\begin{tikzpicture}[scale=.6,
        mid arrow/.style={
            postaction={
                decorate,
                decoration={
                    markings,
                    mark=at position 0.55 with {
                        \arrow[#1]{stealth}
                    }
                }
            }
        }
    ]

\small
\tikzset{every path/.append style={line width=.2mm}}
\tikzset{my dash/.style={dash pattern=on 2pt off 1.5pt}}



\begin{scope}[xshift=-7cm]

\draw [blue,my dash] (-4.75,2.75) .. controls (-4.7,3) and (-1.5,3) .. (-1,3)
.. controls (-0.2,3) and (.5,2.7) .. (.9,2.1) .. controls (1.3,1.5) and (1.4,.8) .. (1.5,.45);

\begin{scope}[xshift=-4cm,red]
\draw [my dash] (-1,0) .. controls (-1,.15) and (-.5,.3) .. (0,.3) .. controls (.5,.3) and (1,.15) .. (1,0);
\draw [thick, mid arrow] (-1,0) .. controls (-1,-.15) and (-.5,-.3) .. (0,-.3) node [below,xshift=1mm] {$ \beta^+$} .. controls (.5,-.3) and (1,-.15) .. (1,0);
\end{scope}

\begin{scope}[xshift=4cm]
\draw [my dash] (-1,0) .. controls (-1,.15) and (-.5,.3) .. (0,.3) .. controls (.5,.3) and (1,.15) .. (1,0);
\draw [thick,mid arrow] (-1,0) .. controls (-1,-.15) and (-.5,-.3) .. (0,-.3) node [below,xshift=1mm] {$ \gamma_2^+$} .. controls (.5,-.3) and (1,-.15) .. (1,0);
\end{scope}

\begin{scope}
\draw [my dash] (-1,0) .. controls (-1,.15) and (-.5,.3) .. (0,.3) .. controls (.5,.3) and (1,.15) .. (1,0);
\draw [thick,mid arrow] (-1,0) .. controls (-1,-.15) and (-.5,-.3) .. (0,-.3) node [below,xshift=1mm] {$ \gamma_1^+$} .. controls (.5,-.3) and (1,-.15) .. (1,0);
\end{scope}

\begin{scope}[yshift=4cm]
\begin{scope}[xshift=4cm,red]
\draw [thick] (-1,0) .. controls (-1,.15) and (-.5,.3) .. (0,.3) node [above, xshift=1mm] {$\beta^-$} .. controls (.5,.3) and (1,.15) .. (1,0);
\draw [thick,mid arrow] (-1,0) .. controls (-1,-.15) and (-.5,-.3) .. (0,-.3) .. controls (.5,-.3) and (1,-.15) .. (1,0);
\end{scope}

\begin{scope}[xshift=-4cm]
\draw [thick] (-1,0) .. controls (-1,.15) and (-.5,.3) .. (0,.3) node [above, xshift=1mm] {$\gamma_1^-$} .. controls (.5,.3) and (1,.15) .. (1,0);
\draw [thick,mid arrow] (-1,0) .. controls (-1,-.15) and (-.5,-.3) .. (0,-.3) .. controls (.5,-.3) and (1,-.15) .. (1,0);
\end{scope}

\begin{scope}
\draw [thick] (-1,0) .. controls (-1,.15) and (-.5,.3) .. (0,.3) node [above, xshift=1mm] {$\gamma_2^-$} .. controls (.5,.3) and (1,.15) .. (1,0);
\draw [thick,mid arrow] (-1,0) .. controls (-1,-.15) and (-.5,-.3) .. (0,-.3)  .. controls (.5,-.3) and (1,-.15) .. (1,0);
\end{scope}

\begin{scope}[xshift=2cm]
\draw[thick] (-1,0) .. controls (-1,-.3) and (-.5,-.5) .. (0,-.5) .. controls (.5,-.5) and (1,-.3) .. (1,0);
\end{scope}

\begin{scope}[xshift=-2cm]
\draw[thick] (-1,0) .. controls (-1,-.3) and (-.5,-.5) .. (0,-.5) .. controls (.5,-.5) and (1,-.3) .. (1,0);
\end{scope}
\end{scope}

\begin{scope}[xshift=2cm]
 \draw[thick] (-1,0) .. controls (-1,.3) and (-.5,.5) .. (0,.5) .. controls (.5,.5) and (1,.3) .. (1,0);
\end{scope}

\begin{scope}[xshift=-2cm]
 \draw[thick] (-1,0) .. controls (-1,.3) and (-.5,.5) .. (0,.5) .. controls (.5,.5) and (1,.3) .. (1,0);
\end{scope}

\draw[thick] (-5,4) .. controls (-5,3.6) and (-4.7,3) .. (-4.7,2) .. controls (-4.7,1) and (-5,.4) .. (-5,0);
\draw[thick] (5,4) .. controls (5,3.6) and (4.7,3) .. (4.7,2) .. controls (4.7,1) and (5,.4) .. (5,0);


\begin{scope}[yshift=1.5cm,xshift=-2cm]
 \draw[thick] (-.5,.2) .. controls (-.3,-.3) and (.3,-.3) .. (.5,.2);
 \draw[thick] (-.37,0) .. controls (-.2,.3) and (.2,.3) .. (.37,0);
\end{scope}


%

%
%
%

\draw [thick,blue,mid arrow] (-4.75,2.75) .. controls (-4.8,2.5) and (-1.5,2.5) .. (-1,2.5)
.. controls (0,2.5) and (.2,2.2) .. (.4,1.9) .. controls (.6,1.6) and (1.4,.35) .. (1.5,.45);

\draw (0,-2.3) node [xshift=.5mm] {\large a};

\end{scope}

\begin{scope}[xshift=7cm]

\begin{scope}[xshift=-4cm,red]
\draw [my dash] (-1,0) .. controls (-1,.15) and (-.5,.3) .. (0,.3) .. controls (.5,.3) and (1,.15) .. (1,0);
\draw [thick, mid arrow] (-1,0) .. controls (-1,-.15) and (-.5,-.3) .. (0,-.3) node [below,xshift=1mm] {$ \beta^+$} .. controls (.5,-.3) and (1,-.15) .. (1,0);
\end{scope}

\begin{scope}[xshift=4cm]
\draw [my dash] (-1,0) .. controls (-1,.15) and (-.5,.3) .. (0,.3) .. controls (.5,.3) and (1,.15) .. (1,0);
\draw [thick,mid arrow] (-1,0) .. controls (-1,-.15) and (-.5,-.3) .. (0,-.3) node [below,xshift=1mm] {$ \gamma_2^+$} .. controls (.5,-.3) and (1,-.15) .. (1,0);
\end{scope}

\begin{scope}
\draw [my dash] (-1,0) .. controls (-1,.15) and (-.5,.3) .. (0,.3) .. controls (.5,.3) and (1,.15) .. (1,0);
\draw [thick,mid arrow] (-1,0) .. controls (-1,-.15) and (-.5,-.3) .. (0,-.3) node [below,xshift=1mm] {$ \gamma_1^+$} .. controls (.5,-.3) and (1,-.15) .. (1,0);
\end{scope}

\begin{scope}[yshift=4cm]
\begin{scope}[xshift=4cm,red]
\draw [thick] (-1,0) .. controls (-1,.15) and (-.5,.3) .. (0,.3) node [above, xshift=1mm] {$\beta^-$} .. controls (.5,.3) and (1,.15) .. (1,0);
\draw [thick,mid arrow] (-1,0) .. controls (-1,-.15) and (-.5,-.3) .. (0,-.3) .. controls (.5,-.3) and (1,-.15) .. (1,0);
\end{scope}

\begin{scope}[xshift=-4cm]
\draw [thick] (-1,0) .. controls (-1,.15) and (-.5,.3) .. (0,.3) node [above, xshift=1mm] {$\gamma_1^-$} .. controls (.5,.3) and (1,.15) .. (1,0);
\draw [thick,mid arrow] (-1,0) .. controls (-1,-.15) and (-.5,-.3) .. (0,-.3) .. controls (.5,-.3) and (1,-.15) .. (1,0);
\end{scope}

\begin{scope}
\draw [thick] (-1,0) .. controls (-1,.15) and (-.5,.3) .. (0,.3) node [above, xshift=1mm] {$\gamma_2^-$} .. controls (.5,.3) and (1,.15) .. (1,0);
\draw [thick,mid arrow] (-1,0) .. controls (-1,-.15) and (-.5,-.3) .. (0,-.3)  .. controls (.5,-.3) and (1,-.15) .. (1,0);
\end{scope}

\begin{scope}[xshift=2cm]
\draw[thick] (-1,0) .. controls (-1,-.3) and (-.5,-.5) .. (0,-.5) .. controls (.5,-.5) and (1,-.3) .. (1,0);
\end{scope}

\begin{scope}[xshift=-2cm]
\draw[thick] (-1,0) .. controls (-1,-.3) and (-.5,-.5) .. (0,-.5) .. controls (.5,-.5) and (1,-.3) .. (1,0);
\end{scope}
\end{scope}

\begin{scope}[xshift=2cm]
 \draw[thick] (-1,0) .. controls (-1,.3) and (-.5,.5) .. (0,.5) .. controls (.5,.5) and (1,.3) .. (1,0);
\end{scope}

\begin{scope}[xshift=-2cm]
 \draw[thick] (-1,0) .. controls (-1,.3) and (-.5,.5) .. (0,.5) .. controls (.5,.5) and (1,.3) .. (1,0);
\end{scope}

\draw[thick](-5,4) .. controls (-5,3.6) and (-4.7,3) .. (-4.7,2) .. controls (-4.7,1) and (-5,.4) .. (-5,0);
\draw[thick](5,4) .. controls (5,3.6) and (4.7,3) .. (4.7,2) .. controls (4.7,1) and (5,.4) .. (5,0);

\draw [blue, my dash] (-1.5,.43) .. controls (-1.5,.73) and (1.2,3.55) .. (1.5,3.55);

\draw [thick,blue, mid arrow] (-1.5,.43) .. controls (-1.2,.43) and (1.5,3.25) .. (1.5,3.55);

%


%

%
%
%

\draw (0,-2.3) node [xshift=1mm] {\large b};

\end{scope}

\end{tikzpicture}

%% file: fig_piles.tex
\begin{tikzpicture}[mid arrow/.style={
            postaction={
                decorate,
                decoration={
                    markings,
                    mark=at position 0.55 with {
                        \arrow[#1]{stealth}
                    }
                }
            }
        }
    ]

\small
\tikzset{every path/.append style={line width=.2mm}}
\tikzset{my dash/.style={dash pattern=on 2pt off 1.5pt}}


\fill [pink!30] (0,5) .. controls (.2,4.85) and (.8,4.85) .. (1,5) .. controls (.8,5.15) and (.2,5.15) .. (0,5);

\fill [pink!30] (0,1) .. controls (.2,.85) and (.8,.85) .. (1,1) .. controls (.8,1.15) and (.2,1.15) .. (0,1);

\fill [pink!30] (7,4.3) .. controls (7.2,4.15) and (7.8,4.15) .. (8,4.3) .. controls (7.8,4.45) and (7.2,4.45) .. (7,4.3);


\begin{scope}[red]
\draw[my dash] (0,0) .. controls (.2,.15) and (.8,.15) .. (1,0);
\end{scope}

\begin{scope}[red,yshift=1cm]
\draw[my dash] (0,0) .. controls (.2,.15) and (.8,.15) .. (1,0);
\end{scope}

\begin{scope}[red,yshift=3cm]
\draw[my dash] (0,0) .. controls (.2,.15) and (.8,.15) .. (1,0);
\end{scope}

\begin{scope}[blue,yshift=4cm]
\draw[my dash] (0,0) .. controls (.2,.15) and (.8,.15) .. (1,0);
\end{scope}

\begin{scope}[red,yshift=5cm]
\draw[my dash] (0,0) .. controls (.2,.15) and (.8,.15) .. (1,0);
\end{scope}

\begin{scope}[red,xshift=7cm,yshift=.7cm]
\draw[my dash] (0,0) .. controls (.2,.15) and (.8,.15) .. (1,0);
\end{scope}

\begin{scope}[blue,xshift=7cm,yshift=1.7cm]
\draw[my dash] (0,0) .. controls (.2,.15) and (.8,.15) .. (1,0);
\end{scope}

\begin{scope}[blue,xshift=7cm,yshift=3.3cm]
\draw[my dash] (0,0) .. controls (.2,.15) and (.8,.15) .. (1,0);
\end{scope}

\begin{scope}[red,xshift=7cm,yshift=4.3cm]
\draw[my dash] (0,0) .. controls (.2,.15) and (.8,.15) .. (1,0);
\end{scope}

\draw[red,my dash] (-.44,2) .. controls (-.29,2.1) and (.05,2.1) .. (.2,2);

\begin{scope}[xshift=1.24cm]
 \draw[red,my dash] (-.44,2) .. controls (-.29,2.1) and (.05,2.1) .. (.2,2);
\end{scope}


\fill [pink,opacity=.6] (0,3)--(0,5) .. controls (.2,4.85) and (.8,4.85) .. (1,5) -- (1,3) .. controls (.8,2.85) and (.2,2.85) .. (0,3);

\fill [pink,opacity=.6] (0,0)--(0,1) .. controls (.2,.85) and (.8,.85) .. (1,1) -- (1,0) .. controls (.8,-.15) and (.2,-.15) .. (0,0);

\fill [pink,opacity=.6] (7,.7)--(7,4.3) .. controls (7.2,4.15) and (7.8,4.15) .. (8,4.3) -- (8,.7) .. controls (7.8,.55) and (7.2,.55) .. (7,.7);


\draw[thick] (0,0)--(0,1) arc (0:45:.5) arc (225:135:1) arc (-45:0:.5) -- (0,5)
arc (180:90:1.5) -- (6.5,6.5) arc (90:0:1.5) -- (8,0) arc (0:-90:1.5) -- (1.5,-1.5) arc (270:180:1.5);

\draw[thick] (1,0)--(1,1) arc (180:135:.5) arc (-45:45:1) arc (225:180:.5) --(1,5) arc (180:90:.5) -- (3.5,5.5) arc  (90:0:.5) -- (4,0) arc (0:-90:.5) -- (1.5,-.5) arc (-90:-180:.5);

\draw [thick] (.5,2) circle(.3);

\begin{scope}[xshift=4cm]
\draw[thick] (1,0)--(1,5) arc (180:90:.5) -- (2.5,5.5) arc  (90:0:.5) -- (3,0) arc (0:-90:.5) -- (1.5,-.5) arc (-90:-180:.5);
\end{scope}


\begin{scope}[red]
\draw[thick,mid arrow] (0,0) .. controls (.2,-.15) and (.8,-.15) .. (1,0);
\end{scope}

\begin{scope}[red,yshift=1cm]
\draw[thick,mid arrow] (0,0) .. controls (.2,-.15) and (.8,-.15) .. (1,0);
\end{scope}

\begin{scope}[red,yshift=3cm]
\draw[thick,mid arrow] (0,0) .. controls (.2,-.15) and (.8,-.15) .. (1,0);
\end{scope}

\begin{scope}[blue,yshift=4cm]
\draw[thick,mid arrow] (0,0) .. controls (.2,-.15) and (.8,-.15) .. (1,0);
\end{scope}

\begin{scope}[red,yshift=5cm]
\draw[thick,mid arrow] (0,0) .. controls (.2,-.15) and (.8,-.15) .. (1,0);
\end{scope}

\begin{scope}[red,xshift=7cm,yshift=.7cm]
\draw[thick,mid arrow] (0,0) .. controls (.2,-.15) and (.8,-.15) .. (1,0);
\end{scope}

\begin{scope}[blue,xshift=7cm,yshift=1.7cm]
\draw[thick,mid arrow] (0,0) .. controls (.2,-.15) and (.8,-.15) .. (1,0);
\end{scope}

\begin{scope}[blue,xshift=7cm,yshift=3.3cm]
\draw[thick,mid arrow] (0,0) .. controls (.2,-.15) and (.8,-.15) .. (1,0);
\end{scope}

\begin{scope}[red,xshift=7cm,yshift=4.3cm]
\draw[thick,mid arrow] (0,0) .. controls (.2,-.15) and (.8,-.15) .. (1,0);
\end{scope}

\draw[red,thick,mid arrow] (-.44,2) node [black, left] {\begin{minipage}{2cm}\centering  solitary\\ component\\ (pile) \end{minipage}} .. controls (-.29,1.9) and (.05,1.9) .. (.2,2);

\begin{scope}[xshift=1.24cm]
\draw[red,thick,mid arrow] (-.44,2) .. controls (-.29,1.9) and (.05,1.9) .. (.2,2) node [black, right] {\begin{minipage}{2cm}\centering  solitary\\ component\\ (pile) \end{minipage}};
\end{scope}


\begin{scope}[yshift=3.42cm,xshift=.5cm,scale=.4]
 \fill[white] (-.37,0) .. controls (-.2,.3) and (.2,.3) .. (.37,0) .. controls (.2,-.27) and (-.2,-.27) .. (-.37,0);
 \draw[thick] (-.5,.2) .. controls (-.3,-.3) and (.3,-.3) .. (.5,.2);
 \draw[thick] (-.37,0) .. controls (-.2,.3) and (.2,.3) .. (.37,0);
\end{scope}

\begin{scope}[yshift=4.42cm,xshift=.5cm,scale=.4]
 \fill[white] (-.37,0) .. controls (-.2,.3) and (.2,.3) .. (.37,0) .. controls (.2,-.27) and (-.2,-.27) .. (-.37,0);
 \draw[thick] (-.5,.2) .. controls (-.3,-.3) and (.3,-.3) .. (.5,.2);
 \draw[thick] (-.37,0) .. controls (-.2,.3) and (.2,.3) .. (.37,0);
\end{scope}

\begin{scope}[yshift=.42cm,xshift=.5cm,scale=.4]
 \fill[white] (-.37,0) .. controls (-.2,.3) and (.2,.3) .. (.37,0) .. controls (.2,-.27) and (-.2,-.27) .. (-.37,0);
 \draw[thick] (-.5,.2) .. controls (-.3,-.3) and (.3,-.3) .. (.5,.2);
 \draw[thick] (-.37,0) .. controls (-.2,.3) and (.2,.3) .. (.37,0);
\end{scope}

\begin{scope}[yshift=2.12cm,xshift=7.5cm,scale=.4]
 \fill[white] (-.37,0) .. controls (-.2,.3) and (.2,.3) .. (.37,0) .. controls (.2,-.27) and (-.2,-.27) .. (-.37,0);
 \draw[thick] (-.5,.2) .. controls (-.3,-.3) and (.3,-.3) .. (.5,.2);
 \draw[thick] (-.37,0) .. controls (-.2,.3) and (.2,.3) .. (.37,0);
\end{scope}

\begin{scope}[yshift=2.72cm,xshift=7.5cm,scale=.4]
 \fill[white] (-.37,0) .. controls (-.2,.3) and (.2,.3) .. (.37,0) .. controls (.2,-.27) and (-.2,-.27) .. (-.37,0);
 \draw[thick] (-.5,.2) .. controls (-.3,-.3) and (.3,-.3) .. (.5,.2);
 \draw[thick] (-.37,0) .. controls (-.2,.3) and (.2,.3) .. (.37,0);
\end{scope}

\begin{scope}[yshift=1.12cm,xshift=7.5cm,scale=.4]
 \fill[white] (-.37,0) .. controls (-.2,.3) and (.2,.3) .. (.37,0) .. controls (.2,-.27) and (-.2,-.27) .. (-.37,0);
 \draw[thick] (-.5,.2) .. controls (-.3,-.3) and (.3,-.3) .. (.5,.2);
 \draw[thick] (-.37,0) .. controls (-.2,.3) and (.2,.3) .. (.37,0);
\end{scope}

\begin{scope}[yshift=3.72cm,xshift=7.5cm,scale=.4]
 \fill[white] (-.37,0) .. controls (-.2,.3) and (.2,.3) .. (.37,0) .. controls (.2,-.27) and (-.2,-.27) .. (-.37,0);
 \draw[thick] (-.5,.2) .. controls (-.3,-.3) and (.3,-.3) .. (.5,.2);
 \draw[thick] (-.37,0) .. controls (-.2,.3) and (.2,.3) .. (.37,0);
\end{scope}


\draw[thin] (-.25,-.1)--(-.4,-.1)--(-.4,1.1) node[pos=.5,left=2pt] {pile} --(-.25,1.1);
\draw[thin] (-.25,2.9)--(-.4,2.9)--(-.4,5.1) node[pos=.5,left=2pt] {pile} --(-.25,5.1);
\draw[thin] (8.25,.6)--(8.4,.6)--(8.4,4.4) node[pos=.5,right=2pt] {pile} --(8.25,4.4);

\end{tikzpicture}

%% file: chc.bbl
\begin{thebibliography}{99}


\bibitem{BeBr97} M.~Bestvina, N.~Brady, ``Morse theory and finiteness properties of groups'', \textit{Invent. Math.}, \textbf{129} (1997), 445--470.

\bibitem{BBM10} M.~Bestvina, K.-U.~Bux, D.~Margalit, ``The dimension of the Torelli group'', \textit{J. Amer. Math. Soc.}, \textbf{23}:1 (2010), 61--105; arXiv:0709.0287.

\bibitem{BBP24} T.~Brendle, N.~Broaddus, A.~Putman, ``The high-dimensional cohomology of the moduli space of curves with level structures II: Punctures and boundary'', \textit{Israel J. Math.}, \textbf{260} (2024), 303--340.




\bibitem{FaMa12} B.~Farb, D.~Margalit, \textit{A Primer on Mapping Class Groups}, Princeton Mathematical Series, \textbf{49}, Princeton University Press, Princeton, NJ, 2012.

\bibitem{For98} R. Forman, ``Morse theory for cell complexes'', \textit{Adv. Math.}, \textbf{134} (1998), 90--145.



\bibitem{Gai24} A. A. Gaifullin, ``On infinitely generated homology of Torelli groups''
\textit{St. Petersburg Math. J.}, \textbf{35} (2024), 959--993; arXiv:1803.09311.

\bibitem{Gai26} A.~A.~Gaifullin, ``Finite generation, algebraicity, and representation stability for homology of Torelli groups'', arXiv:2606.13517.


\bibitem{Har85} J. L. Harer, ``Stability of the homology of the mapping class groups of orientable surfaces'', \textit{Ann. Math. (2)}, \textbf{121}:2 (1985), 215--249.

\bibitem{Har86} J. L. Harer, ``The virtual cohomological dimension of the mapping class group of an orientable surface'', \textit{Invent. Math.}, \textbf{84} (1986), 157--176.

\bibitem{HaMa12} A. Hatcher, D. Margalit, ``Generating the Torelli group'', \textit{Enseign. Math. (2)}, \textbf{58}:1--2 (2012), 165--188; arXiv:1110.0876.

\bibitem{KLS09} R. P. Kent IV, C. J. Leininger, S. Schleimer, ``Trees and mapping class groups'', \textit{J. reine angew. Math.}, \textbf{637} (2009), 1--21; arXiv:math/0611241.

\bibitem{Loo11} E. Looijenga, ``Connectivity of complexes of separating curves'', \textit{Groups Geom. Dyn.}, \textbf{5} (2011), 443--450; arXiv:1001.0823.

\bibitem{Min23a} D.~Minahan, ``The acyclicity of the complex of homologous curves'', arXiv:2305.12548, versions~1,~2 (2023), version~3 (2025).



\bibitem{Min23b} D.~Minahan, ``The second rational homology of the Torelli group is finitely generated'', arXiv: 2307.07082.

\bibitem{Min_new} D.~Minahan, ``The acyclicity of the complex of homologous curves'', version~4, to appear.


\bibitem{MiPu25} D.~Minahan, A.~Putman, ``The second rational homology of the Torelli group'', arXiv:2504.00211.

\bibitem{Put_new} A. Putman, ``The complex of homologous curves is $1$-connected'', to appear.


\end{thebibliography}
